%% file: neural_multiple_shooting_cas.tex
\pdfoutput=1

\documentclass[a4paper,fleqn]{cas-sc}

\usepackage[authoryear,longnamesfirst]{natbib}

\usepackage{amsthm}
\usepackage{microtype}
\usepackage{url}
\usepackage{subfig}
\usepackage{algorithm}
\usepackage{algpseudocode}
\usepackage{cleveref}       

\newtheorem{proposition}{Proposition}
\newtheorem{remark}{Remark}

\newif\ifhighlights
\highlightsfalse

\makeatletter
\AtEndDocument{\clearpage\immediate\write\@auxout{%
  \string\csxdef{lastpage}{\the\numexpr\value{page}-1\relax}}}
\makeatother

\begin{document}
\let\WriteBookmarks\relax
\def\floatpagepagefraction{1}
\def\textpagefraction{.001}

\shorttitle{Neural Multiple Shooting for Lagrangian OT of Control-Affine Systems}
\shortauthors{S. Gutierrez Hernandez and H. Zhou}

\title[mode=title]{Neural Multiple Shooting for Lagrangian Optimal Transport under Nonlinear Control-Affine Dynamics}

\author[1]{Sebastian Gutierrez Hernandez}
\cormark[1]
\ead{shern3@gatech.edu}
\credit{Conceptualization, Methodology, Software, Writing -- original draft}

\affiliation[1]{organization={School of Mathematics, Georgia Institute of Technology},
            addressline={686 Cherry St NW},
            city={Atlanta},
            postcode={30332},
            state={GA},
            country={United States}}

\author[1]{Haomin Zhou}
\ead{hmzhou@gatech.edu}
\credit{Conceptualization, Supervision, Writing -- review \& editing}

\cortext[1]{Corresponding author}

\begin{abstract}
We consider optimal transport between prescribed distributions under nonlinear
control-affine dynamics, with a Lagrangian action that combines a quadratic
control cost with external, internal, or interaction potentials. The
first-order optimality conditions give a particle Hamiltonian system whose
initial positions follow the source law but whose momenta are unknown.
Classical multiple shooting does not carry over directly: its interface
unknowns would be the intermediate distributions and particle pairings. Our
neural multiple-shooting method instead learns only position-to-momentum maps
at the shooting times, and carries the particles between them with the
prescribed Hamiltonian equations. Position continuity holds by construction
and the optimality conditions hold within each segment, without a spatial
grid; momentum continuity and the terminal law are imposed through penalties.
We validate it on problems of increasing complexity. On two benchmarks with
analytic solutions, the control energy is within 1.25\% and 3.16\% of the
optimum; for underactuated unicycles, it is below that of a grid-based
primal--dual solver; and with congestion, entropy, and obstacle potentials,
the method matches the terminal accuracy of a neural path-optimization
baseline with equal or lower action. It also transports a six-body Coulomb
system in 12 dimensions. Our main example combines these ingredients: two
populations of unicycles, which cannot move sideways, pass a narrow gap
between obstacles while repelling each other and spreading out. Without
population forces they pass the gap side by side; with repulsion, they take
turns. Finally, removing shooting interfaces after training measures how
close the solutions are to a single solution of the Hamiltonian equations.
\end{abstract}


\maketitle

\input{sections_ms/introduction}

\input{sections_ms/background_nonlinear}
\input{sections_ms/formulation_nonlinear}
\input{sections_ms/algo_ms_nonlinear}
\input{sections_ms/exps_ms}
\input{sections_ms/conclusion}
\printcredits

\input{sections_ms/code_availability}
\input{sections_ms/competing_interests}
\input{sections_ms/acknowledgments}

\appendix
\clearpage
\section*{Appendices}
\addcontentsline{toc}{section}{Appendices}
\input{sections_ms/appendix}
\input{sections_ms/appendix_exp_setup}
\input{sections_ms/appendix_experiment}

\input{sections_ms/appendix_replay}
\input{sections_ms/appendix_continuation}
\input{sections_ms/appendix_meanfield_benchmarks}
\input{sections_ms/appendix_control_benchmarks}

\bibliographystyle{cas-model2-names}
\bibliography{references_nms}

\end{document}

%% file: sections_ms/introduction.tex
\section{Introduction}
\label{sec:introduction}

Transporting a probability distribution between prescribed endpoint laws
arises in generative modeling, scientific inference, and population control
\citep{lipman_flow_2022,forrow_lineageot_2021,chen_optimal_2021}. We study
deterministic control-affine systems
\[
    \dot x_t=f_t(x_t)+G_t(x_t)u_t(x_t)
\]
with a quadratic control cost and a potential energy that may depend on the
evolving population. Here $x_t$ is the state, $u_t$ is the control, $f_t$ and $G_t$ are given functions. The precise formulations are presented in Section \ref{sec:background}. This setting includes dynamic optimal transport when
\(f=0\), \(G=I\), and the potential vanishes, as well as transport under
nonlinear drift, limited actuation, and mean-field forces. Our main example
combines the last two: two populations of unicycles, vehicles that cannot
move sideways, must pass a narrow gap between obstacles while repelling each
other and spreading out (Section~\ref{sec:meanfield_unicycle}). Deterministic
versions of this problem have been approached through feedback
linearization, graph-based and Eulerian discretizations, and discrete-time
invertible dynamics
\citep{caluya_finite_2020,elamvazhuthi_optimal_2018,elamvazhuthi_dynamical_2023,rapakoulias_discrete-time_2024}.
Eulerian methods require a spatial discretization whose cost grows rapidly
with dimension. Stochastic covariance steering and Schr\"odinger bridge
methods address related endpoint problems under stochastic dynamics
\citep{yu_gaussian_2023,shi_diffusion_2023,liu_generalized_2024}, and neural
solvers for generalized transport avoid grids by learning paths, velocity or
control fields, or dual potentials
\citep{neklyudov_computational_2023,hernandez_pdpo_2025,lin_alternating_2021,koshizuka_neural_2023,park_neural_2025-1}.

We instead work with the first-order optimality conditions, which yield a
Hamiltonian particle system. Its initial positions follow the source law and
its terminal positions must follow the target law, but the initial momenta
are unknown. A shooting method can learn a momentum map from source
particles and integrate the prescribed equations forward;
\citet{liu_learning_2021} follow this approach in the geodesic case. For
nonlinear dynamics and strong population forces, however, the terminal
positions can be very sensitive to errors in the initial momentum. Multiple
shooting is the classical remedy for this sensitivity, but it does not carry
over directly to transport between distributions: its interface unknowns
would be the intermediate distributions and the positions of the particles
in them, neither of which is known in advance. Continuation multiple
shooting introduces these unknowns on a spatial mesh
\citep{cui_continuation_2026}.

\begin{figure}[pos=t]
    \centering
    \includegraphics[width=\linewidth]{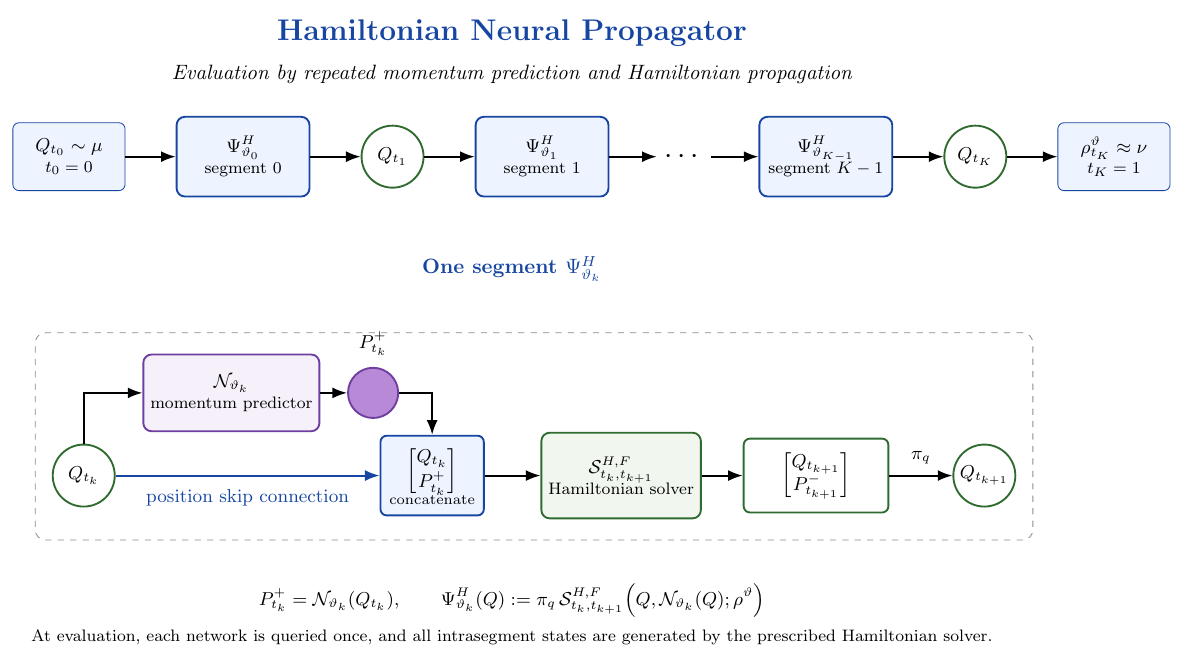}
    \caption{Neural Hamiltonian multiple shooting. The top row shows the source
    samples \(Q_{t_0}\sim\mu\) passing through \(K\) segments, after which the
    terminal law \(\rho^\vartheta_{t_K}\) approximates the target \(\nu\). The
    bottom panel expands one segment. The network \(\mathcal N_{\vartheta_k}\)
    predicts the momentum \(P^+_{t_k}\) from the position, and
    \(\mathcal S^{H,F}_{t_k,t_{k+1}}\) is the solution operator of the particle
    Hamiltonian system on the segment, with population forces evaluated through
    \(\rho^\vartheta\) (Section~\ref{sec:neural_shooting_maps}). The projection
    \(\pi_q(q,p)=q\) keeps the position, so \(\Psi^H_{\vartheta_k}\) maps
    positions at \(t_k\) to positions at \(t_{k+1}\), and the incoming momentum
    \(P^-_{t_{k+1}}\) is discarded at the next momentum reset.}
    \label{fig:hamiltonian_neural_propagator}
\end{figure}

Neural multiple shooting (NMS) avoids both the mesh and the intermediate
unknowns. We split \([0,T]\) at
shooting times \(0=t_0<t_1<\cdots<t_K=T\), and the only unknowns are
momentum maps \(\mathcal T_k\), represented by neural networks, that send a
particle's position at \(t_k\) to its momentum
(Figure~\ref{fig:hamiltonian_neural_propagator}). The prescribed Hamiltonian
equations then carry the particle to \(t_{k+1}\). There its position is
passed on unchanged, while its momentum is replaced by the output of the
next map; we call this replacement a \emph{momentum reset}. The intermediate
distributions are therefore generated by the dynamics rather than introduced
as unknowns, position continuity holds by construction, and the first-order
conditions hold within each segment up to integration error
(Section~\ref{sec:classical_momentum_comparison}). Because each reset
recomputes the momentum from the current position, an early error enters the
next segment as a position error instead of being carried over the whole
horizon (Section~\ref{sec:reset_error_propagation}). The terminal law is
matched with a sample-based Sinkhorn loss, so all shooting data are learned
from samples.

The segments form a single solution of the Hamiltonian equations over the
whole horizon only if the momentum arriving at each shooting time agrees
with the reset momentum. Because this agreement and the terminal matching
are both imposed as penalties, we report action, terminal discrepancy, and
interface consistency separately.

\paragraph{Contributions.}
\begin{itemize}
    \item We formulate multiple shooting for transport between distributions
    under nonlinear control-affine dynamics and external, internal, and
    interaction potentials. The only shooting unknowns are momentum maps at
    the shooting times: the intermediate distributions are generated by the
    prescribed Hamiltonian equations, so no mesh or particle pairing is
    needed, and the optimality conditions hold within each segment
    (Section~\ref{sec:shooting_formulation},
    Proposition~\ref{prop:joining}).
    \item We test the method on problems of increasing complexity: exact
    solutions, control benchmarks with nonlinear and underactuated dynamics,
    a grid-based unicycle reference, transport with potential energies, and
    a six-body Coulomb system. They build up to our main example, a
    two-population unicycle with mean-field forces, the only problem that
    combines underactuated dynamics with external, interaction, and internal
    potentials. There, repulsion makes the two populations take turns
    through the gap (Section~\ref{sec:meanfield_unicycle}).
    \item In classical multiple shooting the matching conditions are solved
    to a tolerance, so the joined segments form a single solution of the
    boundary-value problem. Here momentum continuity is only penalized, so
    the interface defects of a trained model do not vanish and, by
    Proposition~\ref{prop:joining}, the model need not be a single solution
    of the Hamiltonian equations over the whole horizon; a small defect does
    not guarantee it. We therefore test this property directly, by removing
    the interior resets of a trained model one at a time and following the
    terminal discrepancy. No trained model is such a solution; however, we
    show that in most problems part of the interfaces can be removed with
    little loss (Section~\ref{sec:experiment_replay}).
\end{itemize}

\begin{remark}
We assume the endpoint laws are absolutely continuous and use
\emph{distribution} and \emph{density} interchangeably where a density
exists. We write \(\rho_t\) for the law or density at time \(t\), as the
context requires.
\end{remark}

%% file: sections_ms/background_nonlinear.tex
\section{Background}
\label{sec:background}
\begin{remark}
    Throughout, we use \((x,p)\in\mathbb R^d\times\mathbb R^d\) for
generic phase-space coordinates, and \((Q_t,P_t)\) for the corresponding
random characteristics, with \(\operatorname{Law}(Q_t)=\rho_t\).
\end{remark}

\subsection{Optimal transport under nonlinear control-affine dynamics}
\label{sec:background_control_affine}

Let \(\mathcal P_2(\mathbb R^d)\) denote the space of Borel probability measures on \(\mathbb R^d\) with finite second moment, and let
\(\mu,\nu\in\mathcal P_2(\mathbb R^d)\) be prescribed initial and terminal distributions. We consider a terminal time \(T>0\), a state dimension \(d\), and a control dimension \(m\). For $t \in [0,T],$ the state dynamics are nonlinear in the state and affine in the control:
\begin{equation} 
    x_t'     =    f_t(x_t)+G_t(x_t)u_t,   \qquad  f_t:\mathbb R^d\to\mathbb R^d,  \qquad  G_t:\mathbb R^d\to\mathbb R^{d\times m}.
    \label{eq:control_affine_state_dynamics}
\end{equation}
Here \(f_t\) is the uncontrolled drift, \(G_t\) specifies the controlled directions, and \(u_t\in\mathbb R^m\) is the control. At the population level,  a control \(u_t:\mathbb R^d\to\mathbb R^m\) transports a density \(\rho_t\) according to
\begin{equation}
    \partial_t\rho_t     +     \nabla\cdot\left( \rho_t\bigl(f_t+G_tu_t\bigr) \right) =0, \qquad \rho_0=\mu,  \qquad    \rho_T=\nu.
    \label{eq:control_affine_continuity}
\end{equation}
The classical Benamou--Brenier problem is recovered from \eqref{eq:control_affine_continuity} by taking \(f_t=0\), \(G_t=I_d\), \(T=1\) \citep{benamou_computational_2000,villani_optimal_2009}.

Let \(R_t(x)\in\mathbb R^{m\times m}\) be symmetric and uniformly positive definite. The nonlinear control-affine action-minimization problem considered in this work is
\begin{equation}
\begin{aligned}
    \inf_{\rho,u}\quad  \mathcal A(\rho,u) &:= \int_0^T \left[  \frac12 \int_{\mathbb R^d} u_t(x)^\top R_t(x)u_t(x)\,d\rho_t(x) -F[\rho_t]   \right]dt,     \\
    \text{subject to}\quad  &\partial_t\rho_t +\nabla\cdot\left(  \rho_t(f_t+G_tu_t) \right)=0,  \qquad  \rho_0=\mu,    \qquad
    \rho_T=\nu.
\end{aligned}
\label{eq:control_affine_action_problem}
\end{equation}
\(F\) denotes a potential energy functional. When \(F=0\) in \eqref{eq:control_affine_action_problem}, we recover an optimal transport problem with nonlinear control-affine dynamics.

A common choice for the potential energy functional is  
\begin{equation}
\begin{aligned}
F[\rho] ={}& \kappa_0 \int_{\mathbb R^d}V(x)\rho(x)\,dx
+ \kappa_1 \int_{\mathbb R^d}U(\rho(x))\rho(x)\,dx\\
&+ \frac{\kappa_2}{2} \int_{\mathbb R^d\times\mathbb R^d}
W(x-y)\rho(x)\rho(y)\,dx\,dy .
\end{aligned}
\label{eq:pot_energy_fun}
\end{equation}
where \(V\) is an external potential, \(U\) determines an internal energy, and \(W\) is an interaction kernel. Under sufficient regularity, and assuming that \(W\) is symmetric, its first variation is
\begin{equation}
\frac{\delta F}{\delta\rho}[\rho](x) = \kappa_0V(x)+ \kappa_1\left(U(\rho(x))+\rho(x)U'(\rho(x))\right) + \kappa_2(W*\rho)(x).
\label{eq:potential_first_variation}
\end{equation}
Existence and regularity of the minimizer require assumptions on the dynamics, endpoint measures, and energy functional. See \citet{figalli_optimal_nodate} for a standard reference in the case $f = 0, G = I, R = I, F = \int V \rho dx.$

\subsection{First-order optimality system}
\label{sec:background_optimality}

Let \(\Phi:\mathbb R^d\times[0,T]\to\mathbb R\) be a Lagrange multiplier for
the continuity equation. Using the sign convention
\begin{equation}
\begin{aligned}
\mathcal L(\rho,u,\Phi)
={}&
\mathcal A(\rho,u)
+
\int_0^T\int_{\mathbb R^d}
\Phi_t(x)
\left[
    \partial_t\rho_t
    +\nabla\cdot\bigl(\rho_t(f_t+G_tu_t)\bigr)
\right]dx\,dt,
\end{aligned}
\label{eq:control_affine_augmented_lagrangian}
\end{equation}
integration by parts in time and space shows that the terms depending on the
control are
\[
\int_0^T\int_{\mathbb R^d}
\left[
    \frac12u_t^\top R_tu_t
    -u_t^\top G_t^\top\nabla\Phi_t
\right]d\rho_t\,dt.
\]
The first order condition for \(u\) gives
\begin{equation}
    u_t^*(x)
    =
    R_t(x)^{-1}G_t(x)^\top\nabla\Phi_t(x).
    \label{eq:optimal_feedback_control}
\end{equation}
Define the symmetric positive-semidefinite mobility matrix
\begin{equation}
    A_t(x)
    :=
    G_t(x)R_t(x)^{-1}G_t(x)^\top
    \in\mathbb R^{d\times d}.
    \label{eq:control_mobility_matrix}
\end{equation}
The optimal population velocity is therefore
\begin{equation}
    v_t^*(x)
    =
    f_t(x)+G_t(x)u_t^*(x)
    =
    f_t(x)+A_t(x)\nabla\Phi_t(x).
    \label{eq:optimal_population_velocity}
\end{equation}
In what follows, we call \(A_t\) the mobility matrix because it maps the momentum
\(\nabla\Phi_t\) to the controlled part of the velocity,
\(v_t^*-f_t=A_t\nabla\Phi_t\). When \(A_t\) is singular, as for
underactuated systems, the control cannot move the state along the
directions in its null space.
Substitution into the remaining stationarity conditions yields the coupled
first-order optimality system
\begin{subequations}
\label{eq:density_optimality_system}
\begin{align}
    \partial_t\rho_t
    +\nabla\cdot\left(
        \rho_t\bigl(f_t+A_t\nabla\Phi_t\bigr)
    \right)
    &=0,
    \label{eq:density_optimality_continuity}
    \\
    \partial_t\Phi_t
    +f_t\cdot\nabla\Phi_t
    +\frac12\nabla\Phi_t^\top A_t\nabla\Phi_t
    +\frac{\delta F}{\delta\rho}[\rho_t]
    &=0,
    \label{eq:density_optimality_hj}
    \\
    \rho_0=\mu,
    \qquad
    \rho_T&=\nu.
    \label{eq:density_optimality_boundary}
\end{align}
\end{subequations}
Equation \eqref{eq:density_optimality_hj} is the Hamilton--Jacobi equation for
the control-affine action. The endpoint conditions are imposed on the density,
whereas \(\Phi\) is determined implicitly as part of the boundary-value
problem. When \(f_t=0\) and \(A_t=I_d\),
\eqref{eq:density_optimality_system} reduces to the generalized Wasserstein
optimality system used in \citet{chow_wasserstein_2019}.

\subsection{Hamiltonian system in density space}
\label{sec:background_density_hamiltonian}

We define the momentum through the Lagrangian of a single particle. A
particle at \(x\) can move with velocity \(\dot x\) only if
\(\dot x=f_t(x)+G_t(x)u\) for some control \(u\). The cheapest such control
defines the particle Lagrangian
\begin{equation}
    \ell_t(x,\dot x)
    :=
    \inf_{u\in\mathbb R^m}
    \Bigl\{
        \tfrac12u^\top R_t(x)u
        \;:\;
        G_t(x)u=\dot x-f_t(x)
    \Bigr\}
    =
    \begin{cases}
        \tfrac12(\dot x-f_t)^\top A_t^{+}(\dot x-f_t),
        & \dot x-f_t\in\operatorname{range}A_t(x),\\
        +\infty, & \text{otherwise},
    \end{cases}
    \label{eq:particle_lagrangian}
\end{equation}
where \(A_t^{+}\) is the Moore--Penrose pseudoinverse of the mobility matrix
\eqref{eq:control_mobility_matrix} and \(\operatorname{range}A_t=
\operatorname{range}G_t\). Minimizing the action
\eqref{eq:control_affine_action_problem} over the controls that produce a
given velocity field \(v_t\) gives
\(\int_0^T[\int\ell_t(x,v_t(x))\,d\rho_t(x)-F[\rho_t]]\,dt\), so
\(\ell_t\) is the kinetic part of the action written in terms of velocity.
As in classical mechanics, the momentum is
\(p=\partial\ell_t/\partial\dot x\in\mathbb R^d\), and the reduced
Hamiltonian is the Legendre transform of \(\ell_t\) in the velocity:
\begin{equation}
    H_t(x,p)
    :=
    \sup_{\dot x\in\mathbb R^d}
    \bigl\{p^\top\dot x-\ell_t(x,\dot x)\bigr\}
    =
    \sup_{u\in\mathbb R^m}
    \bigl\{p^\top(f_t+G_tu)-\tfrac12u^\top R_tu\bigr\}
    =
    p^\top f_t(x)
    +\frac12p^\top A_t(x)p.
    \label{eq:reduced_state_hamiltonian}
\end{equation}
The first-order condition of the supremum is
\(p=\partial\ell_t/\partial\dot x\). The supremum is attained at the control
\(u=R_t^{-1}G_t^\top p\), that is, at the velocity
\(\dot x=\nabla_pH_t(x,p)=f_t(x)+A_t(x)p\). If \(A_t(x)\) is invertible,
\(p=\partial\ell_t/\partial\dot x=A_t(x)^{-1}(\dot x-f_t(x))\), and
this relation can be inverted for the velocity. If \(A_t(x)\) is singular,
as for underactuated systems, \(\ell_t\) is finite only for
\(\dot x-f_t\in\operatorname{range}A_t(x)\), so its derivative is
defined only along those directions. The relation
\(p=\partial\ell_t/\partial\dot x\) then holds in the sense of the
subdifferential,
\(p\in A_t^{+}(\dot x-f_t)+\ker A_t(x)\): the velocity determines only
the component of \(p\) in \(\operatorname{range}A_t(x)\), and the
component in \(\ker A_t(x)=\ker G_t(x)^\top\) does not affect the
velocity at that instant. Comparing with \eqref{eq:optimal_population_velocity}, the optimal
velocity field corresponds to the momentum \(p=\nabla\Phi_t(x)\).
The corresponding density-space
Hamiltonian is
\begin{equation}
    \mathcal H_t[\rho,\Phi]
    :=
    \int_{\mathbb R^d}
    H_t\bigl(x,\nabla\Phi(x)\bigr)\,d\rho(x)
    +F[\rho].
    \label{eq:density_space_hamiltonian}
\end{equation}
Its first variations are
\begin{align}
    \frac{\delta\mathcal H_t}{\delta\rho}[\rho,\Phi]
    &=
    H_t\bigl(x,\nabla\Phi\bigr)
    +\frac{\delta F}{\delta\rho}[\rho],
    \label{eq:density_hamiltonian_rho_variation}
    \\
    \frac{\delta\mathcal H_t}{\delta\Phi}[\rho,\Phi]
    &=
    -\nabla\cdot\left(
        \rho\bigl(f_t+A_t\nabla\Phi\bigr)
    \right),
    \label{eq:density_hamiltonian_phi_variation}
\end{align}
where the second follows by integrating by parts against a test function and
using \(\nabla_pH_t(x,p)=f_t(x)+A_t(x)p\).
Therefore, \eqref{eq:density_optimality_system} has the canonical form
\begin{subequations}
\label{eq:Hbvp}
\begin{align}
    \partial_t\rho_t
    &=
    \frac{\delta\mathcal H_t}{\delta\Phi}
    [\rho_t,\Phi_t],
    \label{eq:Hbvp_rho}
    \\
    \partial_t\Phi_t
    &=
    -\frac{\delta\mathcal H_t}{\delta\rho}
    [\rho_t,\Phi_t],
    \label{eq:Hbvp_phi}
    \\
    \rho_0&=\mu,
    \qquad
    \rho_T=\nu.
    \label{eq:Hbvp_boundary}
\end{align}
\end{subequations}
We refer to \eqref{eq:Hbvp} as the density Hamiltonian boundary-value problem.
It is infinite-dimensional because the canonical variables are the density
\(\rho_t\) and the potential \(\Phi_t\), rather than a finite-dimensional
state and costate.

\subsection{Particle Hamiltonian dynamics}
\label{sec:background_particle_hamiltonian}

The density Hamiltonian system admits a characteristic representation. Let
\(Q_0\sim\mu\), and \(Q_t\sim\rho_t\), and define the characteristic momentum
\begin{equation}
    P_t
    :=
    \nabla\Phi_t(Q_t).
    \label{eq:particle_costate_definition}
\end{equation}
The position characteristic is
\begin{equation}
    \dot Q_t
    =
    \nabla_pH_t(Q_t,P_t)
    =
    f_t(Q_t)+A_t(Q_t)P_t.
    \label{eq:general_particle_position}
\end{equation}
The corresponding control along the characteristic is
\begin{equation}
    U_t
    :=
    u_t^*(Q_t)
    =
    R_t(Q_t)^{-1}G_t(Q_t)^\top P_t,
    \qquad
    \dot Q_t=f_t(Q_t)+G_t(Q_t)U_t.
    \label{eq:particle_optimal_control}
\end{equation}
Differentiating \eqref{eq:particle_costate_definition} along the characteristic
and using \eqref{eq:density_optimality_hj} gives
\begin{align}
    \dot P_t
    =&
    -\nabla_xH_t(Q_t,P_t)
    -\nabla_x\frac{\delta F}{\delta\rho}[\rho_t](Q_t).
\nonumber\\
    =&
    -D f_t(Q_t)^\top P_t
    -\frac12
    \nabla_x\left[
        P_t^\top A_t(x)P_t
    \right]_{x=Q_t}
    -\nabla_x\frac{\delta F}{\delta\rho}[\rho_t](Q_t).
    \label{eq:general_particle_momentum_expanded}
\end{align}
Thus the particle system is
\begin{subequations}
\label{eq:particle_hamiltonian_bvp}
\begin{align}
    \dot Q_t
    &=
    f_t(Q_t)+A_t(Q_t)P_t,
    \label{eq:part_ham_pos}
    \\
    \dot P_t
    &=
    -\nabla_xH_t(Q_t,P_t)
    -\nabla_x\frac{\delta F}{\delta\rho}[\rho_t](Q_t),
    \label{eq:part_ham_mom}
    \\
    \rho_t
    &=
    \operatorname{Law}(Q_t),
    \label{eq:part_ham_law}
    \\
    \operatorname{Law}(Q_0)
    &=
    \mu,
    \qquad
    \operatorname{Law}(Q_T)=\nu.
    \label{eq:particle_distributional_boundary}
\end{align}
\end{subequations}
If \(F\) depends on \(\rho_t\), then
\eqref{eq:particle_hamiltonian_bvp} is a mean-field Hamiltonian system: the
momentum of each particle depends on the law of the entire ensemble
\begin{align}
-\nabla_x\frac{\delta F}{\delta\rho}[\rho_t](Q_t)
={}&
-\kappa_0\nabla V(Q_t)
-\kappa_1
\nabla_x\left[
    U(\rho_t)+\rho_tU'(\rho_t)
\right](Q_t)-
\kappa_2\nabla(W*\rho_t)(Q_t).
\label{eq:explicit_particle_force}
\end{align}

\paragraph{Momentum, control, and velocity.}
Along a characteristic, the three particle quantities are
\begin{equation}
    P_t=\nabla\Phi_t(Q_t)\in\mathbb R^d,
    \qquad
    U_t=R_t^{-1}G_t^\top P_t\in\mathbb R^m,
    \qquad
    \dot Q_t=f_t+G_tU_t=f_t+A_tP_t\in\mathbb R^d,
    \label{eq:momentum_control_velocity}
\end{equation}
with all coefficients evaluated at \(Q_t\). The momentum is dual to the
velocity through \eqref{eq:reduced_state_hamiltonian}, and the control is
obtained by projecting the momentum onto the actuated directions,
\(G_t^\top P_t\), and weighting by \(R_t^{-1}\). The three
quantities coincide only when \(f_t=0\) and \(G_t=R_t=I_d\). For
underactuated systems, the components of \(P_t\) in \(\ker G_t^\top\) enter
neither the control nor the velocity directly; they act only through the
momentum equation \eqref{eq:part_ham_mom}. For example, for the double
integrator \(\dot q=v\), \(\dot v=u\) with \(R=I\), the momentum is
\(P_t=(P_{q,t},P_{v,t})\), the control is \(U_t=P_{v,t}\), and the velocity
is \((v_t,P_{v,t})\); \(P_q\) affects the motion only through
\(\dot P_{v,t}=-P_{q,t}\).

After eliminating the control, the running
quadratic cost can be written as
\begin{equation}
    \frac12U_t^\top R_t(Q_t)U_t
    =
    \ell_t(Q_t,\dot Q_t)
    =
    \frac12P_t^\top A_t(Q_t)P_t.
    \label{eq:particle_reduced_control_cost}
\end{equation}
Accordingly, the reduced particle dynamics and the action depend on \(G_t\) and
\(R_t\) only through \(A_t=G_tR_t^{-1}G_t^\top\); the individual matrices are
needed only when the control \(U_t\) itself must be reconstructed.

\subsection{Shooting formulation}
\label{sec:background_shooting}

The endpoint conditions in \eqref{eq:particle_hamiltonian_bvp} prescribe the
law of the position at \(t=0\) and \(t=T\), but they do not prescribe the
initial momentum. This gives a distributional Hamiltonian boundary-value
problem. Shooting replaces it by an initial-value problem whose unknown is a
state-dependent initial momentum map.

Let
\[
    \mathcal T:\mathbb R^d\to\mathbb R^d
\]
be an initial momentum map. For \(Q_0\sim\mu\), set
\begin{equation}
    P_0=\mathcal T(Q_0)
    \label{eq:single_shooting_initial_momentum}
\end{equation}
and solve \eqref{eq:particle_hamiltonian_bvp} forward as an initial-value
problem. We denote the resulting process by
\((Q_t^{\mathcal T},P_t^{\mathcal T})\) and its position law by
\begin{equation}
    \rho_t^{\mathcal T}
    :=
    \operatorname{Law}(Q_t^{\mathcal T}).
    \label{eq:single_shooting_induced_density}
\end{equation}
The exact single-shooting condition is
\begin{equation}
    \rho_T^{\mathcal T}
    =
    \operatorname{Law}(Q_T^{\mathcal T})
    =
    \nu.
    \label{eq:control_affine_single_shooting_terminal}
\end{equation}
The corresponding reduced action is
\begin{equation}
    \mathcal A_{\mathrm{sing \, s}}(\mathcal T)
    :=
    \int_0^T
    \left[
        \frac12
        \mathbb E\left[
            (P_t^{\mathcal T})^\top
            A_t(Q_t^{\mathcal T})
            P_t^{\mathcal T}
        \right]
        -F[\rho_t^{\mathcal T}]
    \right]dt.
    \label{eq:control_affine_single_shooting_action}
\end{equation}
Under the smoothness assumptions leading to
\eqref{eq:density_optimality_system}, the original minimizer is 
among the Hamiltonian extremals through the constrained shooting problem
\begin{equation}
\begin{aligned}
    \inf_{\mathcal T}\quad
    &\mathcal A_{\mathrm{sing \, s}}(\mathcal T),
    \\
    \text{subject to}\quad
    &\operatorname{Law}(Q_T^{\mathcal T})=\nu,
\end{aligned}
\label{eq:control_affine_single_shooting_problem}
\end{equation}
where \((Q_t^{\mathcal T},P_t^{\mathcal T})\) is generated by the prescribed
particle Hamiltonian system. A necessary condition for a minimizer 
is
\(
\mathcal T=\nabla\Phi_0
\)
\(\mu\)-almost everywhere. An arbitrary momentum map defines a valid particle
Hamiltonian initial-value problem, but it might not be a minimizer.

For nonlinear dynamics, the terminal law can be sensitive to the initial
momentum. The multiple-shooting construction in
Section~\ref{sec:shooting_formulation} introduces intermediate momentum maps
to address this sensitivity.

%% file: sections_ms/formulation_nonlinear.tex
\section{Neural multiple-shooting formulation}
\label{sec:shooting_formulation}

The single-shooting problem \eqref{eq:control_affine_single_shooting_problem}
learns one initial momentum field and propagates the particle Hamiltonian
system over the full horizon. It is well known that single-shooting schemes are sensitive to the initial
momentum \citep[Chapter~7]{ascher_petzold_computer_1998}. We introduce intermediate momentum fields to
adjust the path at shooting interfaces while retaining the prescribed
equations on each segment.

\subsection{From classical shooting variables to momentum fields}
\label{sec:classical_momentum_comparison}

In classical point-to-point multiple shooting, applied to a phase-space
boundary-value problem, every trajectory has an assigned endpoint, and
independent position and momentum vectors are introduced as unknowns at
the shooting interfaces. Each segment is integrated from its own initial
data, and matching equations require its terminal position and momentum to
agree with the initial data of the next segment; these equations are
solved together with the boundary conditions
\citep[Chapter~7]{ascher_petzold_computer_1998}.

In the distributional problem \eqref{eq:particle_hamiltonian_bvp} this
construction has no direct counterpart. Only the terminal law is
prescribed, so no trajectory has an assigned endpoint, and the analogue of
an interface state is the intermediate law \(\rho_{t_k}\) together with the
position each particle occupies in it, that is, a coupling between
consecutive laws. Neither is known in advance. Continuation multiple
shooting introduces them on a spatial mesh, where the interface unknowns
are grid functions; it has been developed for the Wasserstein geodesic
\citep{cui_continuation_2026}. Most neural methods avoid interfaces and
instead learn one object over the whole space--time domain: a transport map
\citep{fan_neural_2023,huang_bridging_2023}, a velocity field
\citep{koshizuka_neural_2023}, the potential \(\Phi\)
\citep{lin_alternating_2021,neklyudov_computational_2023}, or the path of
laws itself \citep{hernandez_pdpo_2025}. Optimality is then imposed through
the training objective rather than through the characteristic equations,
and for rank-deficient \(G_t\) a learned velocity field or path must also
remain within the admissible velocities, an affine subspace
\eqref{eq:particle_lagrangian}. Neural shooting \citep{liu_learning_2021}
does integrate the characteristic equations, but from a single learned
initial field over the whole horizon, which leaves it exposed to the
sensitivity described above.

Our construction introduces neither intermediate laws nor pairings, and it
does not learn a field over the whole domain. The only shooting variables
are the momentum fields \(\mathcal T_k\), the counterparts of
\(\nabla\Phi_{t_k}\) at the \(K\) shooting times, evaluated at the positions
to which the flow has carried each particle. Between shooting times the
prescribed Hamiltonian equations are integrated, so the first-order
conditions hold within each segment up to integration error and can fail
only at the interfaces. The intermediate laws are generated by these
equations, each particle stays labeled by its source point, the actuation
is restricted through the mobility \(A_t\) on every segment, and the
population forces are evaluated on the same propagated ensemble. Position
continuity is therefore built into the sequential propagation and needs no
matching equations. Momentum continuity remains, but as a condition on
fields that must hold for \(\mu\)-almost every source point, rather than a
finite system of equations. We impose it through a penalty, together with a
discrepancy between the terminal and target laws that requires no particle
pairings (Section~\ref{sec:neural_shooting_maps}); the interface defect
\eqref{eq:momentum_defect} measures how far each interface is from
continuity, and Section~\ref{sec:experiment_replay} tests how far the
learned solutions are from a single solution over the whole horizon.

Because positions are passed from one segment to the next, the segments
remain coupled. Changing an earlier momentum field changes the positions at
which later fields are evaluated, so the construction does not decouple the
segment integrations or remove long-horizon gradient dependence.

\subsection{Momentum multiple shooting}
\label{sec:momentum_multiple_shooting}

Let
\begin{equation}
    0=t_0<t_1<\cdots<t_K=T
    \label{eq:shooting_partition}
\end{equation}
be a partition of the time interval. We introduce a momentum map at the left
endpoint of each segment,
\begin{equation}
    \mathcal T_k:\mathbb R^d\to\mathbb R^d,
    \qquad
    k=0,\ldots,K-1,
    \label{eq:segment_momentum_fields}
\end{equation}
and write
\[
\boldsymbol{\mathcal T}
=
(\mathcal T_0,\ldots,\mathcal T_{K-1}).
\]

The recursion starts by sampling the source distribution and evaluating
the first momentum field:
\begin{equation}
    Q_{t_0}^{\boldsymbol{\mathcal T}}(x)=x,
    \qquad
    P_{t_0^+}^{\boldsymbol{\mathcal T}}(x)=\mathcal T_0(x),
    \qquad
    x\sim\mu.
    \label{eq:ms_initial_conditions}
\end{equation}
On each segment \(k=0,\ldots,K-1\), we solve the prescribed particle
equations for \(t\in(t_k,t_{k+1})\), with the one-sided endpoint values
supplied by the recursion:
\begin{subequations}
\label{eq:multiple_shooting_segment}
\begin{align}
    \frac{d}{dt}Q_t^{\boldsymbol{\mathcal T}}(x)
    &=
    f_t\bigl(Q_t^{\boldsymbol{\mathcal T}}(x)\bigr)
    +A_t\bigl(Q_t^{\boldsymbol{\mathcal T}}(x)\bigr)
    P_t^{\boldsymbol{\mathcal T}}(x),
    \label{eq:ms_position}
    \\
    \frac{d}{dt}P_t^{\boldsymbol{\mathcal T}}(x)
    &=
    -\nabla_xH_t\bigl(
        Q_t^{\boldsymbol{\mathcal T}}(x),
        P_t^{\boldsymbol{\mathcal T}}(x)
    \bigr)
    -\nabla_x\frac{\delta F}{\delta\rho}
    [\rho_t^{\boldsymbol{\mathcal T}}]
    \bigl(Q_t^{\boldsymbol{\mathcal T}}(x)\bigr),
    \label{eq:ms_momentum}
    \\
    \rho_t^{\boldsymbol{\mathcal T}}
    &=
    (Q_t^{\boldsymbol{\mathcal T}})_\#\mu.
    \label{eq:ms_density}
\end{align}
\end{subequations}
At every interior shooting time, the position is passed continuously to the
next segment and the momentum is reinitialized:
\begin{equation}
    Q_{t_k^+}^{\boldsymbol{\mathcal T}}(x)
    =
    Q_{t_k^-}^{\boldsymbol{\mathcal T}}(x),
    \qquad
    P_{t_k^+}^{\boldsymbol{\mathcal T}}(x)
    =
    \mathcal T_k\bigl(Q_{t_k}^{\boldsymbol{\mathcal T}}(x)\bigr),
    \quad
    k=1,\ldots,K-1.
    \label{eq:ms_reset}
\end{equation}
We call \eqref{eq:ms_reset} the \emph{momentum reset} at \(t_k\).
Between shooting times every particle follows the prescribed particle
Hamiltonian equations with control \(u_t=R_t^{-1}G_t^\top P_t\)
\eqref{eq:particle_optimal_control}, so the momentum maps enter only through
the momenta at \(t_0,\ldots,t_{K-1}\). The positions are continuous, but the
momentum may jump at the shooting times. We define the momentum defect at the
\(k\)-th interface by
\begin{equation}
    \Delta_k^{\boldsymbol{\mathcal T}}(x)
    :=
    P_{t_k^-}^{\boldsymbol{\mathcal T}}(x)
    -\mathcal T_k\bigl(Q_{t_k}^{\boldsymbol{\mathcal T}}(x)\bigr),
    \qquad
    k=1,\ldots,K-1.
    \label{eq:momentum_defect}
\end{equation}
\begin{proposition}[Joining the segments]\label{prop:joining}
Assume that on each segment the particle system
\eqref{eq:multiple_shooting_segment}, with population forces evaluated
through the law of the propagated ensemble, has a unique solution for any
initial positions and momenta, and that each segment is integrated exactly.
Let \((\bar Q_t,\bar P_t)\) solve \eqref{eq:part_ham_pos}--\eqref{eq:part_ham_law}
on \([0,T]\) from \(\bar Q_0(x)=x\), \(\bar P_0(x)=\mathcal T_0(x)\),
\(x\sim\mu\), without resets. Then
\((Q_t^{\boldsymbol{\mathcal T}},P_t^{\boldsymbol{\mathcal T}})=(\bar Q_t,\bar P_t)\)
for \(t\notin\{t_1,\ldots,t_{K-1}\}\) and \(\mu\)-a.e.\ \(x\) if and only if
\begin{equation}
    \Delta_k^{\boldsymbol{\mathcal T}}=0
    \quad \mu\text{-a.e.},
    \qquad
    k=1,\ldots,K-1.
    \label{eq:momentum_matching}
\end{equation}
If, in addition, \((Q_T^{\boldsymbol{\mathcal T}})_\#\mu=\nu\), then
\((\bar Q,\bar P)\) solves the boundary-value problem
\eqref{eq:particle_hamiltonian_bvp}.
\end{proposition}

\begin{proof}
Suppose the defects vanish and argue segment by segment. On \([t_0,t_1)\)
both processes solve the same initial-value problem, so they coincide by
uniqueness, and so do their laws. If they coincide on \([t_{k-1},t_k)\), the
positions agree at \(t_k\), and \(\Delta_k^{\boldsymbol{\mathcal T}}=0\) gives
\(P_{t_k^+}^{\boldsymbol{\mathcal T}}=P_{t_k^-}^{\boldsymbol{\mathcal T}}=\bar P_{t_k}\)
for \(\mu\)-a.e.\ \(x\). Both processes therefore start the next segment from
the same positions, momenta, and law, and uniqueness extends the agreement
to \([t_k,t_{k+1})\). Conversely, if the processes coincide away from the
shooting times, continuity of \(\bar P\) gives
\(P_{t_k^-}^{\boldsymbol{\mathcal T}}=\bar P_{t_k}=P_{t_k^+}^{\boldsymbol{\mathcal T}}
=\mathcal T_k(Q_{t_k}^{\boldsymbol{\mathcal T}})\), that is,
\(\Delta_k^{\boldsymbol{\mathcal T}}=0\). The last statement holds because
\(\bar Q_0\sim\mu\) and \(\bar Q_T=Q_T^{\boldsymbol{\mathcal T}}\).
\end{proof}

We evaluate the transport cost by summing the reduced action along the
segments:
\begin{align}
    \mathcal A_{\mathrm{ms}}(\boldsymbol{\mathcal T})
    :={}&
    \sum_{k=0}^{K-1}
    \int_{t_k}^{t_{k+1}}
    \left[
        \frac12
        \mathbb E_{x\sim\mu}
        \left[
            P_t^{\boldsymbol{\mathcal T}}(x)^\top
            A_t\bigl(Q_t^{\boldsymbol{\mathcal T}}(x)\bigr)
            P_t^{\boldsymbol{\mathcal T}}(x)
        \right]
        -F[\rho_t^{\boldsymbol{\mathcal T}}]
    \right]dt.
    \label{eq:multiple_shooting_action}
\end{align}
The exact multiple-shooting problem is
\begin{equation}
\begin{aligned}
    \inf_{\boldsymbol{\mathcal T}}\quad
    &\mathcal A_{\mathrm{ms}}(\boldsymbol{\mathcal T}),
    \\
    \text{subject to}\quad
    &\Delta_k^{\boldsymbol{\mathcal T}}=0
    \quad \mu\text{-a.e.},
    \qquad
    k=1,\ldots,K-1,
    \\
    &(Q_T^{\boldsymbol{\mathcal T}})_\#\mu=\nu.
\end{aligned}
\label{eq:multiple_shooting_constrained}
\end{equation}
By Proposition~\ref{prop:joining}, every feasible point of
\eqref{eq:multiple_shooting_constrained} gives a solution of the particle
system \eqref{eq:particle_hamiltonian_bvp}, including its endpoint laws, but
it need not be a global minimizer.

\begin{remark}\label{rem:admissible}
Every rollout defines an admissible transport, whether or not the interface
defects vanish. Averaging the particle controls
\(U_t=R_t^{-1}G_t^\top P_t^{\boldsymbol{\mathcal T}}\) over the particles at
each position gives a control field that moves \(\rho^{\boldsymbol{\mathcal T}}\)
according to \eqref{eq:control_affine_continuity}, and by Jensen's inequality
its action does not exceed \(\mathcal A_{\mathrm{ms}}(\boldsymbol{\mathcal T})\).
The learned action is therefore an upper bound on the minimal action for
transport from \(\mu\) to the attained terminal law
\(\rho_T^{\boldsymbol{\mathcal T}}\), but not to \(\nu\) unless the terminal
law is matched. This is why a learned control energy can fall below the
optimum while a terminal error remains
(Section~\ref{sec:control_affine_experiments}).
\end{remark}

\subsection{Penalized formulation and neural shooting maps}
\label{sec:neural_shooting_maps}

For optimization, we impose the terminal law and the interface condition
\eqref{eq:momentum_matching} through penalties.
The momentum-matching penalty measures the mean squared interface defect over
the source population, averaged over the \(K-1\) interfaces so that a fixed
weight \(\lambda_{\mathrm{mom}}\) is comparable across different numbers of
segments:
\begin{equation}
    \mathcal R_{\mathrm{mom}}(\boldsymbol{\mathcal T})
    :=
    \frac{1}{2(K-1)}
    \sum_{k=1}^{K-1}
    \mathbb E_{x\sim\mu}
    \left[
        \left\lVert
            \Delta_k^{\boldsymbol{\mathcal T}}(x)
        \right\rVert^2
    \right].
    \label{eq:interface_penalty}
\end{equation}
For terminal matching, let \(\mathsf S_\varepsilon\) denote the population
Sinkhorn divergence,
\begin{equation}
\mathsf S_\varepsilon(\alpha,\beta)
:=
\operatorname{OT}_\varepsilon(\alpha,\beta)
-\frac12\operatorname{OT}_\varepsilon(\alpha,\alpha)
-\frac12\operatorname{OT}_\varepsilon(\beta,\beta),
\label{eq:population_sinkhorn_divergence}
\end{equation}
where \(\operatorname{OT}_\varepsilon\) is the entropically regularized
transport cost with a symmetric quadratic ground cost and regularization
parameter \(\varepsilon>0\).

For \(\lambda_{\mathrm{mom}},\lambda_{\mathrm{term}}>0\), the population
objective is
\begin{align}
    \mathcal J_{\mathrm{ms}}(\boldsymbol{\mathcal T})
    :={}&
    \mathcal A_{\mathrm{ms}}(\boldsymbol{\mathcal T})
    +\lambda_{\mathrm{mom}}
    \mathcal R_{\mathrm{mom}}(\boldsymbol{\mathcal T}) +\lambda_{\mathrm{term}}
    \mathsf S_\varepsilon\left(
        (Q_T^{\boldsymbol{\mathcal T}})_\#\mu,
        \nu
    \right),
    \label{eq:multiple_shooting_penalized_objective}
\end{align}
and the regularized multiple-shooting problem is defined by
\begin{equation}
    \inf_{\boldsymbol{\mathcal T}}
    \mathcal J_{\mathrm{ms}}(\boldsymbol{\mathcal T}).
    \label{eq:multiple_shooting_penalized}
\end{equation}

\paragraph{Neural representation.}
We approximate each segmentwise momentum map independently by a neural network,
\begin{equation}
    \mathcal T_k(q)
    =
    \mathcal N_{\vartheta_k}(q),
    \qquad
    k=0,\ldots,K-1,
    \label{eq:neural_momentum_maps}
\end{equation}
and collect the parameters as
\[
\vartheta=(\vartheta_0,\ldots,\vartheta_{K-1}).
\]
The forward recursion has the form
\begin{equation}
\begin{aligned}
    P_{t_k^+}^{\vartheta}
    &=
    \mathcal N_{\vartheta_k}(Q_{t_k}^{\vartheta}),
    \\
    (Q_{t_{k+1}}^{\vartheta},P_{t_{k+1}^-}^{\vartheta})
    &=
    \mathcal S_{t_k,t_{k+1}}^{H,F}
    \left(
        Q_{t_k}^{\vartheta},
        P_{t_k^+}^{\vartheta};
        \rho^{\vartheta}
    \right).
\end{aligned}
\label{eq:neural_hamiltonian_propagator}
\end{equation}
Here the momentum network is evaluated at the particle's current position,
and \(\mathcal S_{t_k,t_{k+1}}^{H,F}\)
denotes the solution operator of the prescribed particle Hamiltonian system on
the \(k\)-th segment. Its dependence on
\(\rho^{\vartheta}\)
is explicit when \(F\) contains internal or interaction energies. The force
on a particle then depends on the evolving population, coupling the ensemble
during integration. Figure~\ref{fig:hamiltonian_neural_propagator}
illustrates this recursion. Substituting \eqref{eq:neural_momentum_maps} into
\eqref{eq:multiple_shooting_penalized_objective} gives the training problem
\begin{equation}
    \inf_{\vartheta}
    \mathcal J_{\mathrm{ms}}(\boldsymbol{\mathcal T}_{\vartheta}).
    \label{eq:neural_multiple_shooting_problem}
\end{equation}
Along a smooth optimal flow the momentum is the gradient of the
Hamilton--Jacobi potential, \(P_t=\nabla\Phi_t(Q_t)\), so the exact map is
\(\mathcal T_k=\nabla\Phi_{t_k}\). Our networks do not impose this gradient
structure.

\subsection{How the resets propagate errors}
\label{sec:reset_error_propagation}

The resets change how errors move through the rollout. Suppose a
particle reaches \(t_k\) with a small position error \(\delta q\). Because
the reset recomputes the momentum from the current position, the outgoing
momentum changes by \(\nabla\mathcal T_k\,\delta q\), and the momentum error
accumulated on the previous segment is discarded. Writing
\(\Psi^{(k)}_{qq}\) and \(\Psi^{(k)}_{qp}\) for the blocks of the linearized
flow over the \(k\)-th segment, the error at \(t_{k+1}\) is
\begin{equation}
    \delta q_{t_{k+1}}
    =
    \bigl(\Psi^{(k)}_{qq}+\Psi^{(k)}_{qp}\nabla\mathcal T_k\bigr)\,
    \delta q_{t_k}.
    \label{eq:closed_loop_transfer}
\end{equation}
An error in the initial momentum therefore affects the terminal positions
only through the position error it creates at \(t_1\), which is then passed
on one segment at a time. Without the resets, the same error is carried by
the Hamiltonian flow over the whole horizon.
Section~\ref{sec:experiment_replay} measures this difference on trained
models, and Appendix~\ref{sec:appendix_di_segment_sensitivity} computes the
segment sensitivities in closed form for the double integrator.

%% file: sections_ms/algo_ms_nonlinear.tex
\section{Algorithm}
\label{sec:algo}

We optimize \eqref{eq:neural_multiple_shooting_problem} by differentiating
an empirical action, terminal discrepancy, and interface penalty through the
full particle rollout. This section specifies the training loop, continuation
schedule, and initialization of the momentum maps.

\subsection{Neural multiple-shooting training loop}
\label{sec:algorithm_optimization}

At each optimization step, independently sample source and target batches:
\begin{equation}
    X_0
    =
    \{x_0^{i}\}_{i=1}^{N_\mu}
    \sim\mu,
    \qquad
    Y
    =
    \{y^{j}\}_{j=1}^{N_\nu}
    \sim\nu.
    \label{eq:optimization_batches}
\end{equation}
Set \(Q_{t_0}^i=x_0^i\) and propagate the source particles as an ensemble.
Their empirical position law and terminal batch are
\(
\widehat\rho_t^\vartheta=\frac{1}{N_\mu}\sum_{i=1}^{N_\mu}\delta_{Q_t^i},
\) and \(
X_T^\vartheta=\{Q_T^i\}_{i=1}^{N_\mu}.
\)
The dependence of \(Q_t^i,P_t^i\) on \(\vartheta\) and the continuation iteration
is suppressed below. At the beginning of segment \(k\), set
\begin{equation}
    P_{t_k^+}^{i}
    =
    \mathcal N_{\vartheta_k}
    \left(Q_{t_k}^{i}\right).
    \label{eq:algorithm_momentum_reset}
\end{equation}
For \(k\geq1\), the incoming momentum
\(
P_{t_k^-}^{i}
\)
is retained and compared with the outgoing momentum at the same continuous
position \(Q_{t_k}^i\). The ensemble is then integrated using the continued
particle equations \eqref{eq:continued_particle_dynamics}. Interaction
forces couple the particles during this integration. The scales
\(\eta_e,\gamma_e\in[0,1]\) and the momentum weight
\(\lambda_{\mathrm{mom},e}\) entering this step are supplied by continuation
schedules, described in \cref{sec:algorithm_continuation}.

The empirical objective is
\begin{align}
    \widehat{\mathcal J}_e(\vartheta)
    :={}&
    \widehat{\mathcal K}_e(\vartheta)
    -\gamma_e\widehat{\mathcal V}_e(\vartheta)
    +\lambda_{\mathrm{term}}
    \widehat{\mathsf S}_\varepsilon
    \left(X_T^\vartheta,Y\right)
    \nonumber\\
    &+
    \lambda_{\mathrm{mom},e}
    \widehat{\mathcal R}_{\mathrm{mom}}(\vartheta),
    \label{eq:empirical_training_objective}
\end{align}
where
\begin{align}
    \widehat{\mathcal K}_e(\vartheta)
    :={}&
    \sum_{k=0}^{K-1}
    \int_{t_k}^{t_{k+1}}
    \frac{1}{2N_\mu}
    \sum_{i=1}^{N_\mu}
    \left(P_t^{i}\right)^\top
    A_{t,e}\left(Q_t^{i}\right)
    P_t^{i}
    \,dt,
    \label{eq:empirical_kinetic}
    \\
    \widehat{\mathcal V}_e(\vartheta)
    :={}&
    \sum_{k=0}^{K-1}
    \int_{t_k}^{t_{k+1}}
    \widehat F[\widehat\rho_t^\vartheta]dt,
    \label{eq:empirical_potential}
    \\
    \widehat{\mathcal R}_{\mathrm{mom}}(\vartheta)
    :={}&
    \frac{1}{2(K-1)N_\mu}
    \sum_{k=1}^{K-1}
    \sum_{i=1}^{N_\mu}
    \left\lVert
        P_{t_k^-}^{i}
        -\mathcal N_{\vartheta_k}
        \left(Q_{t_k}^{i}\right)
    \right\rVert^2.
    \label{eq:empirical_momentum_penalty}
\end{align}
The kinetic term \(\widehat{\mathcal K}_e\) and potential term
\(\widehat{\mathcal V}_e\) are quadrature approximations of the continued
action along the numerical rollout, with \(\widehat F\) the particle
approximation of the potential energy. External and interaction energies
are evaluated directly from the particles; an internal energy uses the
Gaussian kernel density estimate
\(\widehat\rho_\sigma[Q](q)=N_\mu^{-1}\sum_{i}\varphi_\sigma(q-Q^{(i)})\)
with bandwidth \(\sigma\), whose dependence on the particle positions is
retained during differentiation. The
empirical Sinkhorn divergence is the population divergence
\eqref{eq:population_sinkhorn_divergence} evaluated on the terminal and
target empirical measures,
\[
\widehat{\mathsf S}_\varepsilon(X_T^\vartheta,Y)
=\mathsf S_\varepsilon\left(
\widehat\rho_T^\vartheta,\frac{1}{N_\nu}\sum_{j=1}^{N_\nu}\delta_{y^j}
\right),
\]
so only the terminal distribution is matched and no intermediate target
marginals are required. The momentum penalty \(\widehat{\mathcal R}_{\mathrm{mom}}\)
is the mean squared interface defect over the \(K-1\) interior interfaces. The
terminal weight \(\lambda_{\mathrm{term}}>0\) is fixed, while
\(\lambda_{\mathrm{mom},e}\) may increase during training.

Once \(\eta_e=\gamma_e=1\), this objective approximates
\eqref{eq:multiple_shooting_penalized_objective} up to particle sampling,
potential estimation, and numerical integration. If \(F=0\), we set
\(\gamma_e=1\). Algorithm~\ref{alg:action_sinkhorn_training} collects the
full loop.

\begin{algorithm}[t]
\caption{Continuation neural multiple shooting for control-affine optimal transport}
\label{alg:action_sinkhorn_training}
\begin{algorithmic}[1]
\Require Initial and terminal distributions \(\mu,\nu\), target drift \(f_t\), mobility \(A_t\), and potential energy \(F\), shooting times \(0=t_0<\cdots<t_K=T\), momentum networks
\(\boldsymbol{\mathcal N}_\vartheta=(\mathcal N_{\vartheta_0},\ldots,\mathcal N_{\vartheta_{K-1}})\),
optimizer, iterations \(E\), solver steps per segment \(L\), batch sizes \(N_\mu,N_\nu\),
terminal weight \(\lambda_{\mathrm{term}}\), and Sinkhorn parameter \(\varepsilon\)
\Require Schedules \(\mathsf{DynamicsScale}\), \(\mathsf{PotentialScale}\),
and \(\mathsf{MomentumWeight}\) (see \cref{sec:algorithm_continuation}), with
dynamics and potential continuation completed before the final iteration

\State Initialize \(\vartheta\) by minimizing
\(\mathcal L_{\mathrm{init}}\) in \eqref{eq:initialization_loss}
(\cref{sec:algorithm_geodesic_initialization})

\For{\(e=0,\ldots,E-1\)}
    \State Set
    \(\eta_e\gets\mathsf{DynamicsScale}(e)\),
    \(\gamma_e\gets\mathsf{PotentialScale}(e)\)
    \State Set
    \(\lambda_{\mathrm{mom},e}
    \gets\mathsf{MomentumWeight}(e)\)
    \State Sample
    \(X_0=\{x_0^{(i)}\}_{i=1}^{N_\mu}\sim\mu\)
    and
    \(Y=\{y^{(j)}\}_{j=1}^{N_\nu}\sim\nu\)
    \State Set \(Q_{t_0}^\vartheta\gets X_0\)
    \State Initialize
    \(\widehat{\mathcal K}_e\gets0\),
    \(\widehat{\mathcal V}_e\gets0\), and
    \(\widehat{\mathcal R}_{\mathrm{mom}}\gets0\)

    \For{\(k=0,\ldots,K-1\)}
        \State Predict the outgoing segment momentum
        \[
            P_{t_k^+}^\vartheta
            \gets
            \mathcal N_{\vartheta_k}(Q_{t_k}^\vartheta).
        \]
        \If{\(k\geq1\)}
            \State Accumulate
            \[
                \widehat{\mathcal R}_{\mathrm{mom}}
                \gets
                \widehat{\mathcal R}_{\mathrm{mom}}
                +\frac{1}{2(K-1)N_\mu}
                \left\lVert
                    P_{t_k^-}^\vartheta-P_{t_k^+}^\vartheta
                \right\rVert_F^2.
            \]
        \EndIf
        \State Integrate
        \eqref{eq:continued_particle_dynamics} from \(t_k\) to
        \(t_{k+1}\) using \(L\) fixed solver steps and initial data
        \((Q_{t_k}^\vartheta,P_{t_k^+}^\vartheta)\)
        \State Accumulate the quadrature approximations of
        \(\widehat{\mathcal K}_e\) and
        \(\widehat{\mathcal V}_e\)
        \State Store
        \((Q_{t_{k+1}}^\vartheta,P_{t_{k+1}^-}^\vartheta)\)
    \EndFor

    \State Set \(X_T^\vartheta\gets Q_T^\vartheta\)
    \State Compute
    \(
    \widehat{\mathsf S}_\varepsilon
    \gets
    \widehat{\mathsf S}_\varepsilon(X_T^\vartheta,Y)
    \)
    \State Form \(\widehat{\mathcal J}_e\) using
    \eqref{eq:empirical_training_objective}
    \State Compute
    \(g_e\gets\nabla_\vartheta\widehat{\mathcal J}_e\)
    by differentiating through the complete rollout

    \State Update \(\vartheta\gets\mathsf{Opt}(\vartheta,g_e)\)
\EndFor

\State \Return trained momentum networks
\(\boldsymbol{\mathcal N}_\vartheta\)
\end{algorithmic}
\end{algorithm}

\subsection{Continuation to the target Hamiltonian}
\label{sec:algorithm_continuation}

The schedules in Algorithm~\ref{alg:action_sinkhorn_training} interpolate
between a tractable reference system and the target Hamiltonian. Introducing
the target forces abruptly can move particles away from the reference paths.
A later shooting network is then evaluated at positions poorly represented
during initialization, and its momentum predictions can displace subsequent
segments further. Continuation allows the fields to adapt as the dynamics and
the positions at shooting interfaces change.

At training iteration \(e\), let \(\eta_e,\gamma_e\in[0,1]\) and define
\begin{subequations}
\label{eq:hamiltonian_continuation_components}
\begin{align}
    f_{t,e}(x)
    &:={}
    \eta_e f_t(x),
    \label{eq:continued_drift}
    \\
    A_{t,e}(x)
    &:={}
    (1-\eta_e)I_d+\eta_e A_t(x),
    \label{eq:continued_mobility}
    \\
    F_e[\rho]
    &:={}
    \gamma_e F[\rho].
    \label{eq:continued_potential}
\end{align}
\end{subequations}

At \(\eta_e=\gamma_e=0\), the particle system describes the geodesic
reference problem. At \(\eta_e=\gamma_e=1\), it recovers the target dynamics
and potential. The intermediate systems serve as an optimization homotopy
and need not represent the original physical control model. In particular,
when the target mobility is rank deficient, the identity contribution
provides additional directions of motion for \(\eta_e<1\); these disappear
at the end of continuation.

The parameters \(\eta_e\) and \(\gamma_e\) change the Hamiltonian, whereas
the momentum weight \(\lambda_{\mathrm{mom},e}\) controls the penalty for
interface discontinuities. Increasing that weight encourages matching
without changing the segment equations. Completing the continuation
recovers the target equations but does not guarantee successful optimization
or exact matching. The expanded dynamics and example schedules are given in
Appendix~\ref{sec:algorithm_continuation_details}.

\subsection{Geodesic initialization}
\label{sec:algorithm_geodesic_initialization}

The \textsc{Initialize} step of Algorithm~\ref{alg:action_sinkhorn_training}
sets the momentum maps from a geodesic reference transport. We initialize them
using optimal-transport conditional flow matching
\citep{tong_improving_2023}. A discrete transport coupling between
source and target minibatches supplies pairs \((x,y)\). Each pair defines
a straight reference path \(m_t=(1-t/T)x+(t/T)y\), with constant velocity
\((y-x)/T\). For the reference Hamiltonian with zero drift, identity mobility,
and no potential, velocity equals momentum. We therefore regress the
\(k\)-th network at positions near \(m_{t_k}\) against \((y-x)/T\).
For an underactuated target this assigns momentum in every coordinate,
including directions that the target mobility \(A_t\) cannot actuate; it is
consistent only with the reference system \(A_t=I_d\). The mobility
continuation \eqref{eq:continued_mobility} then removes those directions
gradually, so the momentum fields adapt as motion becomes restricted to the
actuated directions.

This regression supplies approximate reference momentum fields; it does not
solve the population transport problem exactly. The minibatch couplings are
used only for initialization. Subsequent refinement matches the terminal
distribution without retaining those particle assignments.
Appendix~\ref{sec:algorithm_initialization} gives the sampling construction,
Gaussian perturbation, and regression loss.

\subsection{Differentiable integration and computational structure}
\label{sec:algorithm_architecture}

We use one independent neural network per shooting segment,
\begin{equation}
    \mathcal N_{\vartheta_k}:\mathbb R^d\to\mathbb R^d,
    \qquad k=0,\ldots,K-1.
    \label{eq:independent_momentum_networks}
\end{equation}
For a fixed architecture per network, the parameter count grows linearly
with \(K\). Each network is evaluated at its shooting interface; between
interfaces, a numerical solver integrates the prescribed Hamiltonian
vector field.

We use fixed-step explicit integrators, forward Euler or classical
fourth-order Runge--Kutta (RK4), with \(L\) steps per segment and step size
\(h_k=(t_{k+1}-t_k)/L\); the solver used in each experiment is stated with
its results. Action quadrature uses the same time grid.
For population-dependent forces, each RK stage evaluates the force using
the corresponding stage ensemble.

Automatic differentiation propagates the objective gradient through all
solver stages and momentum resets, so the gradients retain dependence
across segments (Section~\ref{sec:classical_momentum_comparison}).
Each shooting network is a multilayer perceptron with SELU activations;
widths, depths, and all other settings are listed in
Appendix~\ref{sec:appendix_experimental_setup}.

\paragraph{Computational cost}
One training iteration integrates \(K\) segments of \(L\) steps each, so
with an integrator of \(s\) stages (\(s=1\) for Euler, \(s=4\) for RK4) it
requires \(sKL\) evaluations of the Hamiltonian vector field on the batch
of \(N_\mu\) particles, together with \(K\) network evaluations. An
evaluation costs \(O(N_\mu)\) for the drift, mobility, and external
potentials, and \(O(N_\mu^2)\) for interaction potentials and for internal
energies through the kernel density estimate, since every particle
interacts with every other. The terminal Sinkhorn divergence
\eqref{eq:population_sinkhorn_divergence} solves three entropic transport
problems, between the terminal and target samples and of each sample set
with itself, at \(O(N_\mu N_\nu)\), \(O(N_\mu^2)\), and \(O(N_\nu^2)\) per
Sinkhorn iteration, with at most \(100\) iterations. Backpropagation through the rollout runs at a cost of the same
order as the forward pass, but it stores every intermediate state, so the
memory grows as \(O(sKLN_\mu d)\), plus \(O(N_\mu^2)\) per stage for the
pairwise terms.

%% file: sections_ms/exps_ms.tex
\section{Experiments}
\label{sec:experiments}

We first show why a single shooting field is not enough. We then compare
NMS with exact solutions, apply it to nonlinear and underactuated dynamics
and to transport with potential energies, and test it on a higher-dimensional
particle system. These experiments build up to our main example, a
two-population unicycle that combines underactuated dynamics with external,
interaction, and internal potentials (Section~\ref{sec:meanfield_unicycle});
the earlier ones test its ingredients separately, against references where
they exist. We close by measuring what the interior
resets contribute to trained models. The architecture, training
schedule, and problem data of every experiment are listed in
Appendix~\ref{sec:appendix_experimental_setup}. Unless stated otherwise,
NMS results are the mean \(\pm\) sample standard deviation over three
training seeds; the replay, interface-removal, and resolution studies use one
trained model per problem. The Generalized Schrödinger Bridge Matching (GSBM0 \cite{liu_generalized_2024} and Primarl Dual Hybrid Gradient (PDHG) \cite{elamvazhuthi_dynamical_2023} entries come from our own
runs; the other baseline entries are as reported by their sources. 
We report terminal discrepancy, action, and interface consistency
separately. The terminal discrepancy is the empirical \(W_2\) between
terminal and target samples, computed by exact optimal transport, unless
stated otherwise. For \(K>1\), let \(\Delta_k=P_{t_k^-}-P_{t_k^+}\) be the
momentum defect \eqref{eq:momentum_defect}. Interface consistency is
measured by the relative interface defect
\begin{equation}
r_{\mathrm{rel}}
=\frac{\bigl(\mathbb E_{k,x_0}[\|\Delta_k(x_0)\|^2]\bigr)^{1/2}}
{\bigl(\tfrac12\,\mathbb E_{k,x_0}
[\|P_{t_k^-}(x_0)\|^2+\|P_{t_k^+}(x_0)\|^2]\bigr)^{1/2}},
\label{eq:experiment_interface_diagnostics}
\end{equation}
which averages over source particles and the \(K-1\) interfaces and scales
the defect by the typical momentum magnitude.
We compare action with an optimum only when an analytic reference is
available; for other examples it is a diagnostic of the learned path.
Re-evaluating the trained Gaussian-mixture models with finer time steps,
without retraining, changes action and terminal discrepancy by less than
\(0.3\%\); this study is in
Appendix~\ref{sec:appendix_numerical_diagnostics}.

\subsection{Single shooting}
\label{sec:single_shooting}

\begin{figure}[pos=t]
\centering
\includegraphics[width=0.6\linewidth]{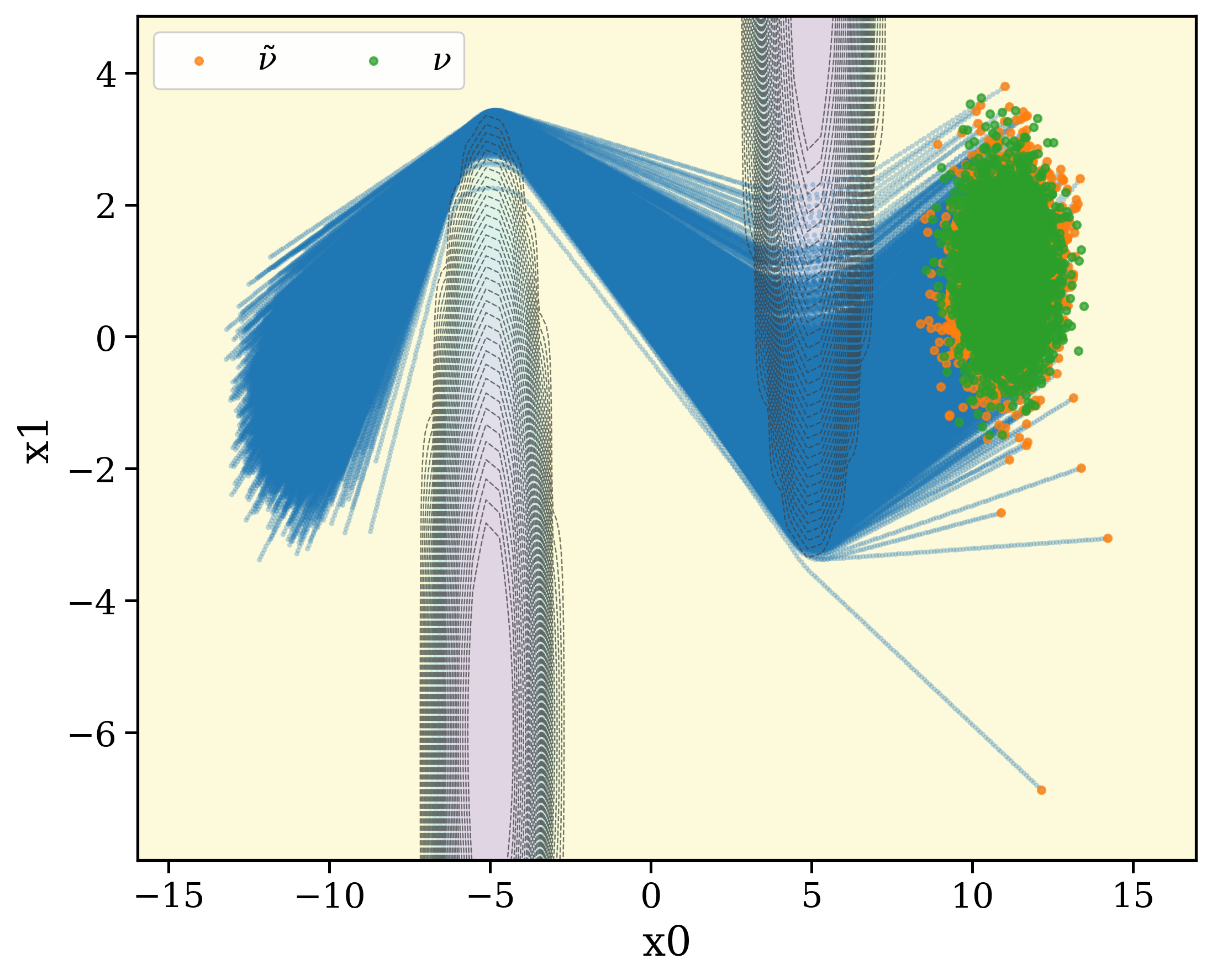}
\caption{Single shooting on the S-tunnel with congestion. The terminal
population matches the target, but many trajectories cross the second
obstacle.}
\label{fig:single_shooting_stunnel}
\end{figure}

We begin with single shooting, \(K=1\): one momentum network at \(t=0\) and
the prescribed Hamiltonian flow over the whole horizon. For boundary-value
problems of ordinary differential equations, single shooting is known to
fail when the terminal state is sensitive to the initial data
\citep[Chapter~7]{ascher_petzold_computer_1998}, and the same is expected
for the distributional problem. This experiment serves as a motivation: it
shows what can go wrong, rather than measuring by how much single shooting
falls short in general. We train one single-shooting model on each of two
problems of Section~\ref{sec:standard_dynamics_experiments}, with a larger
network than the multiple-shooting models: on the S-tunnel, one network
with five hidden layers of width 512 and 300 Euler steps, against 15
networks with three hidden layers of width 64 and 30 Euler steps each; on
the Gaussian mixture, one network with three hidden layers of width 512 and
300 Euler steps. The remaining settings, which also differ from those of
the multiple-shooting runs, are listed in
Appendix~\ref{sec:appendix_experimental_setup}. All models are evaluated on
the same 4096 particles, so the values below differ from those of
Table~\ref{tab:density_experiment_metrics}. On the Gaussian-mixture
problem, single shooting fails: its terminal \(W_2\) is \(0.69\) and its
action \(122.9\), against \(0.30\) and \(77.7\) for a model with \(K=10\).
On the S-tunnel, single shooting matches the target as well as two
\(K=15\) models (\(W_2=0.140\) against \(0.142\)--\(0.148\)) with the same
control energy (\(344.8\) against \(344.5\)--\(345.0\)), but its potential
cost is \(40\%\) larger (\(32.2\) against \(23.0\)): many trajectories
cross the second obstacle (Figure~\ref{fig:single_shooting_stunnel}).
Terminal matching alone therefore does not establish path quality. In both
problems an error in the initial momentum is carried over the whole
horizon, which is the sensitivity that multiple shooting is designed to
reduce (Section~\ref{sec:reset_error_propagation});
Section~\ref{sec:experiment_replay} measures it on trained multiple-shooting
models.

\subsection{Accuracy against exact solutions}
\label{sec:control_affine_experiments}

We first compare NMS with the exact solutions of two control-affine
problems. Both minimize the control energy
\begin{equation}
    \mathcal A(\rho,u)
    =
    \frac12
    \int_0^T
    \int_{\mathbb R^d}
    \lVert u_t(x)\rVert^2
    \,d\rho_t(x)\,dt,
    \label{eq:experiment_control_energy}
\end{equation}
subject to prescribed initial and terminal laws, so the learned
trajectories, actions, and shooting momenta can be compared with the exact
ones. The \(\operatorname{arsinh}\) problem tests a nonlinear system, and
the linear double integrator tests underactuation.

\subsubsection{Nonlinear \texorpdfstring{\(\operatorname{arsinh}\)}{arsinh} transport}
The scalar problem
\begin{equation}
\dot X_t=\sqrt{1+X_t^2}\bigl(\kappa\operatorname{arsinh}(X_t)+u_t\bigr),
\qquad Y_t=\operatorname{arsinh}(X_t),\quad \dot Y_t=\kappa Y_t+u_t
\label{eq:experiment_arsinh_transform}
\end{equation}
has a nonlinear drift and state-dependent actuation in \(X\); the change
of variables makes it linear in \(Y\) without changing the control cost. We
prescribe Gaussian endpoint laws for \(X\), so the endpoint laws of \(Y\)
are non-Gaussian. The exact solution follows from the linear \(Y\)-system:
the optimal map is the monotone rearrangement of the two Gaussian laws in
\(X\), and each particle follows the minimum-energy path of the linear
system between its endpoints (Appendix~\ref{sec:appendix_control_benchmarks}).
NMS is trained on the nonlinear dynamics with \(K=5\) shooting networks,
each with two hidden layers of width 64. It recovers the endpoint map
(RMSE \(0.0140\pm0.0016\)), the control energy within \(1.25\%\)
(Table~\ref{tab:control_benchmarks}), and the costate: the learned shooting
momenta agree with the exact ones with RMSE \(0.026\pm0.004\), averaged over
the shooting nodes (Figure~\ref{fig:arsinh_exact_diagnostics}).

\subsubsection{Linear double integrator}
This linear example tests how accurately NMS recovers the costate in
unactuated directions. We consider a four-dimensional double integrator with control in the
acceleration, where \(q,v,u\in\mathbb R^2\)
\begin{equation}
\dot q_t=v_t,\qquad \dot v_t=u_t,
\label{eq:experiment_linear_double_integrator}
\end{equation}
and the momentum variable is  \(P_t=(P_{q,t},P_{v,t})\).
The underactuation is clear from the Hamiltonian formulation: \(u_t=P_{v,t}\),
whereas \(P_{q,t}\) does not enter the control and affects the dynamics
only through \(\dot P_{v,t}=-P_{q,t}\). 

With Gaussian endpoint laws, the optimal map and cost are known in closed
form \citep{chen_optimal_2017}. With \(K=15\) shooting networks (three
hidden layers of width 64), NMS reaches endpoint-map RMSE
\(0.091\pm0.007\); its control energy is \(3.16\%\) below the optimum, which
is possible because the terminal constraint is enforced only by a finite
penalty (Table~\ref{tab:control_benchmarks}). The actuated momenta are
recovered: linear fits of learned against exact \(P_v\) have slopes
\(0.977\pm0.003\) and \(0.95\pm0.03\)
(Figure~\ref{fig:double_integrator_exact_diagnostics}). The unactuated
momenta \(P_q\) are continuous across interfaces and nearly constant along
each trajectory, as in the exact solution, but they are weakly determined
across particles (slopes \(0.80\pm0.04\) and \(0.50\pm0.04\)) and account for
\(96\)--\(97\%\) of the squared momentum error. Every network predicts
\(P_v\) again at its node, so a change \(\delta\) in \(P_q\) alters a
segment of length \(h\) only by \(-\delta(h^2/2,h^3/6)\) in velocity and
position, against \(\delta(h,h^2/2)\) for the same change in \(P_v\)
(Appendix~\ref{sec:appendix_di_segment_sensitivity}).

The small interface defect therefore does not imply that every costate
component is recovered. Derivations, moment errors, and trajectory comparisons for both problems appear in
Appendices~\ref{sec:appendix_control_benchmarks} and
\ref{sec:appendix_control_metrics}.

\begin{table}[t]
\centering\small
\setlength{\tabcolsep}{4pt}
\caption{Comparison with exact solutions. The relative error compares the
learned control energy with the exact optimum. \(W_2\) is the exact
empirical distance on \(10^4\) (\(\operatorname{arsinh}\)) and \(4096\)
(double integrator) evaluation particles.}
\label{tab:control_benchmarks}
\begin{tabular}{lrrrr}
\toprule
Problem & Terminal \(W_2\) & Control energy & Rel.\ error (\%) & Rel.\ interface defect\\
\midrule
Nonlinear \(\operatorname{arsinh}\) & \(0.0160\pm0.0008\) & \(1.852\pm0.001\) & \(1.25\pm0.06\) & \(0.034\pm0.003\)\\
Linear double integrator & \(0.189\pm0.003\) & \(78.69\pm0.37\) & \(3.16\pm0.46\) & \(0.0046\pm0.0002\)\\
\bottomrule
\end{tabular}
\end{table}

\subsection{Nonlinear and underactuated dynamics}
\label{sec:nonlinear_underactuated_experiments}

The next two problems minimize the same control energy
\eqref{eq:experiment_control_energy}, have no closed-form solution, and
combine nonlinear dynamics with underactuation.

\subsubsection{Double integrator with smoothed quadratic drag}
\label{sec:experiment_double_integrator_drag}

We take a quadratic-drag benchmark without a closed-form distributional
solution \citep{ridderhof_nonlinear_2019,yu_covariance_nodate}, a double
integrator with smoothed quadratic drag:
\begin{equation}
\dot q_t=v_t,\qquad
\dot v_t=u_t-c_d\sqrt{\|v_t\|^2+\delta^2}\,v_t,
\qquad T=5,\quad c_d=0.005,\quad\delta=10^{-4},
\label{eq:experiment_double_integrator_drag_dynamics}
\end{equation}
where \(\delta\) makes the drag differentiable at \(v=0\). We first
reproduce the benchmark and then go beyond its Gaussian setting.

\begin{figure}[pos=t]
    \centering
    \subfloat[Gaussian endpoints]{\includegraphics[width=0.48\linewidth]{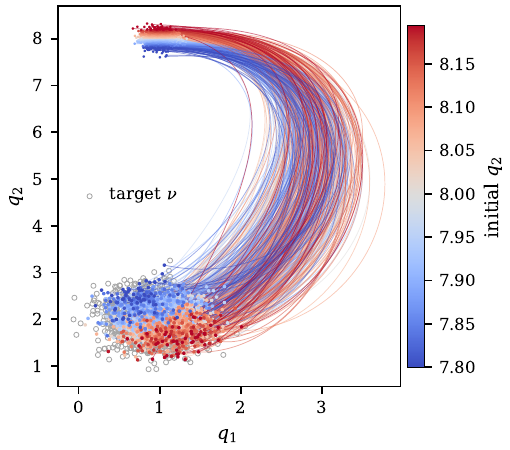}\label{fig:double_integrator_gaussian}}
    \hfill
    \subfloat[Mixture-to-Gaussian endpoints]{\includegraphics[width=0.48\linewidth]{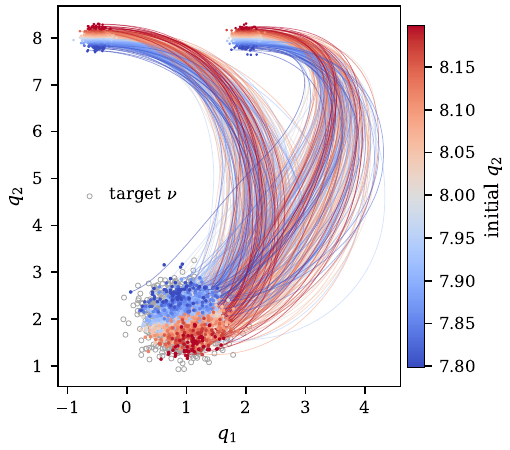}\label{fig:double_integrator_mixture}}
    \caption{Learned trajectories for double-integrator transport with
    smoothed quadratic drag (seed 0), with each particle colored by its
    initial height \(q_2\). Gray circles are target samples. The vertical
    order is reversed along the path: particles that start at the top take
    the outer arc and arrive at the bottom of the target.}
    \label{fig:double_integrator}
\end{figure}

\paragraph{Gaussian benchmark}
We use the horizon, drag coefficient, and boundary moments of
\citet{yu_covariance_nodate}, transporting
\(\mathcal N((1,8,2,0)^\top,0.01I_4)\) to
\(\mathcal N((1,2,-1,0)^\top,0.1I_4)\). Their problem is stochastic, adds
a state cost toward the mean trajectory of their current iterate, and
constrains only the terminal mean and covariance; ours is deterministic and
matches the full terminal law. A single shooting network with three hidden
layers of width 32 obtains control energy \(2.972\pm0.004\) and terminal
\(W_2=0.152\pm0.015\). This is close to our estimate of the deterministic
optimum, about \(2.98\), obtained by splitting the control energy into a
mean-transport part and a covariance part and correcting the mean part for
drag (Appendix~\ref{sec:appendix_drag_estimate}); the residual terminal
\(W_2\) precludes an optimality claim. The cost of \(2.9283\) reported by
\citet{yu_covariance_nodate} is close to the mean-transport part, which
both formulations share, and differs in the covariance part, as the two
problems do. This run also shows that nonlinear transport need not always
require several shooting segments. The population turns upside down along
its U-shaped path: particles that start at the top take the outer arc and
arrive at the bottom of the target (Figure~\ref{fig:double_integrator_gaussian});
the correlation between initial and terminal height is between \(-0.68\)
and \(-0.82\) across seeds.

\paragraph{Beyond Gaussian endpoints}
Constraining only the mean and covariance, and linearizing about a single
mean trajectory, restricts the reference method to Gaussian endpoints. Our
formulation matches the full law, so the source can be non-Gaussian. With a
two-mode Gaussian mixture as the source and the same target, \(K=2\)
shooting networks (three hidden layers of width 64) give
\(W_2=0.148\pm0.020\) and control energy \(3.012\pm0.039\). In every seed,
each mode follows its own arc, and the two arcs cross before merging at the
target, and each mode is turned upside down in the same way
(Figure~\ref{fig:double_integrator_mixture}); the mixture mean lies between
the two arcs, and a single covariance cannot describe the law along the
path. The relative interface defect of these runs is \(0.40\pm0.05\), the
largest reported in this paper, yet the single interface is essential:
replaying one trained model without it raises the terminal discrepancy
sevenfold (Section~\ref{sec:experiment_replay}).

\subsubsection{Unicycle}
\label{sec:experiment_unicycle}
The unicycle model \citep{elamvazhuthi_dynamical_2023} is a classic benchmark for nonlinear, underactuated control,
\(z=(\theta,q_1,q_2)\in S^1\times\mathbb R^2\), with controls
\(u=(v,\omega)\):
\begin{equation}
    \dot\theta_t=\omega_t,
    \qquad
    \dot q_t=v_t(\cos\theta_t,\sin\theta_t)^\top.
    \label{eq:unicycle_dynamics}
\end{equation}
We use the same setup as in \citet{elamvazhuthi_dynamical_2023},
who solve this problem on a spatial grid. The source is centered at
\((\theta,q_1,q_2)=(0,0.1,0.5)\); the two spatial target modes are centered
at \((q_1,q_2)=(0.9,0.1)\) and \((0.9,0.9)\), with support radius \(0.1\).
NMS solves it from samples, without a grid. We compare a common terminal
heading \(\theta=0\) with distinct headings \(-\pi/2\) (equivalently
\(3\pi/2\)) and \(\pi/2\) for the lower and upper modes. Distances use the
squared metric on \(S^1\times\mathbb R^2\), with heading differences wrapped
to \((-\pi,\pi]\).

\begin{figure}[pos=t]
    \centering
    \subfloat[Common terminal heading]{\includegraphics[width=\linewidth]{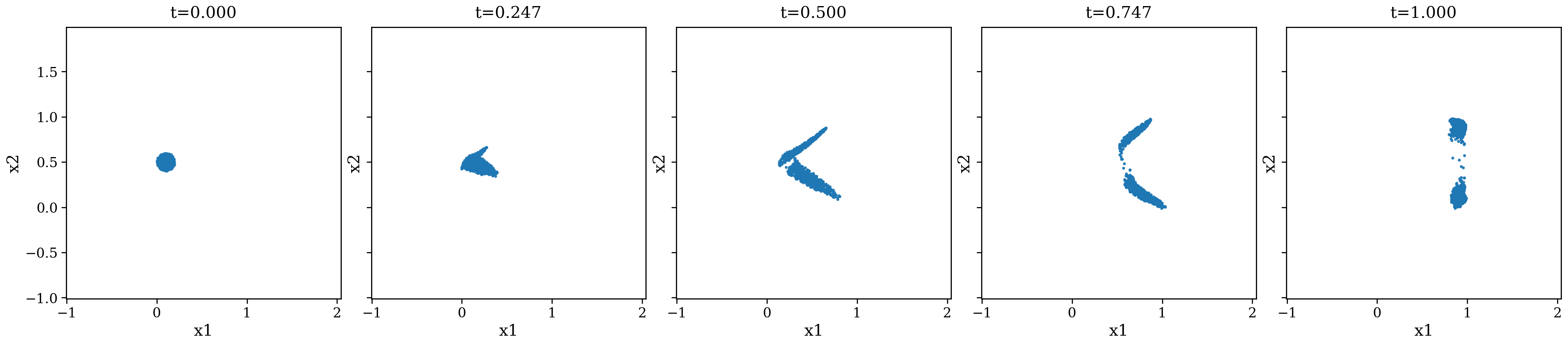}\label{fig:unicycle_snapshots_common}}

    \subfloat[Distinct terminal headings]{\includegraphics[width=\linewidth]{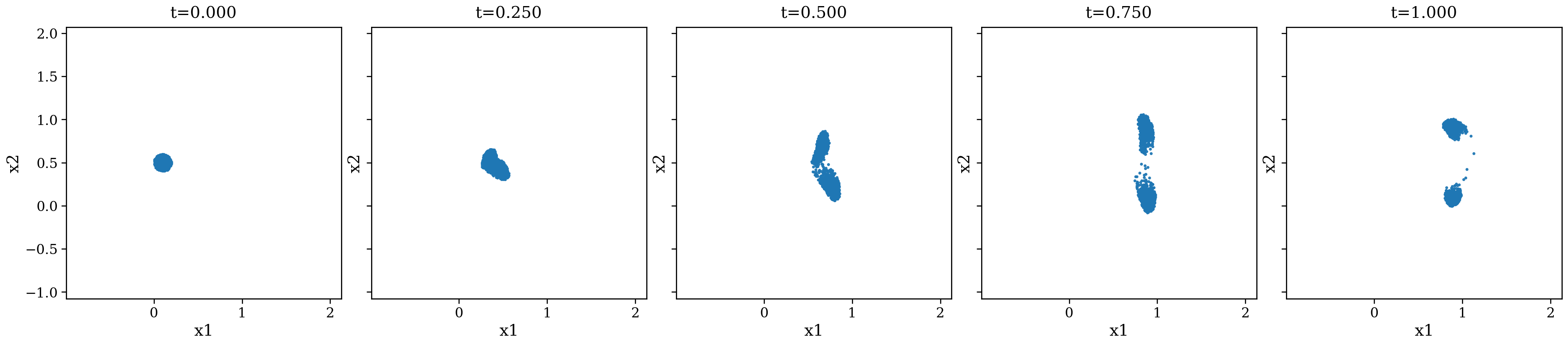}\label{fig:unicycle_snapshots_distinct}}
    \caption{Evolution of the unicycle population for the two terminal-heading configurations. In the distinct-heading run, the spatial split occurs later as particles reorient.}
    \label{fig:unicycle_snapshots}
\end{figure}

The target has two modes, so the overall empirical \(W_2\) mostly measures
how many of the \(10^4\) samples fall in each mode rather than how well
each mode is matched. We therefore label every terminal particle, and every
target sample, by the closer of the two mode centers, and report the
fraction of particles in each mode (mode mass) and the \(W_2\) between
particles and target samples with the same label (per-mode \(W_2\);
Table~\ref{tab:unicycle_results}). NMS matches the mode masses within about
\(1\%\) with a common heading and within a few percent with distinct
headings, and the per-mode \(W_2\) changes only slightly between the two.
Distinct headings raise the control energy by half: each vehicle must turn
by \(\pm\pi/2\) while translating and cannot move sideways, so the two
branches separate later (Figure~\ref{fig:unicycle_snapshots}).

The interface defects also appear in the energy. Because the drift
vanishes, the Hamiltonian of a particle is its instantaneous control
energy, \(H=\tfrac12\|u\|^2\), which is constant along an exact optimal
path. In the learned solutions \(\mathbb E[H]\) is constant within each
segment but rises by about \(3.5\%\) at every interface, which compounds to
\(37\%\) over the 9 interfaces of the common-heading model and \(94\%\) over
the 19 of the distinct-heading model. The learned paths are therefore not a
single solution of the Hamiltonian equations
(Section~\ref{sec:experiment_replay}), and the reported control energy is
slightly above what the same paths could achieve. Because the dynamics
have no drift, each vehicle can follow its learned path at any speed
profile, and among these the constant speed has the lowest control energy.
Following each learned path at constant speed, with the same endpoints and
horizon, lowers the control energy by \(1.6\)--\(3.8\%\).

\paragraph{Grid-based reference}
\citet{elamvazhuthi_dynamical_2023} compute this transport with a
primal--dual hybrid gradient (PDHG) method for the Benamou--Brenier
formulation on a \(32^3\times32\) space--time grid. We reimplemented their
method with their staggered discretization, step sizes, and residual
tolerance (Appendix~\ref{sec:appendix_unicycle_pdhg}) and solved both
heading configurations with the same endpoint laws; neither run reached the
tolerance within the iteration cap, but the cost had stalled. Its discrete cost, \(1.406\)
and \(2.185\), lies above the NMS control energies
(Table~\ref{tab:unicycle_results}); it decreases with the grid resolution,
from \(1.672\) and \(2.709\) on a \(16^3\times16\) grid, so part of the gap
reflects the grid. Both methods produce the same qualitative density
evolution: the population leaves the source, splits into two branches, and
rotates toward the target headings (Figure~\ref{fig:unicycle_pdhg_vs_nms}).
The grid densities are more diffuse, while the NMS particles concentrate on
narrow bands. The grid solution provides densities but no particle trajectories, so we
compare the two methods through the cost and the density evolution only.
For orientation only, since the hardware differs, one PDHG solve takes
about one hour on a CPU and NMS training takes \(20\) to \(47\) minutes on a
GPU.

\begin{table}[t]
    \centering
    \small
    \setlength{\tabcolsep}{3pt}
    \caption{NMS results for unicycle transport with common and distinct
    terminal headings. Mode mass and per-mode \(W_2\) are reported as
    (lower mode, upper mode). Each seed is the mean of three evaluation
    draws of \(10^4\) particles from its final checkpoint. The target mass is
    \((0.503,0.497)\) and the per-mode sampling floor is \(0.008\); for
    comparison, two independent \(10^4\)-point samples of the
    distinct-heading target differ by \(W_2=0.20\pm0.11\).
    PDHG cost is the discrete cost of our implementation of the grid method of
    \citet{elamvazhuthi_dynamical_2023} on a \(32^3\times32\) grid (see text).}
    \label{tab:unicycle_results}
    \resizebox{\linewidth}{!}{%
    \begin{tabular}{lccrrrr}
        \toprule
        Target headings & Mode mass & Per-mode \(W_2\) & \(K\) & Control energy & PDHG cost & Rel.\ interface defect \\
        \midrule
        Common & \((0.495,0.505)\pm0.007\) & \((0.050\pm0.006,\,0.047\pm0.007)\) & 10 & \(1.243\pm0.026\) & \(1.406\) & \(0.059\pm0.011\) \\
        Distinct & \((0.484,0.516)\pm0.035\) & \((0.055\pm0.003,\,0.064\pm0.011)\) & 20 & \(1.883\pm0.023\) & \(2.185\) & \(0.071\pm0.008\) \\
        \bottomrule
    \end{tabular}
    }
\end{table}

\subsection{Transport with potential energies}
\label{sec:standard_dynamics_experiments}

We next fix \(f=0\), \(G=I\), and \(R=I\), and test the potential terms
separately from nonlinear actuation. The S-tunnel combines an external
potential defining a curved passage with a pairwise congestion term
\(2/(\|x-y\|^2+1)\), which discourages particles from concentrating in
the passage. The V-neck uses an external bottleneck potential and an
entropy term \(\log\rho_t(x)\), which spreads the population near the
narrow opening. The Gaussian-mixture problem transports eight source modes
to four target modes past three localized potential bumps. These tests
cover external, interaction, and internal energies under standard
transport kinematics \citep{liu_generalized_2024,hernandez_pdpo_2025}.

Table~\ref{tab:density_experiment_metrics} reports the available
cross-method results. Generalized Schr\"odinger bridge matching (GSBM)
\citep{liu_generalized_2024} was developed for Schr\"odinger bridges, that
is, for transport under stochastic dynamics. We include it because it is
one of the few sample-based solvers that support interaction and
density-dependent potentials, and we run it in the deterministic limit,
with zero diffusion. In this limit GSBM attains the lowest SC action but a terminal discrepancy
more than an order of magnitude larger, which illustrates why action and
terminal matching must be read together.

For GMM the sign of the obstacle matters. Shooting solves the first-order
conditions, in which a potential acts as a force on the particles. With the
cost sign \(\kappa_0<0\) in \eqref{eq:pot_energy_fun}, used by Parametric Density Path Optimization (PDPO) \cite{hernandez_pdpo_2025}  and
GSBM, the obstacle cost, which rises steeply inside each disc, becomes an
attracting well: every cost-sign run we tried diverged, drawing particles
into the discs. We therefore train NMS with a repulsive barrier,
\(\kappa_0>0\), whose force deflects the particles around the discs. The
learned paths never enter them: evaluated under the benchmark cost, the
obstacle contributes less than \(10^{-4}\), so the reported action is the
benchmark cost of the learned paths. This compares the paths, not the
optimization problems: NMS does not minimize the benchmark cost directly.

\begin{table}[t]
\centering\small
\setlength{\tabcolsep}{4pt}
\caption{Cross-method results for transport with potential energies. SC
is S-tunnel congestion, VNE is V-neck entropy, and GMM is Gaussian-mixture
transport. NMS discrepancies are terminal \(W_2\); baseline entries keep
each source's estimator (PDPO reports pairs of values), and computational
settings differ, so the table is not a controlled ranking of accuracy or
speed.
SN: shooting networks; CP: control points; F/B: forward/backward steps.
GSBM's entropy estimate uses the Gaussian conditional density of each
bridge sample, which collapses at zero diffusion, so VNE has no GSBM entry.}
\label{tab:density_experiment_metrics}
\resizebox{\linewidth}{!}{%
\begin{tabular}{lcccc}
\toprule
Experiment & Terminal discrepancy & Action & Method parameter & Training time\\
\midrule
SC (NMS) & \(0.1149\pm0.0097\) & \(367.63\pm0.13\) & 15 SN & 14 m 23 s\\
SC (PDPO) & \((0.109,0.0944)\) & 367.71 & 3 CP & 13 m 32 s\\
SC (GSBM) & 1.44 & 339.09 & 10 F/B & 9 m 55 s\\
\addlinespace
VNE (NMS) & \(0.0880\pm0.0163\) & \(217.86\pm1.04\) & 10 SN & 14 m 26 s\\
VNE (PDPO) & \((0.104,0.1095)\) & 231.105 & 3 CP & 11 m 10 s\\
VNE (GSBM) & -- & -- & -- & --\\
\addlinespace
GMM (NMS) & \(0.2321\pm0.0090\) & \(78.58\pm1.37\) & 15 SN & 8 m 31 s\\
GMM (PDPO) & \((0,0.359)\) & 79.46 & 5 CP & 11 m 10 s\\
GMM (GSBM) & 0.554 & 99.31 & 10 F/B & 113 m\\
\bottomrule
\end{tabular}
}
\end{table}

\begin{figure}[pos=t]
\centering
\includegraphics[width=\linewidth]{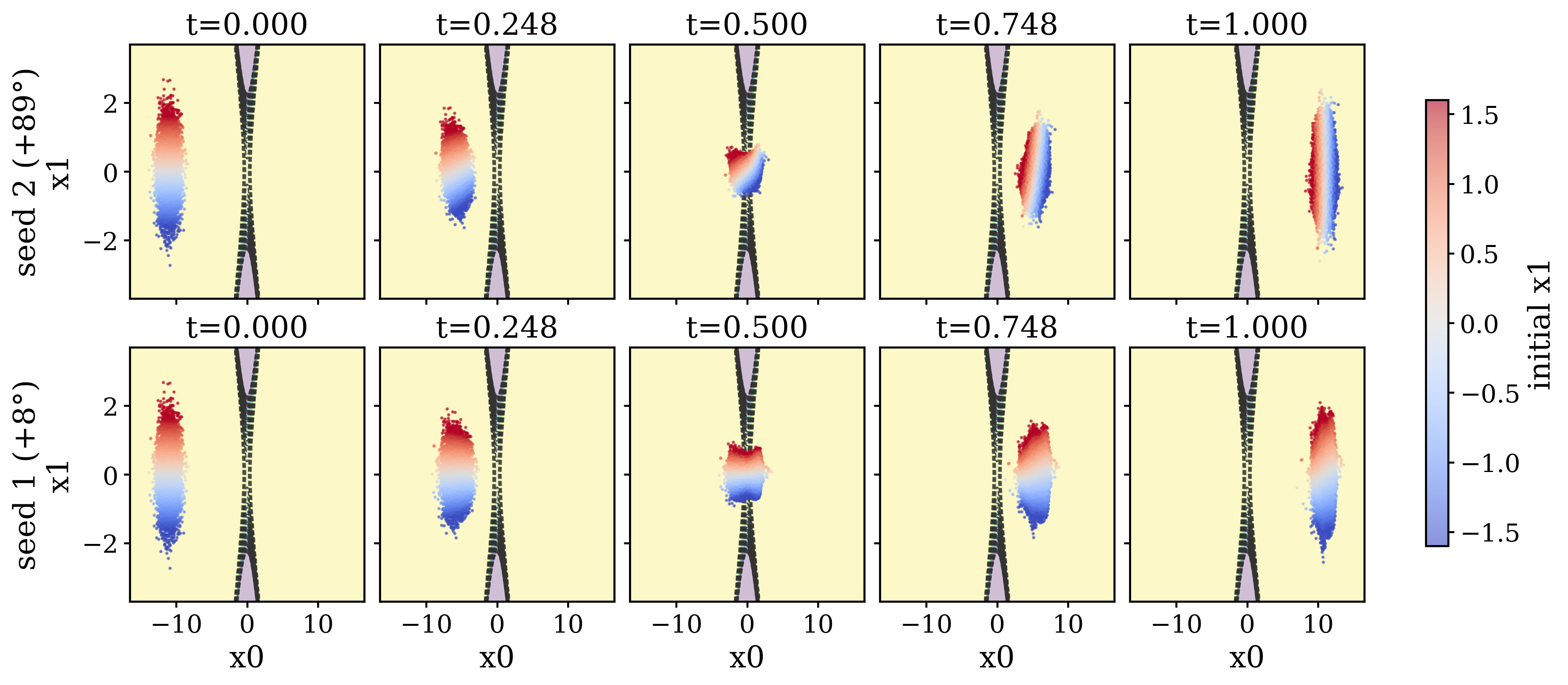}
\caption{NMS snapshots for V-neck transport with entropy
(\(\lambda_{\mathrm{mom}}=200\)), from the source population at \(t=0\)
to the terminal population at \(t=1\), with particles colored by their
initial height \(x_1\). Top: a seed that rotates the population by
approximately \(90^\circ\), so the upper half of the source arrives at
the rear of the target; another seed rotates by \(-88^\circ\), its mirror
image. Bottom: a seed that preserves the vertical ordering. The external
potential forms the central bottleneck.}
\label{fig:vneck_evaluation_snapshots}
\end{figure}

The VNE runs use \(K=10\) shooting networks with \(L=25\) RK4 steps per
segment. The population
narrows as it passes the bottleneck and spreads again on the far side, but
the seeds reach the target along different branches
(Figure~\ref{fig:vneck_evaluation_snapshots}). Two seeds rotate the
population by about \(\pm90^\circ\); the potential and the marginals are
symmetric under \(x_1\mapsto-x_1\), so the two rotations are mirror images
of equal cost, which the terminal discrepancy cannot distinguish. The third
seed preserves the vertical ordering and attains the lowest action at the
price of the largest terminal discrepancy and interface defect, so the
spread of the VNE row reflects a trade-off across solution branches. All
three solutions have lower action than the non-rotating solution reported
by PDPO.

\subsection{Higher-dimensional transport}
\label{sec:coulomb_particles_main}

This experiment tests NMS in a higher-dimensional setting. We transport a
joint distribution of six particles in \(\mathbb R^2\), so the state is
\(x=(r_1,\ldots,r_6)\in\mathbb R^{12}\). With charges
\((c_1,\ldots,c_6)=(1,1,2,1,-1,1)\), the prescribed regularized potential is
\begin{equation}
V_{\mathrm C}(r_1,\ldots,r_6)
=\kappa_{\mathrm C}\sum_{1\leq i<j\leq6}
\frac{c_ic_j}{\sqrt{\|r_i-r_j\|^2+\varepsilon^2}}.
\label{eq:experiment_coulomb_potential}
\end{equation}
Unlike the mean-field terms above, \(V_{\mathrm C}\) is an external
potential on the joint configuration space \(\mathbb R^{12}\): the bodies
interact within each sample, not across samples.

The problem cannot be split into six two-dimensional transport problems.
Without \(V_{\mathrm C}\) it would split: the endpoint laws below are
products of independent laws for the six particles and the kinetic cost is
a sum over particles, so each particle could be transported on its own, with
a velocity that depends only on its own position. The Coulomb potential is
not a sum of single-particle terms. The force on particle \(i\),
\(-\nabla_{r_i}V_{\mathrm C}\), depends on the positions of all six
particles in the same sample, so the velocity of particle \(i\) is a
function of the whole configuration, \(\dot r_i=p_i(t,r_1,\ldots,r_6)\),
and the six particle paths must be solved together. We therefore pose the
transport on \(\mathbb R^{12}\), and each shooting network maps a
configuration to all twelve momenta.

\begin{figure}[pos=t]
\centering
\includegraphics[width=\linewidth]{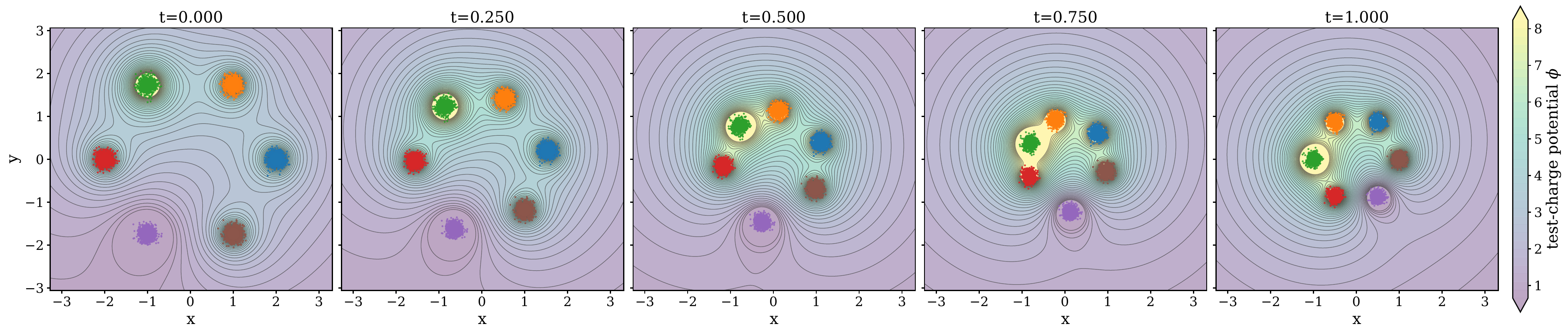}
\caption{Six-body Coulomb transport learned by NMS. Each particle color is
the marginal of one particle in the 12-dimensional joint law; green has
charge 2 and purple has charge \(-1\). The background color and the contour
lines show the potential
\(\phi(y)=\kappa_{\mathrm C}\sum_j c_j/(\|y-\bar r_j\|^2+\varepsilon^2)^{1/2}\)
that a unit positive test charge at \(y\) would feel from the six particles
at their ensemble means \(\bar r_j\) at that time, on one color scale for
all panels. Positive charges are pushed toward lower \(\phi\) and the
negative charge toward higher \(\phi\).}
\label{fig:coulomb_snapshots}
\end{figure}

The source places the six
particle means on a regular hexagon of radius 2; the target places them on
a hexagon of radius 1, with each particle moved \(60^\circ\)
counterclockwise. Both endpoint laws are Gaussian with standard deviation
0.1 in every coordinate. The endpoint laws are symmetric under this
rotation, but the charges are not: one particle carries twice the charge
and one is negative. The optimal paths therefore cannot be a rigid
contraction and rotation. With
\(K=10\) shooting networks (two hidden layers of width 64), NMS attains
terminal \(W_2=0.1959\pm0.0001\) in the full 12-dimensional configuration
space, action \(3.615\pm0.003\), and relative interface defect
\(0.0382\pm0.0005\). Figure~\ref{fig:coulomb_snapshots} shows the particle
marginals as the configuration contracts and rotates; the negatively
charged particle (purple) moves inward toward the positively charged ones.

\subsection{Two-population unicycle with mean-field forces}
\label{sec:meanfield_unicycle}

This is the main example of the paper. The preceding experiments isolate
nonlinear actuation from population potentials; here they act together. Two
populations of unicycles, which cannot move sideways, must pass a narrow gap
between obstacles while repelling each other and spreading out. It is the
only problem in this paper that combines external, interaction, and internal
potentials, and it does so under underactuated dynamics. The joint state is
\(z=(z^1,z^2)\in(S^1\times\mathbb R^2)^2\), and each population follows
\(\dot\theta^i=\omega^i\),
\(\dot q^i=v^i(\cos\theta^i,\sin\theta^i)^\top\).
The action includes quadratic control effort and a cost for obstacle
proximity. We add repulsion between the two population marginals
and entropy regularization that promotes spatial spreading, separately and
together. The repulsion and entropy terms depend on the evolving law, so
this setting tests density-dependent forces under underactuated dynamics.
Each shooting network takes the joint six-dimensional state, so the two
vehicles of a sample are controlled jointly.

The initial law is concentrated around
\((\theta^1,q^1,\theta^2,q^2)=(0,0,0,0,0,2)\), and the target around
\((0,7,0,0,7,2)\). We use angular and spatial support radii 0.12 and 0.4,
respectively. These runs use \(K=15\) shooting networks,
\(L=15\) Euler steps per segment, \(1000\) epochs,
\(\lambda_{\mathrm{term}}=500\), and a momentum weight increased from
\(\lambda_{\mathrm{mom}}=10\) to \(200\) over the first half of training.
The repulsion between the two marginals is a Gaussian kernel of width
\(\sigma=0.5\) with weight \(\lambda_{\mathrm{rep}}=250\).

\begin{figure}[pos=t]
    \centering
    \includegraphics[width=0.8\linewidth]{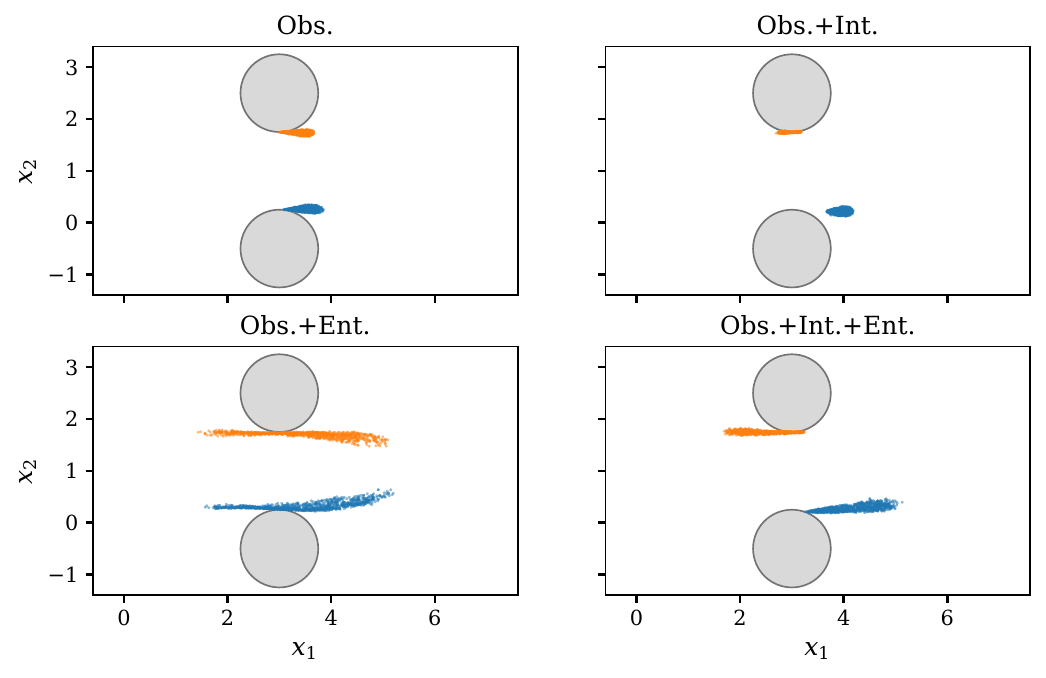}
    \caption{Two-population unicycle at \(t=0.5\) for the four objectives
    (seed 0). With the obstacles alone the populations pass the gap side by
    side; repulsion makes them take turns; entropy stretches each population
    along its direction of travel.}
    \label{fig:meanfield_unicycle_panel}
\end{figure}

\begin{figure}[pos=t]
    \centering
    \includegraphics[width=0.9\linewidth]{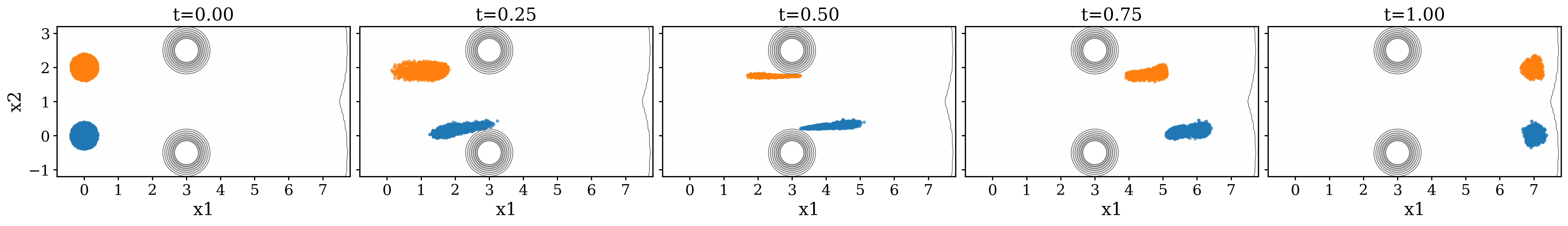}
    \caption{Two-population unicycle transport with obstacle avoidance, inter-population repulsion, and entropy regularization (seed 0). The lower population (blue) crosses the gap first, and both populations stretch along their direction of travel.}
    \label{fig:meanfield_unicycle_full}
\end{figure}

We compare obstacle avoidance alone (Obs.), obstacle avoidance with
inter-population repulsion (Obs.+Int.), obstacle avoidance with entropy
(Obs.+Ent.), and the full objective (Obs.+Int.+Ent.).
Table~\ref{tab:unicycle_mean_field} reports the full objective, with
position and heading errors for each population
separately; the three ablations are reported for one seed in
Table~\ref{tab:unicycle_mean_field_ablation}
(Appendix~\ref{sec:appendix_meanfield_unicycle}). The two population terms
change the transport qualitatively. Entropy stretches each population along
its direction of travel rather than across it, so the populations pass the
gap without widening. Repulsion makes the populations take turns: one
population crosses the gap first at high speed and then slows down, while
the other follows the complementary speed schedule
(Figures~\ref{fig:meanfield_unicycle_panel}
and~\ref{fig:meanfield_unicycle_full}). For seed 0, the relative interface defect rises from \(0.032\) without
population terms to \(0.087\) for the full objective, and the position
errors from \(0.03\) to \(0.09\): the density-dependent terms cost some
terminal accuracy and interface consistency. Because the four actions
use different objectives, their values should not be ranked as solutions to
one minimization problem. The control energy has the same meaning in all
four; for seed 0 it rises from \(49.9\) with the obstacles alone to \(51.0\)
with repulsion, \(52.9\) with entropy, and \(53.1\) with both.
Appendix~\ref{sec:appendix_meanfield_unicycle} gives the joint objective
and additional path and control diagnostics.

This is also the problem in which the momentum resets matter most. If the
interior resets of a trained model are removed, the two populations cross
into each other after the first interface and the terminal discrepancy grows
from \(0.150\) to \(5.71\); the rollout without resets is about \(1300\)
times more sensitive to the initial momentum than with them. Both are the
largest values in Table~\ref{tab:replay}
(Section~\ref{sec:experiment_replay}).

\begin{table}[t]
\centering\small
\caption{Two-population unicycle with the full objective (Obs.+Int.+Ent.).
Joint \(W_2\) is
computed on \((S^1\times\mathbb R^2)^2\) with wrapped heading differences;
position and heading \(W_2\) are reported as (population 1, population 2).
Action is the control energy minus the signed potential integral.}
\label{tab:unicycle_mean_field}
\resizebox{\linewidth}{!}{%
\begin{tabular}{lcccccc}
\toprule
Configuration & Joint \(W_2\) & Position \(W_2\) & Heading \(W_2\) & Rel.\ interface defect & Action & Training time\\
\midrule
Obs.+Int.+Ent. & \(0.2077\pm0.0218\) & \((0.0901\pm0.0109,\,0.0958\pm0.0203)\) & \((0.0663\pm0.0275,\,0.1279\pm0.0015)\) & \(0.0846\pm0.0047\) & \(50.35\pm2.64\) & 16.6 min\\
\bottomrule
\end{tabular}
}
\end{table}

\subsection{What the interior resets contribute}
\label{sec:experiment_replay}
In classical multiple shooting, continuity across the shooting nodes is
solved to tolerance, so the concatenated curve solves the boundary value
problem, and refining the nodes or the integration mesh until the solution
stops changing checks the discretization. In our method continuity is only
penalized, so the concatenated curve need not be a single solution of the
Hamiltonian equations over the whole horizon, a global solution. Refining
the shooting grid does not test this well: each refinement requires
retraining, changes the number of networks and the balance of the penalty
terms, and in our ablation (Appendix~\ref{sec:appendix_numerical_diagnostics})
does not change the solution monotonically. We test the opposite direction.
A global solution does not change when interfaces are removed, because
removing a reset only continues the flow with the momentum it already
carries. Starting from a trained model, we therefore remove the interfaces
one at a time without retraining, each time the one whose removal increases
the terminal discrepancy least, until no resets remain; this last rollout is
the replay (definitions and full results in Appendix~\ref{sec:appendix_replay}).
Figure~\ref{fig:greedy_removal} shows the result. No model is a global
solution: without any resets the terminal discrepancy grows by factors of
about \(2\) to \(38\). Part of this loss reflects the conditioning of the
problem, since the rollout without resets is \(3.6\) to about \(1300\) times
more sensitive to errors in the initial momentum. In most problems, however,
part of the interfaces can be removed with little loss. About half can go
with little loss for the V-neck and the Gaussian mixture, the two unicycle
problems degrade gradually, and the drag model needs its single
interface. A small interface defect does not predict this loss, and the
action can fall once the target is lost, so we report the removal curve
alongside both.

\begin{figure}[pos=t]
\centering
\includegraphics[width=\linewidth]{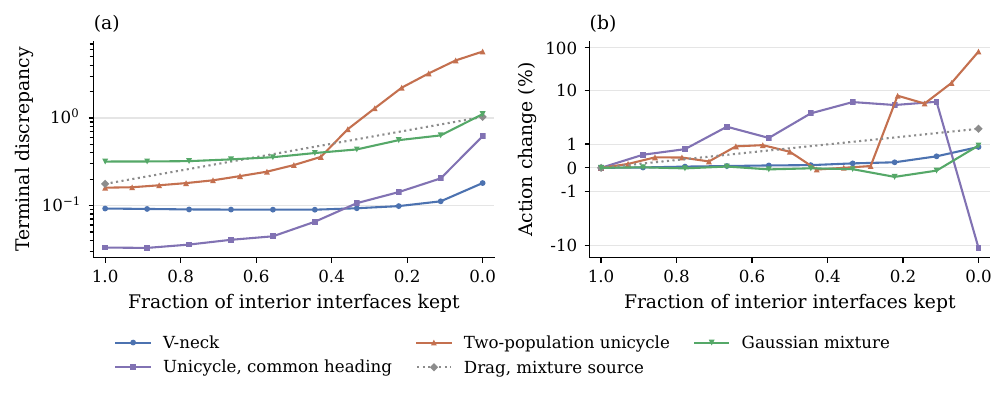}
\caption{Greedy removal of interior interfaces from the trained
models of Table~\ref{tab:replay}, without retraining. At each step the
interface whose removal increases the terminal discrepancy least is
removed. (a) Terminal discrepancy (square root of the Sinkhorn divergence,
2048 particles). (b) Action relative to the model with all interfaces
(symmetric log scale). The last point of each curve, with no interfaces
left, is the replay. The drag model has a single interior interface.}
\label{fig:greedy_removal}
\end{figure}

%% file: sections_ms/conclusion.tex
\section{Conclusion}
\label{sec:conclusion}
\label{sec:experiment_discussion}

We formulated generalized optimal transport under nonlinear control-affine
dynamics, the minimization of an action that combines the control energy
with external, internal, and interaction potentials, as a distributional
boundary-value problem for a particle Hamiltonian system, and solved it by
multiple shooting. Classical multiple shooting does not carry over to this
problem, because its interface unknowns would be the intermediate
distributions and particle pairings. In neural multiple shooting the only
unknowns are momentum maps at the shooting times: the prescribed
Hamiltonian equations carry the particles between them, so the intermediate
distributions are generated rather than guessed, position continuity holds
by construction, and the optimality conditions hold within each segment.
Shooting from a single momentum field can succeed, as on the drag
benchmark, but on the Gaussian mixture it fails to reach the target, and on
the S-tunnel it reaches the target along paths that cross an obstacle. The
method gives solutions competitive with benchmark methods. On two problems
with exact solutions the learned control energy is within \(1.25\%\) and
\(3.16\%\) of the optimum; on transport with potential energies its action
is comparable to or lower than that of PDPO at comparable terminal
accuracy; and it transports populations of underactuated unicycles and a
six-body Coulomb system without a spatial grid. In the main example, two
populations of unicycles pass a narrow gap under obstacle, interaction, and
entropy potentials: repulsion makes them take turns through the gap, and
entropy stretches each population along its direction of travel. Neither
behaviour is prescribed; both result from the population forces.

We also studied how close the learned solutions are to a global solution,
a single solution of the Hamiltonian equations over the whole horizon, by
removing shooting interfaces from trained models without retraining. None
of the learned solutions is global: without any resets every model loses
the target, because its rollout is up to about \(1300\) times more
sensitive to the initial momentum than with the resets, and a small
interface defect does not prevent this. In most problems, however, a
substantial part of the interfaces can be removed while the solution
remains good; on the V-neck and the Gaussian mixture about half of them can
be removed with little loss. The learned solutions are therefore close to
global over parts of the horizon, a positive signal for this direction, and
making them more global is the main question this work leaves open.

\paragraph{Limitations}
(i) Finite penalty weights leave terminal and interface residuals, so the
concatenated paths are not exact Hamiltonian extremals and the reported
actions are not certified optima. (ii) Results depend on the time
discretization and, for internal energies, on the density estimator.
(iii) The cost of differentiating through the full particle rollout grows
with the number of segments, solver steps, and particles.

\paragraph{Open directions}
Making the solutions more global could start from the structure of the
exact momentum maps, which are gradients, \(\mathcal T_k=\nabla\psi_k\).
Constraining each map to be a gradient would impose this structure; in our
preliminary runs such networks reached exactly symmetric Jacobians but
trained unstably with the optimizer settings used here, so this requires
its own study. The interface-removal results suggest that some problems need
fewer segments than they were trained with, while others need every one;
distilling a trained model into fewer segments, or adapting the number and
placement of the shooting times during training, would let the method
choose the segments the problem requires. Finally, the shooting formulation
does not depend on how the terminal condition enters the objective: the
terminal law is imposed through a terminal term on the particle ensemble.
Replacing that term by a terminal cost on the law carries the framework over
to mean-field control problems, with the same particle Hamiltonian flow,
momentum maps, and interface conditions.

%% file: sections_ms/code_availability.tex
\section*{Code availability}
The JAX implementation of the method, together with the problem
configurations and example notebooks, is publicly available at
\url{https://github.com/SebasGutHdz/neural-multiple-shooting} under the MIT
license.

%% file: sections_ms/competing_interests.tex
\section*{Declaration of competing interest}
The authors declare that they have no known competing financial interests or
personal relationships that could have appeared to influence the work
reported in this paper.

%% file: sections_ms/acknowledgments.tex
\section*{Acknowledgments}
The research is partially supported by the NSF DMS-2307465 and DMS-2510829,
and the Elaine M.~Hubbard fellowship. We thank Dr.~Peng Chen for the
computational resources. In addition, we thank Dr.~Shu Liu for the valuable
feedback. Claude Code and Codex were used to support code development and
manuscript editing; the ideas and contents were developed and verified by the
authors.

%% file: sections_ms/appendix.tex
\section{Geodesic initialization}
\label{sec:algorithm_initialization}

To initialize the shooting networks, we use conditional flow matching
\citep{tong_improving_2023}.

Let
\begin{equation}
    0=t_0<t_1<\cdots<t_K=T
    \label{eq:algorithm_shooting_partition}
\end{equation}
be the shooting partition and set \(\tau=t/T\). For each minibatch, sample
\begin{equation}
    \{x_i\}_{i=1}^N\sim\mu,
    \qquad
    \{y_i\}_{i=1}^N\sim\nu,
    \label{eq:initialization_endpoint_batches}
\end{equation}
and compute the discrete optimal-transport coupling \(
\pi^N(\mu,\nu)
\).
For \((x,y)\sim\pi^N(\mu,\nu)\), define the conditional reference path
\begin{equation}
    m_t(x,y)
    =
    (1-\tau)x+\tau y,
    \qquad
    \widetilde p_t(x,y)
    =
    \dot m_t(x,y)
    =
    \frac{y-x}{T}.
    \label{eq:initialization_reference_path}
\end{equation}
A small Gaussian perturbation is used to regularize the regression:
\begin{equation}
    Z_t
    =
    m_t(x,y)+\sigma\varepsilon,
    \qquad
    \varepsilon\sim\mathcal N(0,I_d).
    \label{eq:initialization_gaussian_path}
\end{equation}
The initialization loss is
\begin{align}
    \mathcal L_{\mathrm{init}}(\vartheta)
    :={}&
    \frac1K
    \sum_{k=0}^{K-1}
    \mathbb E
    \left[
        \left\lVert
            \mathcal N_{\vartheta_k}(Z_{t_k})
            -\frac{y-x}{T}
        \right\rVert^2
    \right],
    \label{eq:initialization_loss}
\end{align}
where the expectation is taken over
\(
(x,y)\sim\pi^N(\mu,\nu)
\)
and
\(
\varepsilon\sim\mathcal N(0,I_d)
\).
This stage supplies momentum maps that approximately generate the coupled
straight-line transport. The coupling supplies regression data for this
initialization only; refinement uses distributional terminal matching.

%% file: sections_ms/appendix_exp_setup.tex
\section{Experimental setup}
\label{sec:appendix_experimental_setup}

This appendix lists the architecture, training schedule, and problem data of
every reported experiment. All values are those of the stored run
configurations.

\paragraph{Shooting networks}
Each of the \(K\) segments has its own multilayer perceptron mapping the
position \(Q\in\mathbb R^d\) at the start of the segment to the momentum
\(P\in\mathbb R^d\); time enters only through the choice of segment. A
network with width \(w\) and depth \(\ell\) has \(\ell\) hidden layers of
\(w\) units with SELU activation, followed by a linear output layer. All
weight matrices use Xavier-normal initialization.

\paragraph{Optimization}
Both the warm start and the main training use AdamW with zero weight
decay, gradients clipped to global norm \(5\), and a learning rate that
decays along a cosine schedule to \(1\%\) of its initial value over the
first \(80\%\) of the updates. The warm start
(Appendix~\ref{sec:algorithm_initialization}) regresses the networks onto
exact (unregularized) optimal-transport displacements along a Brownian
bridge with standard deviation \(10^{-3}\), drawing a fresh batch of
\(1024\) source and target samples at every update, with learning rate
\(10^{-3}\). Main training draws a fixed set of \(N\) source and target
samples, holds out \(20\%\) of them for evaluation, and uses mini-batches of
\(N_\mu=N_\nu=1024\); one epoch is one pass over the training split, so
there are \(\lfloor 0.8N/1024\rfloor\) updates per epoch. The terminal term
is the debiased Sinkhorn divergence with \(\varepsilon=0.01\) and at most
\(100\) iterations.

\paragraph{Schedules}
The potential scale \(\gamma_e\) and the dynamics scale \(\eta_e\) of
\eqref{eq:linear_continuation_schedule} rise linearly from \(0\) to \(1\)
over the first fractions \(f_{\mathrm{pot}}\) and \(f_{\mathrm{dyn}}\) of
the updates. The momentum weight \(\lambda_{\mathrm{mom}}\) rises linearly
from its initial to its final value over the longer of the two windows and
is constant afterwards; \(\lambda_{\mathrm{term}}\) is constant.

\paragraph{Software and hardware}
All runs use JAX 0.10, Flax 0.12, Optax 0.2.8, and OTT-JAX 0.6 in single
precision, except the linear double integrator, which runs in double
precision. Each run uses one NVIDIA RTX A6000 GPU.

\paragraph{Problem data}
Table~\ref{tab:setup_problems} lists dimensions, horizons, endpoint laws,
dynamics, and potentials. Potential coefficients are given as implemented:
the objective is the kinetic action minus the potential action, and each
listed term enters the potential with the stated coefficient. The forms of
the potentials are defined in the sections cited in the table.

\begin{table}[p]
\centering
\caption{Problem data. \(d\) and \(m\) are the state and control
dimensions and \(T\) the horizon. \(\mathcal N(a,s^2)\) denotes an isotropic
Gaussian with standard deviation \(s\) in every coordinate;
\(\mathcal U_r(c)\) is the uniform law on the ball of radius \(r\) about
\(c\). Unicycle states are ordered \((\theta,q_1,q_2)\) and use the
geometry \(\mathbb S^1\times\mathbb R^2\) in the terminal cost.}
\label{tab:setup_problems}
\resizebox{\textwidth}{!}{%
\begin{tabular}{llcl l l}
\toprule
Experiment & \((d,m)\) & \(T\) & Endpoint laws & Dynamics & Potential terms (coefficient)\\
\midrule
S-tunnel congestion & \((2,2)\) & 1 &
\(\mathcal N((-11,-1),0.707^2)\to\mathcal N((11,1),0.707^2)\) &
\(\dot x=u\) &
S-tunnel \((-30)\); congestion \((-0.1)\), offset 1\\
V-neck entropy & \((2,2)\) & 1 &
\(\mathcal N((-11,0),0.7071^2)\to\mathcal N((11,0),0.7071^2)\) &
\(\dot x=u\) &
\begin{tabular}[t]{@{}l@{}}V-neck \((-300)\), \(c^2=0.36\), \(x\)-coefficient 5;\\
entropy \((-10)\), KDE bandwidth 1.5\end{tabular}\\
Gaussian mixture & \((2,2)\) & 1 &
\begin{tabular}[t]{@{}l@{}}8 equal modes on the circle of radius 16 \(\to\)\\
4 equal modes on the circle of radius 4; mode std 1\end{tabular} &
\(\dot x=u\) &
\begin{tabular}[t]{@{}l@{}}three bumps \((+500)\) at \((6,6),(6,-6),(-6,-6)\),\\
radius 1.5, sharpness 100\end{tabular}\\
Unicycle, common heading & \((3,2)\) & 1 &
\(\mathcal U_{0.1}(0,0.1,0.5)\to\tfrac12\mathcal U_{0.1}(0,0.9,0.1)+\tfrac12\mathcal U_{0.1}(0,0.9,0.9)\) &
unicycle & none\\
Unicycle, distinct headings & \((3,2)\) & 1 &
\(\mathcal U_{0.1}(0,0.1,0.5)\to\tfrac12\mathcal U_{0.1}(4.7122,0.9,0.1)+\tfrac12\mathcal U_{0.1}(1.5707,0.9,0.9)\) &
unicycle & none\\
Two-population unicycle & \((6,4)\) & 1 &
\begin{tabular}[t]{@{}l@{}}product of disks (radius 0.4, heading half-width 0.12)\\
centred at \((0,0,0),(0,0,2)\to(0,7,0),(0,7,2)\)\end{tabular} &
two unicycles &
\begin{tabular}[t]{@{}l@{}}obstacles \((-1)\) at \((3,-0.5),(3,2.5)\), radius 0.75, sharpness 100;\\
spatial entropy \((-7.5)\), bandwidth 0.3;\\
Gaussian repulsion \((-250)\), \(\sigma=0.5\)\end{tabular}\\
Six-body Coulomb & \((12,12)\) & 1 &
\begin{tabular}[t]{@{}l@{}}std 0.1 about a hexagon of radius 2 \(\to\)\\
radius 1 rotated by \(60^\circ\) (Section~\ref{sec:coulomb_particles_main})\end{tabular} &
\(\dot x=u\) &
Coulomb \((+1)\), \(\kappa_{\mathrm C}=1\), \(\varepsilon=0.01\)\\
\(\operatorname{arsinh}\) & \((1,1)\) & 1.5 &
\(\mathcal N(-1,0.6^2)\to\mathcal N(1.1,0.35^2)\) &
\eqref{eq:experiment_arsinh_transform}, \(\kappa=2\) & none\\
Linear double integrator & \((4,2)\) & 1 &
\begin{tabular}[t]{@{}l@{}}\(\mathcal N\bigl((-2,-1,1.5,5),\operatorname{diag}(0.5,0.2,0.7,0.08)\bigr)\to\)\\
\(\mathcal N\bigl((2,1,0,-0.5),\Sigma_T\bigr)\), see caption note\end{tabular} &
\eqref{eq:experiment_linear_double_integrator} & none\\
Drag, Gaussian source & \((4,2)\) & 5 &
\(\mathcal N((1,8,2,0),0.1^2)\to\mathcal N((1,2,-1,0),0.1)\) &
\eqref{eq:experiment_double_integrator_drag_dynamics} & none\\
Drag, mixture source & \((4,2)\) & 5 &
\begin{tabular}[t]{@{}l@{}}\(\tfrac12\mathcal N((-0.5,8,2,0),0.1^2)+\tfrac12\mathcal N((2,8,2,0),0.1^2)\)\\
\(\to\mathcal N((1,2,-1,0),0.1)\)\end{tabular} &
\eqref{eq:experiment_double_integrator_drag_dynamics} & none\\
\bottomrule
\end{tabular}}
\par\smallskip
\footnotesize Linear double integrator: \(\Sigma_T\) has position block
\(\bigl(\begin{smallmatrix}0.25&0.15\\0.15&0.5\end{smallmatrix}\bigr)\), velocity block
\(\bigl(\begin{smallmatrix}0.1&-0.03\\-0.03&0.06\end{smallmatrix}\bigr)\), and zero
cross-covariance. Drag: \(\mathcal N(\cdot,0.1)\) has covariance \(0.1I_4\);
\(c_d=0.005\), \(\delta=10^{-4}\).
\end{table}

\paragraph{Training settings}
Table~\ref{tab:setup_training} lists the settings that differ between
experiments. Every multi-seed entry in the paper uses three training seeds with the
settings of its row; only the seed changes.

\begin{table}[p]
\centering
\caption{Training settings. \(K\): shooting networks; \(w\times\ell\): width
\(\times\) hidden layers; solver \(\times L\): integrator and steps per
segment; warm-up: warm-start updates; \(E\): epochs; \(N\): samples per
endpoint law; lr: initial learning rate; \(\lambda_{\mathrm{mom}}\): initial
\(\to\) final momentum weight; \(f_{\mathrm{pot}}/f_{\mathrm{dyn}}\):
continuation fractions; eval.: evaluation particles for the reported
metrics.}
\label{tab:setup_training}
\resizebox{\textwidth}{!}{%
\begin{tabular}{lrcccrrcrccc}
\toprule
Experiment & \(K\) & \(w\times\ell\) & Solver\(\times L\) & Warm-up & \(E\) & \(N\) & lr & \(\lambda_{\mathrm{term}}\) & \(\lambda_{\mathrm{mom}}\) & \(f_{\mathrm{pot}}/f_{\mathrm{dyn}}\) & Eval.\\
\midrule
S-tunnel congestion & 15 & \(64\times3\) & Euler\(\times30\) & 500 & 1500 & \(10^4\) & \(10^{-3}\) & 250 & \(0.1\to10\) & 0.25/0.25 & \(10^4\)\\
V-neck entropy & 10 & \(64\times3\) & RK4\(\times25\) & 500 & 750 & \(10^4\) & \(10^{-3}\) & 250 & \(0.1\to200\) & 0.25/0.25 & \(10^4\)\\
Gaussian mixture & 15 & \(128\times3\) & RK4\(\times30\) & 1000 & 850 & \(10^4\) & \(5\cdot10^{-4}\) & 250 & \(50\) & 0.25/0.25 & \(10^4\)\\
Unicycle, common heading & 10 & \(64\times3\) & RK4\(\times15\) & 1000 & 1500 & \(10^4\) & \(5\cdot10^{-4}\) & 350 & \(0.1\to50\) & 0.5/0.25 & \(3\times10^4\)\\
Unicycle, distinct headings & 20 & \(64\times3\) & RK4\(\times15\) & 1000 & 250 & \(10^4\) & \(5\cdot10^{-4}\) & 350 & \(0.1\to50\) & 0.25/0.25 & \(3\times10^4\)\\
Two-population unicycle & 15 & \(64\times3\) & Euler\(\times15\) & 100 & 1000 & 7500 & \(5\cdot10^{-4}\) & 500 & \(10\to200\) & none\(^{a}\) & 1024\\
Six-body Coulomb & 10 & \(64\times2\) & Euler\(\times30\) & 500 & 500 & \(10^4\) & \(5\cdot10^{-4}\) & 250 & \(0.1\to10\) & 0.25/0.25 & \(10^4\)\\
\(\operatorname{arsinh}\) & 5 & \(64\times2\) & Euler\(\times30\) & 250 & 1500 & \(10^4\) & \(5\cdot10^{-4}\) & 250 & \(0.1\to10\) & 0.25/0.25 & \(10^4\)\\
Linear double integrator\(^{b}\) & 15 & \(64\times3\) & RK4\(\times25\) & 250 & 2500 & \(10^4\) & \(5\cdot10^{-4}\) & 400 & \(0.1\to10\) & 0.5/0.25 & 4096\\
Drag, Gaussian source & 1 & \(32\times3\) & RK4\(\times15\) & 500 & 750 & \(10^4\) & \(5\cdot10^{-4}\) & 250 & n/a & 0.5/0.5 & \(10^4\)\\
Drag, mixture source & 2 & \(64\times3\) & Euler\(\times50\) & 250 & 1500 & \(10^4\) & \(5\cdot10^{-4}\) & 400 & \(0.1\to10\) & 0.25/0.25 & \(10^4\)\\
\bottomrule
\end{tabular}}
\par\smallskip
\footnotesize \(^{a}\)All potential and dynamics scales are fixed at one;
\(\lambda_{\mathrm{mom}}\) rises over the first half of training.
\(^{b}\)Double precision, \(25\%\) of the samples held out, and a warm-start
bridge with zero noise. Unicycle metrics average three evaluation draws of
\(10^4\) particles.
\end{table}

\paragraph{Studies}
The numerical ablation of Table~\ref{tab:shooting_terminal_full} trains one
seed per configuration with width \(128\), depth \(3\), Euler steps
\(L=300/K\), \(1000\) warm-up updates, \(850\) epochs, learning rate
\(5\cdot10^{-4}\), and a constant \(\lambda_{\mathrm{mom}}=50\); the
problem data are those of Table~\ref{tab:setup_problems}, except that the
two-population unicycle uses repulsion coefficient \(-12.5\). The solver
studies of Tables~\ref{tab:gmm_solver_resolution} and
\ref{tab:gmm_solver_refinement} use the Gaussian-mixture row of
Table~\ref{tab:setup_training} with \(K=10\) and the stated integrator and
number of steps. The replay and consistency
diagnostics of Section~\ref{sec:experiment_replay} evaluate trained models
on \(10^4\) particles, with \(32\) probe particles for the sensitivity ratio
and \(2048\) particles for greedy interface removal. The single-shooting
runs of Section~\ref{sec:single_shooting} use one network of width \(512\)
and depth \(5\) (S-tunnel) or \(3\) (Gaussian mixture), \(300\) Euler
steps, \(1000\) warm-up updates at learning rate \(10^{-3}\), learning
rate \(5\cdot10^{-4}\), \(\lambda_{\mathrm{term}}=400\), and \(2500\)
(S-tunnel) or \(850\) (Gaussian mixture) epochs, with the problem data of
Table~\ref{tab:setup_problems}; the potential scale rises over the first
\(75\%\) (S-tunnel) or \(25\%\) (Gaussian mixture) of the updates.

%% file: sections_ms/appendix_experiment.tex
\section{Additional numerical studies}
\label{sec:appendix_numerical_diagnostics}

\subsection{Integrator and step resolution}
\label{sec:appendix_solver_resolution}
On the Gaussian-mixture problem with \(K=10\), we train with explicit Euler
and classical RK4 at 15 and 30 steps per segment
(Table~\ref{tab:gmm_solver_resolution}). Training with 30 rather than 15
steps improves the terminal Sinkhorn and interface diagnostics for both
integrators. The action differences, at most \(0.8\), are below the seed
standard deviation of \(1.37\) reported for this problem in
Table~\ref{tab:density_experiment_metrics}, so we do not rank them.
Re-evaluating the 30-step models with 50 steps, without retraining, changes
action and terminal Sinkhorn by less than \(0.3\%\)
(Table~\ref{tab:gmm_solver_refinement}). This supports resolution stability
for these rollouts, not a general convergence guarantee.

\begin{table}[t]
    \centering
    \small
    \caption{
        Integrator and steps per segment used in training, on the
        Gaussian-mixture problem with \(K=10\). Classical RK4 uses four
        vector-field evaluations per step. All runs use the same training
        budget and Sinkhorn evaluation parameters; each is a single run.
    }
    \label{tab:gmm_solver_resolution}
    \resizebox{\linewidth}{!}{%
    \begin{tabular}{lrrrrr}
        \toprule
        Solver
        & Steps per segment
        & Action
        & Terminal Sinkhorn
        & Rel.\ interface defect
        & Training time
        \\
        \midrule
        Euler
        & 15
        & 78.2030
        & \(5.794\times10^{-2}\)
        & \(1.526\times10^{-1}\)
        & 4:03
        \\
        RK4
        & 15
        & 77.4999
        & \(4.056\times10^{-2}\)
        & \(4.229\times10^{-2}\)
        & 4:52
        \\
        \addlinespace
        Euler
        & 30
        & 77.4800
        & \(3.984\times10^{-2}\)
        & \(5.417\times10^{-2}\)
        & 4:05
        \\
        RK4
        & 30
        & 77.4007
        & \(3.893\times10^{-2}\)
        & \(3.895\times10^{-2}\)
        & 5:58
        \\
        \bottomrule
    \end{tabular}
    }
\end{table}

\begin{table}[t]
    \centering
    \small
    \caption{
        Stability under refinement of the ODE discretization. Models are
        trained with 30 ODE steps and reevaluated using either 30 or 50 steps,
        without retraining. Results are reported for the Gaussian-mixture
        problem with \(K=10\).
    }
    \label{tab:gmm_solver_refinement}
    \begin{tabular}{lrrrr}
        \toprule
        Solver
        & Eval.\ steps
        & Action
        & Terminal Sinkhorn
        & Rel.\ interface defect
        \\
        \midrule
        Euler
        & 30
        & 77.4800
        & \(3.984\times10^{-2}\)
        & \(5.417\times10^{-2}\)
        \\
        Euler
        & 50
        & 77.4497
        & \(3.973\times10^{-2}\)
        & \(4.220\times10^{-2}\)
        \\
        \addlinespace
        RK4
        & 30
        & 77.4007
        & \(3.893\times10^{-2}\)
        & \(3.895\times10^{-2}\)
        \\
        RK4
        & 50
        & 77.4007
        & \(3.893\times10^{-2}\)
        & \(3.896\times10^{-2}\)
        \\
        \bottomrule
    \end{tabular}
\end{table}

\subsection{Shooting resolution and terminal penalty}
\begin{figure}[pos=t]
\centering
\includegraphics[width=\linewidth]{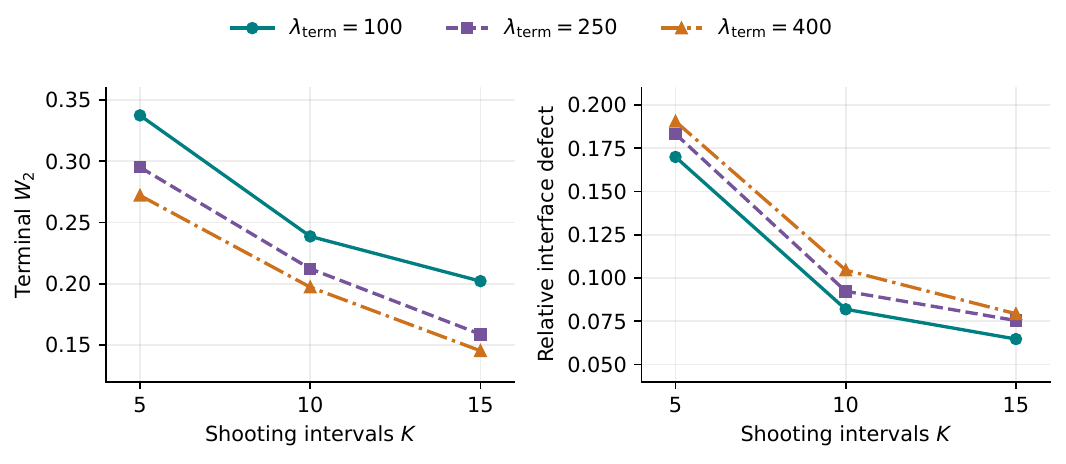}
\caption{Mean-field unicycle ablation with \(KL=300\) Euler steps.
All nine configurations are shown. Each curve fixes the terminal penalty;
varying \(K\) changes both shooting resolution and network count.}
\label{fig:shooting_penalty_ablation}
\end{figure}

This study varies the number of shooting intervals \(K\) and the terminal
weight \(\lambda_{\mathrm{term}}\) at a fixed total of \(KL=300\) Euler steps,
with an earlier, shorter training protocol than the main results, so its
actions and terminal errors should not be compared with them. Changing
\(K\) also changes the number of independent networks, so the comparison
does not isolate segmentation alone. For the mean-field unicycle
(Figure~\ref{fig:shooting_penalty_ablation}), increasing \(K\) improves both
terminal matching and interface consistency, and at fixed \(K\) a larger
terminal penalty improves matching but increases the interface defect.
These trends are not universal (Table~\ref{tab:shooting_terminal_full}): for
the single-population unicycle at \(\lambda_{\mathrm{term}}=400\), terminal
\(W_2\) rises from \(0.0603\) at \(K=10\) to \(0.0799\) at \(K=15\), and the
GMM runs with \(\lambda_{\mathrm{term}}=250\) reach terminal \(W_2\) of
\(1.45\) and \(1.37\) at \(K=5\) and \(K=15\), compared with \(0.21\)--\(0.45\)
for neighboring configurations. Refining the shooting grid therefore does
not change the trained solution monotonically, which is why
Section~\ref{sec:experiment_replay} tests globality by removing interfaces
instead.

\begin{table}[p]
    \centering
    \renewcommand{\arraystretch}{1.05}
    \caption{
        Complete joint ablation of the number of shooting intervals \(K\)
        and the terminal-discrepancy weight
        \(\lambda_{\mathrm{term}}\).
        The number of Euler steps per interval is \(L\), and the total
        number of Euler steps is fixed at \(M=KL=300\). Bold rows identify the configurations selected in the source ablation.
    }
    \label{tab:shooting_terminal_full}
   \resizebox{\textwidth}{!}{\begin{tabular}{lccrrrr}
\toprule
Problem
& \(K\)
& \(L\)
& \(\lambda_{\mathrm{term}}\)
& Terminal \(W_2\)
& Rel.\ interface defect
& Action \\
\midrule
GMM & 5  & 60 & 100 & 0.4537 & 0.0501 & 76.1694 \\
GMM & 5  & 60 & 250 & 1.4518 & 0.0652 & 76.5597 \\
GMM & 5  & 60 & 400 & 0.2356 & 0.0950 & 77.9592 \\
GMM & 10 & 30 & 100 & 0.2995 & 0.0618 & 76.2830 \\
GMM & 10 & 30 & 250 & 0.2115 & 0.0686 & 77.5143 \\
\textbf{GMM}
& \(\mathbf{10}\) & \(\mathbf{30}\) & \(\mathbf{400}\)
& \(\mathbf{0.1957}\) & \(\mathbf{0.0737}\) & \(\mathbf{77.9652}\) \\
GMM & 15 & 20 & 100 & 0.3647 & 0.0524 & 76.1328 \\
GMM & 15 & 20 & 250 & 1.3666 & 0.0557 & 76.5978 \\
GMM & 15 & 20 & 400 & 0.2055 & 0.0797 & 78.4796 \\
\addlinespace
Unicycle & 5  & 60 & 100 & 0.0904 & 0.0240 & 1.1117 \\
Unicycle & 5  & 60 & 250 & 0.0777 & 0.0423 & 1.1799 \\
Unicycle & 5  & 60 & 400 & 0.0681 & 0.0540 & 1.3144 \\
Unicycle & 10 & 30 & 100 & 0.0801 & 0.0448 & 1.1422 \\
\textbf{Unicycle}
& \(\mathbf{10}\) & \(\mathbf{30}\) & \(\mathbf{250}\)
& \(\mathbf{0.0603}\) & \(\mathbf{0.0538}\) & \(\mathbf{1.2404}\) \\
Unicycle & 10 & 30 & 400 & 0.0603 & 0.0709 & 1.3019 \\
Unicycle & 15 & 20 & 100 & 0.0788 & 0.0321 & 1.1350 \\
Unicycle & 15 & 20 & 250 & 0.0660 & 0.0474 & 1.2413 \\
Unicycle & 15 & 20 & 400 & 0.0799 & 0.0543 & 1.2554 \\
\addlinespace
Mean-field unicycle & 5  & 60 & 100 & 0.3373 & 0.1699 & 46.8312 \\
Mean-field unicycle & 5  & 60 & 250 & 0.2950 & 0.1832 & 47.7558 \\
Mean-field unicycle & 5  & 60 & 400 & 0.2720 & 0.1904 & 47.9335 \\
Mean-field unicycle & 10 & 30 & 100 & 0.2386 & 0.0819 & 42.9432 \\
Mean-field unicycle & 10 & 30 & 250 & 0.2122 & 0.0923 & 42.8068 \\
Mean-field unicycle & 10 & 30 & 400 & 0.1972 & 0.1045 & 42.5414 \\
Mean-field unicycle & 15 & 20 & 100 & 0.2021 & 0.0647 & 40.7839 \\
Mean-field unicycle & 15 & 20 & 250 & 0.1588 & 0.0754 & 40.9052 \\
\textbf{Mean-field unicycle}
& \(\mathbf{15}\) & \(\mathbf{20}\) & \(\mathbf{400}\)
& \(\mathbf{0.1453}\) & \(\mathbf{0.0793}\) & \(\mathbf{40.8394}\) \\
\bottomrule
    \end{tabular}}
\end{table}

%% file: sections_ms/appendix_replay.tex
\section{Interface removal and replay}
\label{sec:appendix_replay}
This appendix gives the definitions and full results behind
Section~\ref{sec:experiment_replay}. In the ordinary rollout, the momentum
is reset at every interior shooting time,
\(P_{t_k^+}(x)=\mathcal T_k(Q_{t_k}(x))\) for \(k=1,\ldots,K-1\). Because
continuity is only penalized in training, the momentum arriving at an
interface, \(P_{t_k^-}\), differs from the reset value by the defect
\eqref{eq:momentum_defect}. For a global solution, a single solution of the
Hamiltonian equations over the whole horizon, all defects vanish and
removing any set of resets leaves the rollout unchanged; ``global'' refers
to this consistency, not to global optimality among such solutions. In
finite precision the change caused by a removal combines the defects with
the sensitivity of the dynamics to the momentum, which we therefore measure
as well. All quantities are evaluated on the same source points
\(x\sim\mu\).

\emph{Interface removal.} For a set \(R\subseteq\{1,\ldots,K-1\}\), the
rollout without the interfaces in \(R\) keeps the incoming momentum at
\(t_k\), \(k\in R\), and resets it at the other interior times. Starting
from \(R=\emptyset\), we add at each step the interface whose removal
increases the terminal discrepancy least, until \(R=\{1,\ldots,K-1\}\).
This greedy order is a heuristic, so the resulting curve is a lower bound
on how many interfaces can be removed.

\emph{Replay.} The limit \(R=\{1,\ldots,K-1\}\) is the replay
\((\widetilde Q_t,\widetilde P_t)\). It starts from \(\widetilde Q_0(x)=x\)
and \(\widetilde P_{t_0^+}(x)=\mathcal T_0(x)\) and keeps the incoming
momentum at every interior shooting time,
\(\widetilde P_{t_k^+}=\widetilde P_{t_k^-}\), with population forces
evaluated through \(\widetilde\rho_t=\operatorname{Law}(\widetilde Q_t)\). It is
the single-shooting rollout of the learned initial field, and it coincides
with the ordinary rollout when all defects \eqref{eq:momentum_defect}
vanish. We follow how the two rollouts separate through the path deviation
\begin{equation}
    \delta(t)
    =
    \bigl(\mathbb E_{x\sim\mu}\|Q_t(x)-\widetilde Q_t(x)\|^2\bigr)^{1/2}.
    \label{eq:replay_path_deviation}
\end{equation}
On the replay we also measure how strongly the initial momentum controls the terminal position. For a particle with source point \(x\), let
\begin{equation}
    J(x)=\frac{\partial Q_T(x)}{\partial P_{t_0^+}(x)},
    \qquad
    \widetilde J(x)=\frac{\partial \widetilde Q_T(x)}{\partial \widetilde P_{t_0^+}(x)}
    \label{eq:terminal_momentum_jacobians}
\end{equation}
be the Jacobians of its terminal position with respect to its initial momentum,
with and without resets. The spectral norm \(\|J(x)\|_2\) is the largest
factor by which a small change of the initial momentum is amplified in the
terminal position. The sensitivity ratio is
\begin{equation}
    s=\operatorname{median}_{i}\,
    \frac{\|\widetilde J(x_i)\|_2}{\|J(x_i)\|_2},
    \label{eq:sensitivity_ratio}
\end{equation}
over probe particles \(x_1,\ldots,x_{32}\) in an ensemble of 1024. Both
Jacobians are computed exactly by forward-mode differentiation through the
rollout of the whole ensemble, population forces included; \(\widetilde J\)
is evaluated along the replay trajectory.

\begin{table}[t]
\centering\small
\setlength{\tabcolsep}{4pt}
\caption{Ordinary rollout versus replay, for one trained model per
problem. The terminal discrepancy is the square root of the Sinkhorn
divergence \eqref{eq:population_sinkhorn_divergence}, evaluated on \(10^4\)
particles with the same estimator for every problem, so it differs from the
problem-specific errors in the other tables. The sensitivity ratio is
\eqref{eq:sensitivity_ratio}.}
\label{tab:replay}
\resizebox{\linewidth}{!}{%
\begin{tabular}{lcccc}
\toprule
Problem & \(K\) & Terminal discrepancy (ordinary \(\to\) replay) & Rel.\ interface defect & Sensitivity ratio\\
\midrule
V-neck entropy & 10 & \(0.072\to0.164\) & 0.004 & 18\\
Unicycle, common heading & 10 & \(0.043\to0.631\) & 0.067 & 3.6\\
Two-population unicycle, full & 15 & \(0.150\to5.71\) & 0.085 & 1289\\
Drag, mixture source & 2 & \(0.144\to1.04\) & 0.408 & 3.9\\
Gaussian mixture & 10 & \(0.197\to1.12\) & 0.039 & 9.7\\
\bottomrule
\end{tabular}
}
\end{table}
Figure~\ref{fig:greedy_removal} in Section~\ref{sec:experiment_replay}
follows the terminal discrepancy and the action along the removal sequence
for one trained model per problem, evaluated on 2048 particles. For the V-neck and the Gaussian mixture, about
half of the interfaces can be removed with little loss; the two unicycle
problems lose accuracy gradually; the single
interface of the drag model is essential. The resets are thus part of the
learned solution rather than a training device that can be dropped
afterwards, although in most problems a subset of them suffices. The
action does not reveal this. It changes by less than \(2\%\) while at
least half of the interfaces are kept, but once the target is lost it can
move in either direction, falling by \(12\%\) for the unicycle and rising
by \(81\%\) for the two-population problem, so a lower action without the
resets does not indicate a better solution.

\begin{figure}[pos=t]
\centering
\includegraphics[width=\linewidth]{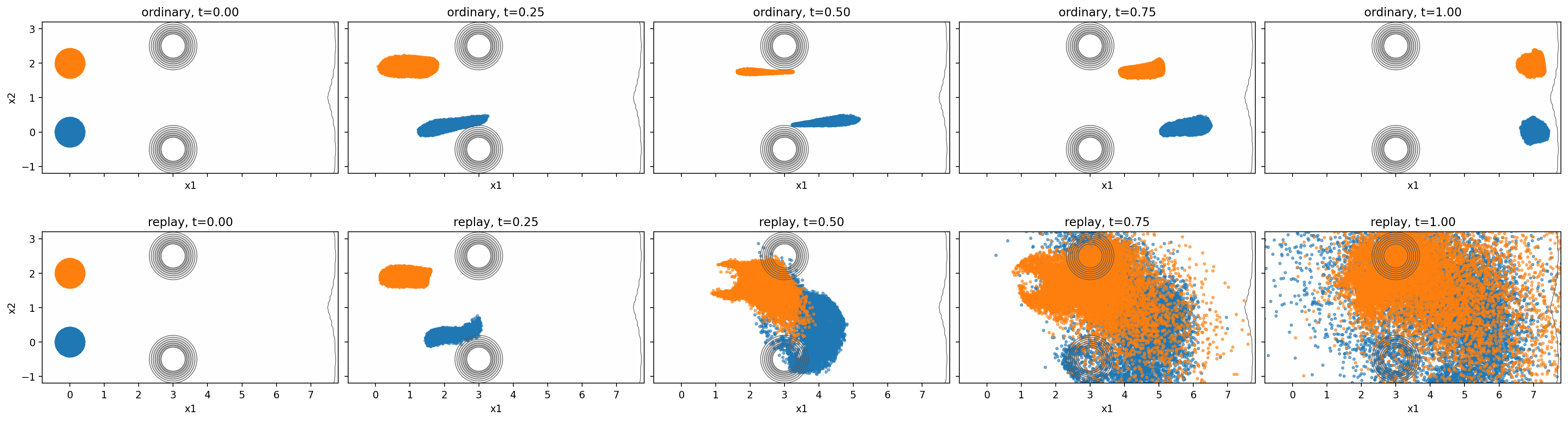}
\caption{Two-population unicycle, full objective (seed 0). Top: ordinary
rollout. Bottom: replay of the same trained model without interior
resets. Without the resets the populations cross after the first interface,
reach the obstacles, and spread over the domain.}
\label{fig:replay_two_unicycle}
\end{figure}

Every removal sequence ends at the replay (Table~\ref{tab:replay}), and
there the answer is clear: none of the trained
models is a global solution. Without the resets the terminal discrepancy
grows by factors between about \(2\), for the V-neck, and \(38\), for the
two-population unicycle, whose replayed populations cross into each other
after the first interface and spread over the domain
(Figure~\ref{fig:replay_two_unicycle}); their minimum pairwise distance
drops from \(1.22\) to \(10^{-3}\). The models closest to a global solution
are those that tolerate the most removals, and the replay shows where the
others need their resets. In the four models with \(K\geq10\), the path
deviation \eqref{eq:replay_path_deviation} stays below \(5\%\) of its
terminal value until \(t\approx0.23T\)--\(0.33T\) and reaches half of it
at \(t\approx0.65T\)--\(0.74T\). The removal order largely follows this
profile: in three of these models the first interface removed lies early
in the horizon (\(t_k\leq0.2T\)), where little error has accumulated, and
in the V-neck and the Gaussian mixture the interfaces kept longest lie near
the middle of the horizon, where \(\delta\) grows fastest. The single
unicycle is the exception; the first interface it removes is at \(T/2\).

The loss can be this large because the replay is far more sensitive to its
initial momentum than the ordinary rollout. The sensitivity ratio lies
between \(3.6\) and about \(1300\): with the resets, a small error in the
initial momentum moves the terminal position that many times less than
without them, so the small mismatches that the resets correct at every
interface are amplified when they are left in place. This is the role
multiple shooting plays for ordinary boundary value problems, and it
carries over to transport between densities. The largest ratio, for the
two-population unicycle, is already large without the population forces:
for the model trained with the same protocol on obstacle avoidance alone,
the median of \(\|\widetilde J\|_2\) is \(24.5\), that of \(\|J\|_2\) is
\(0.074\), and \(s=348\). Adding repulsion and entropy raises the median
of \(\|\widetilde J\|_2\) to \(75.1\) (\(s=1289\)), while the median of
\(\|J\|_2\) stays nearly unchanged at \(0.059\).

Since the resets correct the momentum mismatch, one might expect its size,
the interface defect, to predict how much is lost without them. It does
not: the Gaussian-mixture model has a defect of only \(0.039\) but its
replay discrepancy grows sixfold, while the drag model has the largest
defect, \(0.408\), and its single interface is still essential. The defect
measures how large the mismatch is at each interface, whereas the replay
and the removal curve measure how much it matters downstream, and hence how
close the learned solution is to a global one; we report them alongside the
defect for this reason. They also separate solutions that the terminal
discrepancy alone does not: on the V-neck, two models trained with the same
objective reach the target along the different branches discussed in
Section~\ref{sec:standard_dynamics_experiments}, and the rotating branch
replays with a small loss, whereas the order-preserving branch collapses
after the bottleneck.
Finally, the replay is not a single-shooting model in the sense of
Section~\ref{sec:single_shooting}: its initial field was trained together
with the downstream resets and is not expected to transport the population
on its own.

%% file: sections_ms/appendix_continuation.tex
\section{Potential and dynamics continuation}
\label{sec:algorithm_continuation_details}

The drift, mobility, and potential are defined by
\eqref{eq:hamiltonian_continuation_components} in the main text.
The corresponding state-space Hamiltonian is
\begin{equation}
    H_{t,e}(x,p)
    :=
    p^\top f_{t,e}(x)
    +\frac12p^\top A_{t,e}(x)p.
    \label{eq:continued_state_hamiltonian}
\end{equation}
At \(\eta_e=\gamma_e=0\), this reduces to the OT problem. At \(\eta_e=\gamma_e=1\), it is exactly the
target Hamiltonian associated with
\eqref{eq:control_affine_action_problem}.
The intermediate systems are used only as an optimization homotopy; they need
not themselves coincide with a physical control model.

For \(t\in(t_k,t_{k+1})\), the continued particle equations are
\begin{subequations}
\label{eq:continued_particle_dynamics}
\begin{align}
    \dot Q_t^\vartheta
    &={}
    f_{t,e}(Q_t^\vartheta)
    +A_{t,e}(Q_t^\vartheta)P_t^\vartheta,
    \label{eq:continued_position_dynamics}
    \\
    \dot P_t^\vartheta
    &={}
    -\nabla_xH_{t,e}(Q_t^\vartheta,P_t^\vartheta)
    -\gamma_e
    \nabla_x\frac{\delta F}{\delta\rho}
    [\rho_t^\vartheta](Q_t^\vartheta),
    \label{eq:continued_momentum_dynamics}
    \\
    \rho_t^\vartheta
    &={}
    \operatorname{Law}(Q_t^\vartheta).
    \label{eq:continued_particle_law}
\end{align}
\end{subequations}

The continued reduced action is
\begin{align}
    \mathcal A_{\mathrm{ms}}^{e}(\vartheta)
    :={}&
    \sum_{k=0}^{K-1}
    \int_{t_k}^{t_{k+1}}
    \left[
        \frac12
        \mathbb E
        \left[
            (P_t^\vartheta)^\top
            A_{t,e}(Q_t^\vartheta)
            P_t^\vartheta
        \right]
        -\gamma_eF[\rho_t^\vartheta]
    \right]dt.
    \label{eq:continued_multiple_shooting_action}
\end{align}
One possible schedule is
\begin{equation}
    \eta_e
    =
    \min\left\{1,\frac{e}{E_{\mathrm{dyn}}}\right\},
    \qquad
    \gamma_e
    =
    \min\left\{1,\frac{e}{E_{\mathrm{pot}}}\right\}.
    \label{eq:linear_continuation_schedule}
\end{equation}
Choose \(0<E_{\mathrm{dyn}},E_{\mathrm{pot}}<E-1\) so that training
continues with the target equations after the schedules reach one.
The two schedules need not coincide. In problems without a population
potential, we set \(\gamma_e=1\) and continue only the drift and mobility. For
sharp potential forces, the potential schedule may be delayed relative to the
dynamical schedule.

%% file: sections_ms/appendix_meanfield_benchmarks.tex
\section{Underactuated mean-field unicycle diagnostics}
\label{sec:appendix_meanfield_unicycle}

\begin{align}
        \dot z_t=G(z_t)u_t,
    \qquad
    u_t=(v^1_t,\omega^1_t,v^2_t,\omega^2_t),
    \label{eq:two_unicycle_dynamics}
\end{align}
with
\[
G(z)=
\begin{bmatrix}
0&1&0&0\\
\cos\theta^1&0&0&0\\
\sin\theta^1&0&0&0\\
0&0&0&1\\
0&0&\cos\theta^2&0\\
0&0&\sin\theta^2&0
\end{bmatrix}.
\]

Let \(\rho_t\) denote the joint law of \((z^1_t,z^2_t)\), and let
\(\rho_t^1\) and \(\rho_t^2\) denote its two population marginals. We consider
the variational problem
\begin{equation}
\begin{aligned}
\inf_{\rho,u}\;
\int_0^1
\Bigg\{
    &\frac12
    \mathbb E_{\rho_t}
    \left[
        \sum_{i=1}^2
        \left(
            |v_t^i|^2 + |\omega_t^i|^2
        \right)
    \right] \\
    &\quad
    - \lambda_{\mathrm{obs}} F_{\mathrm{obs}}[\rho_t]
    - \lambda_{\mathrm{rep}}
      F_{\mathrm{rep}}[\rho_t^1,\rho_t^2] \\
    &\quad
    - \lambda_{\mathrm{ent}}
      \left(
          \operatorname{Ent}(\rho_t^1)
          + \operatorname{Ent}(\rho_t^2)
      \right)
\Bigg\}\,dt .
\end{aligned}
\label{eq:two_unicycle_problem}
\end{equation}
subject to \eqref{eq:two_unicycle_dynamics} and the endpoint constraints
\(
    \rho_0=\mu,
    \)  and \( \rho_1=\nu.
\)
Here \(F_{\mathrm{obs}}\) penalizes mass near the obstacles,
\(F_{\mathrm{rep}}\) introduces repulsion between the two populations, and the entropy term promotes spatial spreading within each population.

Table~\ref{tab:unicycle_mean_field_ablation} reports the three ablations
for a single training seed, with the full objective for the same seed for
reference; Table~\ref{tab:unicycle_mean_field} in the main text reports the
full objective over three seeds. Position and heading errors are reported
separately for the two population marginals because their ground spaces
differ. Without population terms the two populations pass the gap side by
side. Adding repulsion produces the turn-taking speed schedules described in
the main text, and adding entropy stretches each population along its
direction of travel.

\begin{table}[t]
\centering\small
\caption{Two-population objective ablation, training seed 0. Columns as in
Table~\ref{tab:unicycle_mean_field}. The runs minimize different objectives,
so their actions are not comparable.}
\label{tab:unicycle_mean_field_ablation}
\resizebox{\linewidth}{!}{%
\begin{tabular}{lcccccc}
\toprule
Configuration & Joint \(W_2\) & Position \(W_2\) & Heading \(W_2\) & Rel.\ interface defect & Action & Training time\\
\midrule
Obs. & 0.1453 & \((0.0317,0.0280)\) & \((0.0700,0.1066)\) & 0.0316 & 49.96 & 10.8 min\\
Obs.+Int. & 0.1527 & \((0.0438,0.0446)\) & \((0.0447,0.0791)\) & 0.0484 & 51.44 & 10.9 min\\
Obs.+Ent. & 0.1661 & \((0.0528,0.0518)\) & \((0.1301,0.1420)\) & 0.0658 & 41.29 & 14.6 min\\
Obs.+Int.+Ent. & 0.1965 & \((0.0867,0.0846)\) & \((0.0834,0.1285)\) & 0.0868 & 49.01 & 16.7 min\\
\bottomrule
\end{tabular}
}
\end{table}

%% file: sections_ms/appendix_control_benchmarks.tex
\section{Analytic control-affine benchmarks}
\label{sec:appendix_control_benchmarks}

\subsubsection{Nonlinear \texorpdfstring{\(\operatorname{arsinh}\)}{arsinh}
transport}
\label{sec:experiment_arsinh}

We begin with the scalar controlled dynamics
\begin{equation}
    \dot X_t
    =
    \sqrt{1+X_t^2}
    \left(
        \kappa\,\operatorname{arsinh}(X_t)+u_t
    \right),
    \qquad
    J(u)
    =
    \frac12\int_0^T u_t^2\,dt.
    \label{eq:arsinh_control_problem}
\end{equation}
This example has a nonlinear drift and a state-dependent control matrix,
\begin{equation}
    f(x)
    =
    \kappa\sqrt{1+x^2}\operatorname{arsinh}(x),
    \qquad
    G(x)=\sqrt{1+x^2}.
    \label{eq:arsinh_affine_components}
\end{equation}
Nevertheless, the change of variables
\begin{equation}
    Y_t=\operatorname{arsinh}(X_t)
    \label{eq:arsinh_coordinate_change}
\end{equation}
reduces \eqref{eq:arsinh_control_problem} to the linear system
\begin{equation}
    \dot Y_t=\kappa Y_t+u_t.
    \label{eq:arsinh_linearized_dynamics}
\end{equation}
We prescribe Gaussian endpoint distributions in the original coordinate,
\begin{equation}
    X_0\sim\mu=\mathcal N(m_0,s_0^2),
    \qquad
    X_T\sim\nu=\mathcal N(m_T,s_T^2),
    \label{eq:arsinh_gaussian_boundaries}
\end{equation}
with \(\kappa=2\), \(T=1.5\), \((m_0,s_0)=(-1,0.6)\), and
\((m_T,s_T)=(1.1,0.35)\). The corresponding laws of \(Y\),
\begin{equation}
    (\operatorname{arsinh})_\#\mu,
    \qquad
    (\operatorname{arsinh})_\#\nu,
    \label{eq:arsinh_original_boundaries}
\end{equation}
are non-Gaussian. For the linear system \eqref{eq:arsinh_linearized_dynamics}
a particle moving from \(y_0\) to \(y_T\) has minimum energy
\(c(y_0,y_T)=(y_T-e^{\kappa T}y_0)^2/(2D_T)\) with
\(D_T=(e^{2\kappa T}-1)/(2\kappa)\). Since
\(\partial^2c/\partial y_0\partial y_T<0\), the optimal coupling is the
monotone one, and because \(\operatorname{arsinh}\) is increasing it is also
monotone in \(X\). The exact transport map is therefore
\(x\mapsto m_T+(s_T/s_0)(x-m_0)\), and each particle follows the
minimum-energy path of \eqref{eq:arsinh_linearized_dynamics} between
\(\operatorname{arsinh}(x)\) and the arsinh of its image. The transformed
problem provides this closed-form reference, while the algorithm is trained
and evaluated entirely in the nonlinear \(X\)-coordinate.

For this problem, the reduced Hamiltonian is
\begin{equation}
    H_{\mathrm{arsinh}}(x,p)
    =
    \kappa\sqrt{1+x^2}\operatorname{arsinh}(x)\,p
    +
    \frac12(1+x^2)p^2.
    \label{eq:arsinh_hamiltonian}
\end{equation}
The optimal feedback control and particle Hamiltonian dynamics are
\begin{subequations}
\label{eq:arsinh_particle_dynamics}
\begin{align}
    u_t^*
    &=
    \sqrt{1+Q_t^2}\,P_t,
    \label{eq:arsinh_optimal_control}
    \\
    \dot Q_t
    &=
    \kappa\sqrt{1+Q_t^2}\operatorname{arsinh}(Q_t)
    +(1+Q_t^2)P_t,
    \label{eq:arsinh_particle_position}
    \\
    \dot P_t
    &=
    -\kappa
    \left(
        1+
        \frac{Q_t\operatorname{arsinh}(Q_t)}
        {\sqrt{1+Q_t^2}}
    \right)P_t
    -Q_tP_t^2.
    \label{eq:arsinh_particle_momentum}
\end{align}
\end{subequations}
This experiment tests whether the learned shooting maps remain accurate under
a nonlinear coordinate transformation and state-dependent actuation.

\subsubsection{Linear double integrator}
\label{sec:experiment_linear_double_integrator}

Let \(q_t,v_t,u_t\in\mathbb R^2\), and define the four-dimensional state
\(X_t=(q_t^\top,v_t^\top)^\top\). The controlled dynamics are
\begin{equation}
    \dot q_t=v_t,
    \qquad
    \dot v_t=u_t,
    \label{eq:linear_double_integrator}
\end{equation}
or equivalently
\begin{equation}
    \dot X_t=AX_t+Bu_t,
    \qquad
    A=
    \begin{bmatrix}
        0&I_2\\
        0&0
    \end{bmatrix},
    \qquad
    B=
    \begin{bmatrix}
        0\\
        I_2
    \end{bmatrix}.
    \label{eq:linear_double_integrator_matrices}
\end{equation}
The control acts only on the acceleration coordinates. This
example therefore tests the control-affine formulation in an underactuated
state space.

Writing the momentum as \(P_t=(P_{q,t}^\top,P_{v,t}^\top)^\top\), the reduced
Hamiltonian is
\begin{equation}
    H_{\mathrm{DI}}(q,v,p_q,p_v)
    =
    p_q^\top v+\frac12\lVert p_v\rVert^2.
    \label{eq:linear_double_integrator_hamiltonian}
\end{equation}
The optimal control and particle equations are
\begin{subequations}
\label{eq:linear_double_integrator_particle_system}
\begin{align}
    u_t^*&=P_{v,t},
    \label{eq:linear_double_integrator_control}
    \\
    \dot Q_t&=V_t,
    &
    \dot V_t&=P_{v,t},
    \label{eq:linear_double_integrator_state}
    \\
    \dot P_{q,t}&=0,
    &
    \dot P_{v,t}&=-P_{q,t}.
    \label{eq:linear_double_integrator_costate}
\end{align}
\end{subequations}
Hence the optimal acceleration is affine in time and the position
characteristics are cubic polynomials.

For horizon \(T\), the state transition matrix and controllability Gramian are
\begin{equation}
    \mathsf E_T=e^{AT}
    =
    \begin{bmatrix}
        I_2&TI_2\\
        0&I_2
    \end{bmatrix},
    \qquad
    W_T
    =
    \int_0^T
    e^{A(T-s)}BB^\top e^{A^\top(T-s)}\,ds
    =
    \begin{bmatrix}
        \frac{T^3}{3}I_2&\frac{T^2}{2}I_2\\
        \frac{T^2}{2}I_2&TI_2
    \end{bmatrix}.
    \label{eq:double_integrator_gramian}
\end{equation}
For fixed endpoints \(x_0,x_T\), the exact minimum-energy control is
\begin{equation}
    u_t^*
    =
    B^\top e^{A^\top(T-t)}
    W_T^{-1}
    \left(x_T-\mathsf E_Tx_0\right).
    \label{eq:double_integrator_exact_control}
\end{equation}
Consequently, Gaussian endpoint distributions admit an explicit reference
solution through Gaussian optimal transport under the quadratic cost induced
by \(W_T^{-1}\). We use this solution to evaluate terminal accuracy, action
error, and the learned shooting momenta.

\paragraph{Segment sensitivity to the shooting momentum}
\label{sec:appendix_di_segment_sensitivity}
Consider a shooting segment \([t_k,t_k+h]\) that starts at the state
\((q,v)\) with predicted momentum
\((P_q,P_v)=\mathcal P_{\vartheta_k}(q,v)\), and let \(s=t-t_k\in[0,h]\).
The flow of \eqref{eq:linear_double_integrator_particle_system} is
\begin{equation}
\begin{aligned}
P_q(s)&=P_q, &
P_v(s)&=P_v-P_q\,s,\\
v(s)&=v+P_v\,s-\tfrac12P_q\,s^2, &
q(s)&=q+v\,s+\tfrac12P_v\,s^2-\tfrac16P_q\,s^3.
\end{aligned}
\label{eq:di_segment_flow}
\end{equation}
Differentiating the end state \((q(h),v(h),P_v(h))\) with respect to the
shooting momentum gives
\begin{equation}
\frac{\partial\bigl(q(h),v(h),P_v(h)\bigr)}{\partial P_q}
=-\Bigl(\frac{h^3}{6},\frac{h^2}{2},h\Bigr)I_2,
\qquad
\frac{\partial\bigl(q(h),v(h),P_v(h)\bigr)}{\partial P_v}
=\Bigl(\frac{h^2}{2},h,1\Bigr)I_2.
\label{eq:di_segment_sensitivity}
\end{equation}
A change \(\delta\) in \(P_q\) therefore moves the end of the segment by
\(-\delta(h^2/2,h^3/6)\) in \((v,q)\), whereas the same change in \(P_v\)
moves it by \(\delta(h,h^2/2)\). Relative to \(P_v\), the effect of \(P_q\)
is smaller by a factor \(h/2\) in velocity and \(h/3\) in position. Its
remaining effect is the change \(-h\delta\) in the incoming momentum
\(P_v(t_{k+1}^-)\), at the node where the next network predicts \(P_v\)
again; it is therefore penalized mainly through the interface defect and,
weakly, through terminal matching. For single shooting, \(h=T\) and there
is no intermediate node, so a change in \(P_q\) moves the terminal state by
\(-\delta(T^2/2,T^3/6)\), which is not small. Explicit Euler with \(L\)
substeps of size \(h/L\) gives the same leading orders: the \(h^2/2\)
coefficients are multiplied by \(1-1/L\) and the \(h^3/6\) coefficient by
\((1-1/L)(1-2/L)\).

\begin{figure}[pos=t]
    \centering
    \includegraphics[width=0.95\linewidth]{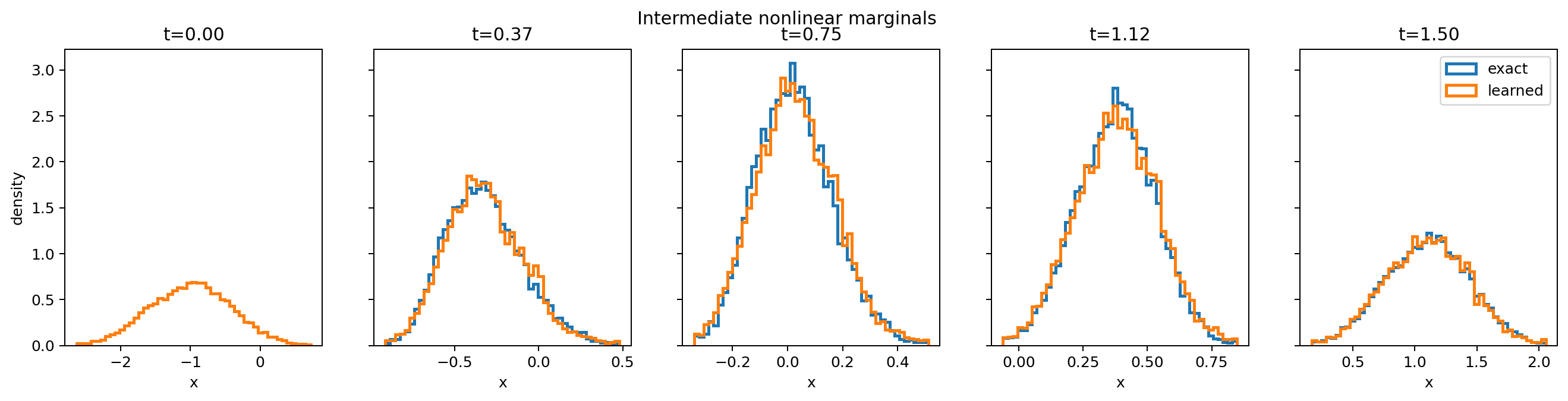}
    \vspace{0.4em}
    \subfloat[Learned versus exact shooting momenta]{\includegraphics[width=0.48\linewidth]{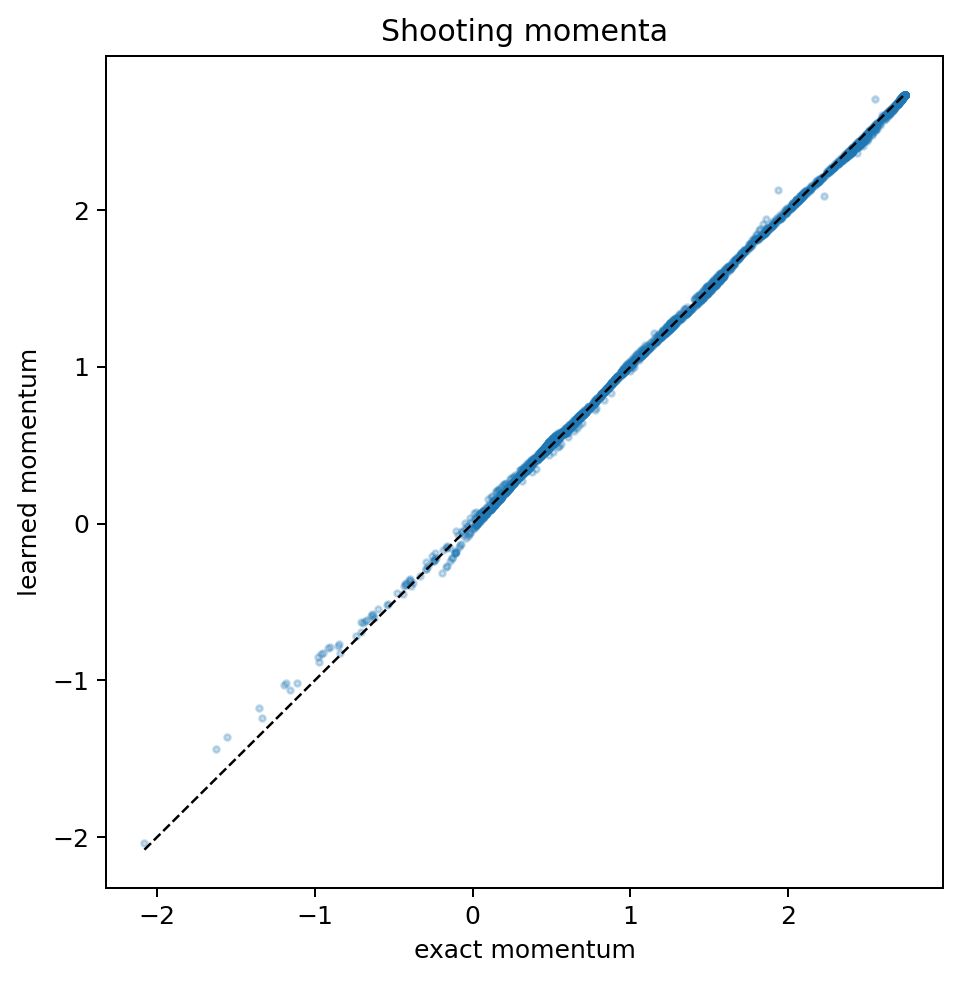}}
    \hfill
    \subfloat[Learned and exact trajectories]{\includegraphics[width=0.48\linewidth]{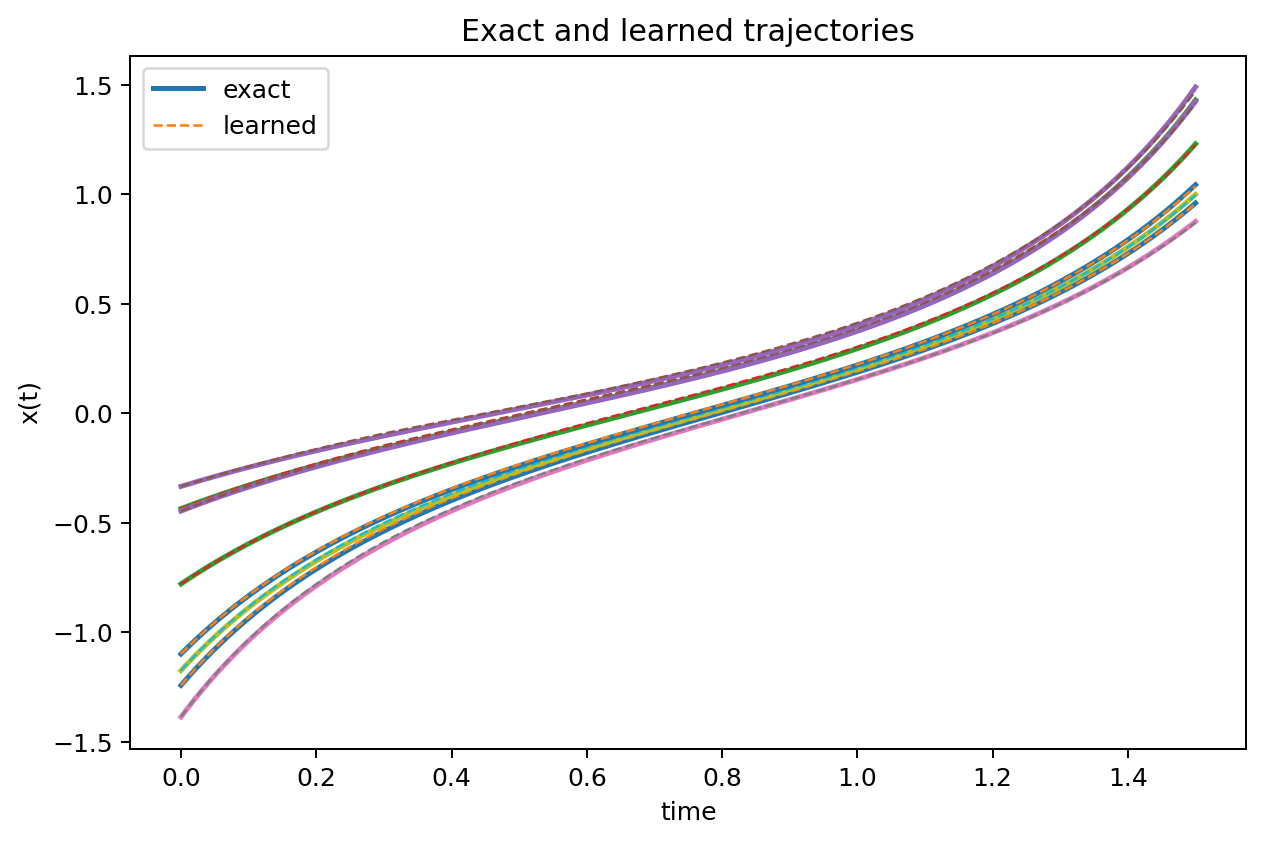}}
    \caption{Learned and exact diagnostics for the nonlinear \(\operatorname{arsinh}\) benchmark (seed 0). The endpoint laws are Gaussian in \(X\), but the intermediate marginals are skewed because the paths are linear-system paths in \(Y=\operatorname{arsinh}(X)\).}
    \label{fig:arsinh_exact_diagnostics}
\end{figure}

\begin{figure}[pos=t]
    \centering
    \subfloat[Endpoint marginals]{\includegraphics[width=0.48\linewidth]{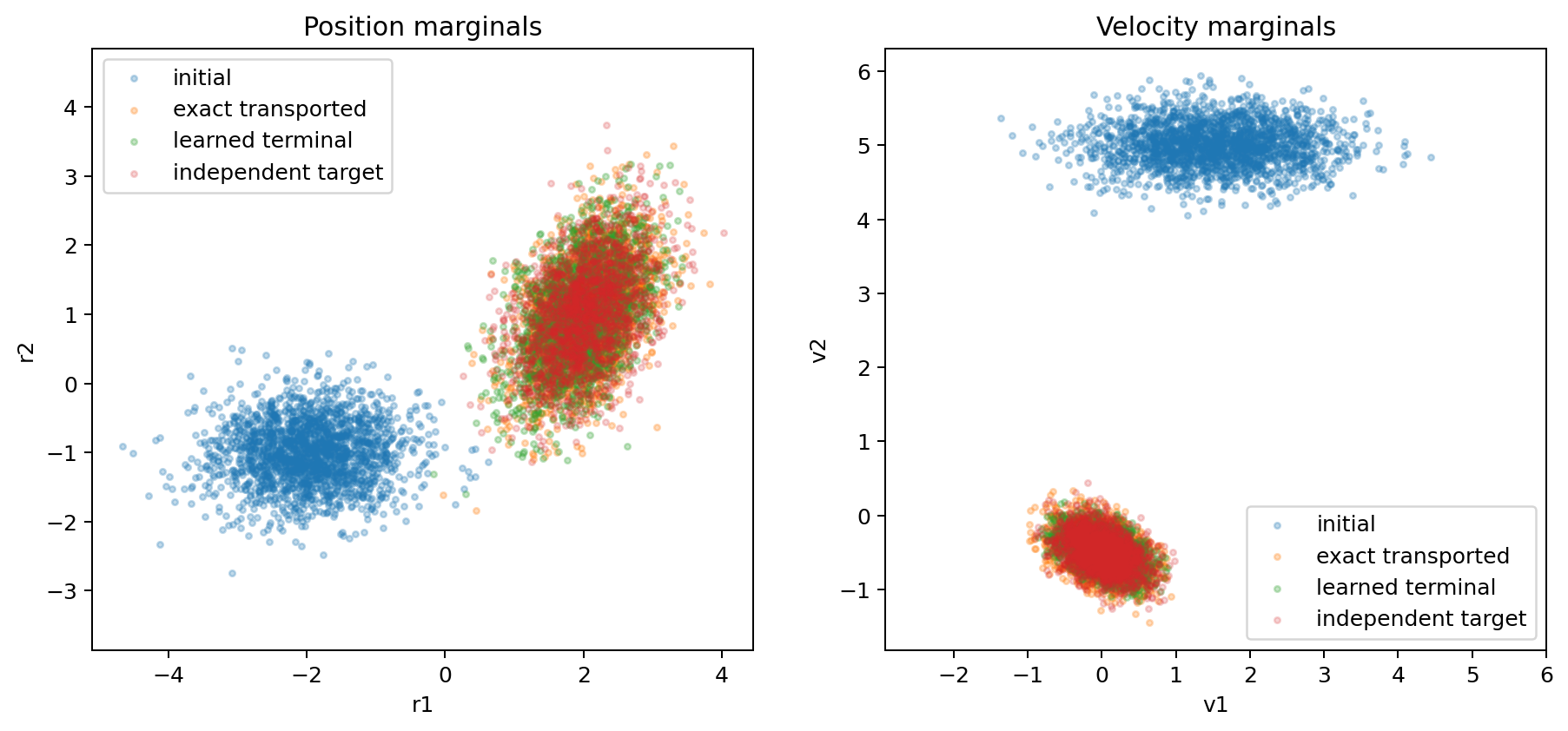}}
    \hfill
    \subfloat[Moment errors along the path]{\includegraphics[width=0.48\linewidth]{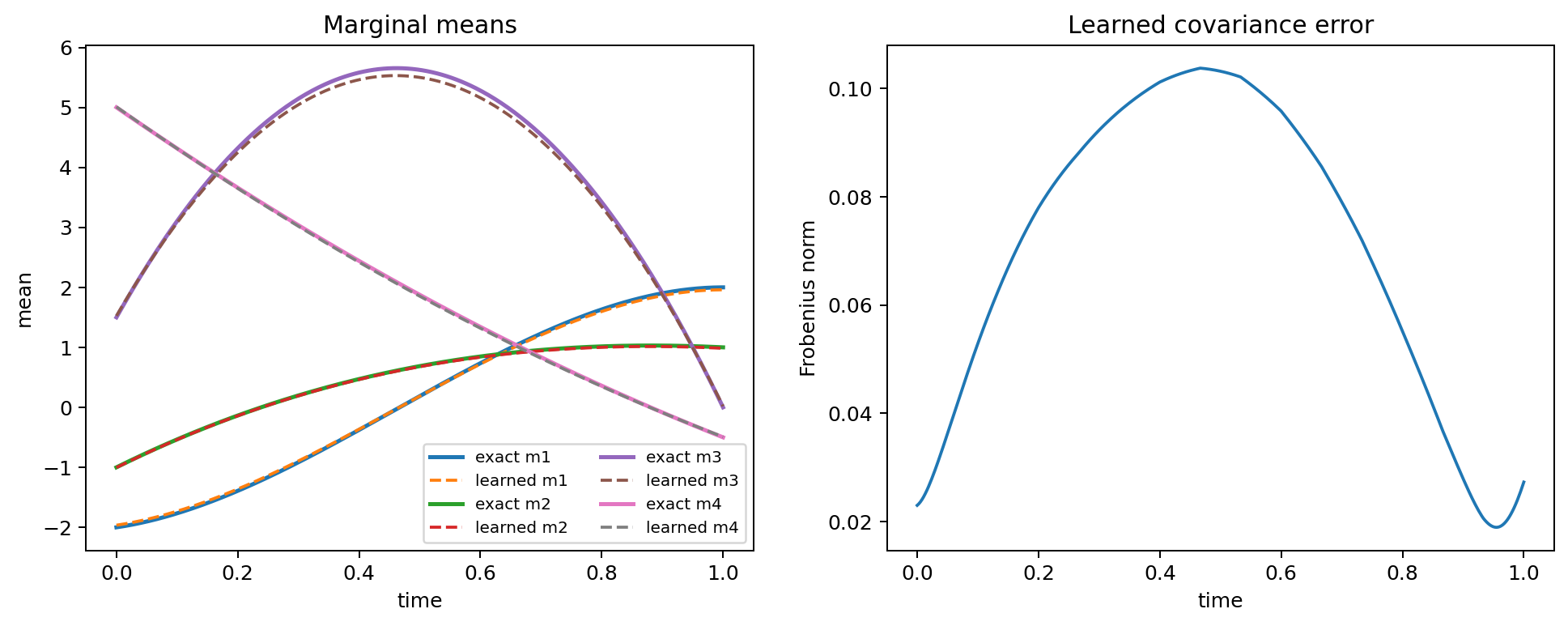}}

    \subfloat[Position trajectories]{\includegraphics[width=0.48\linewidth]{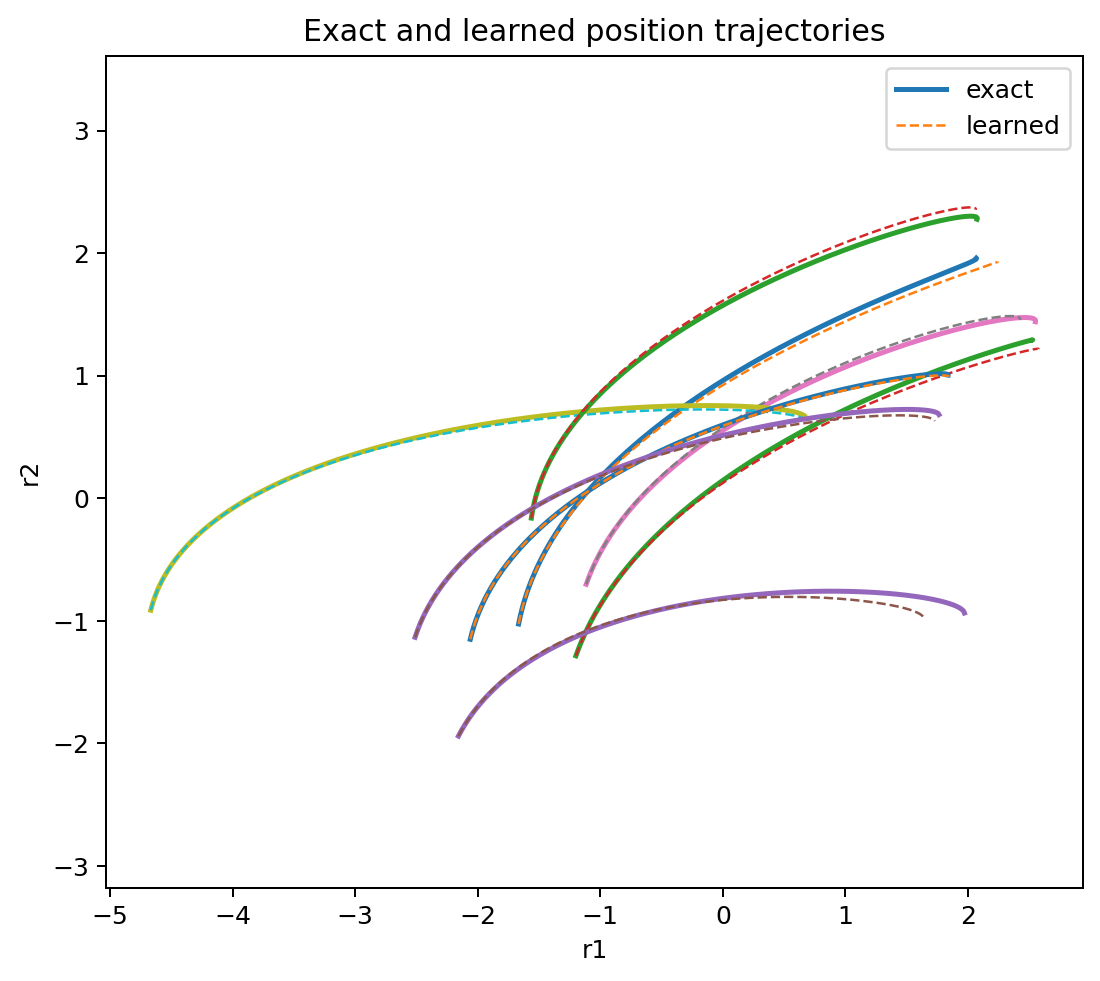}}
    \hfill
    \subfloat[Learned versus exact momenta]{\includegraphics[width=0.48\linewidth]{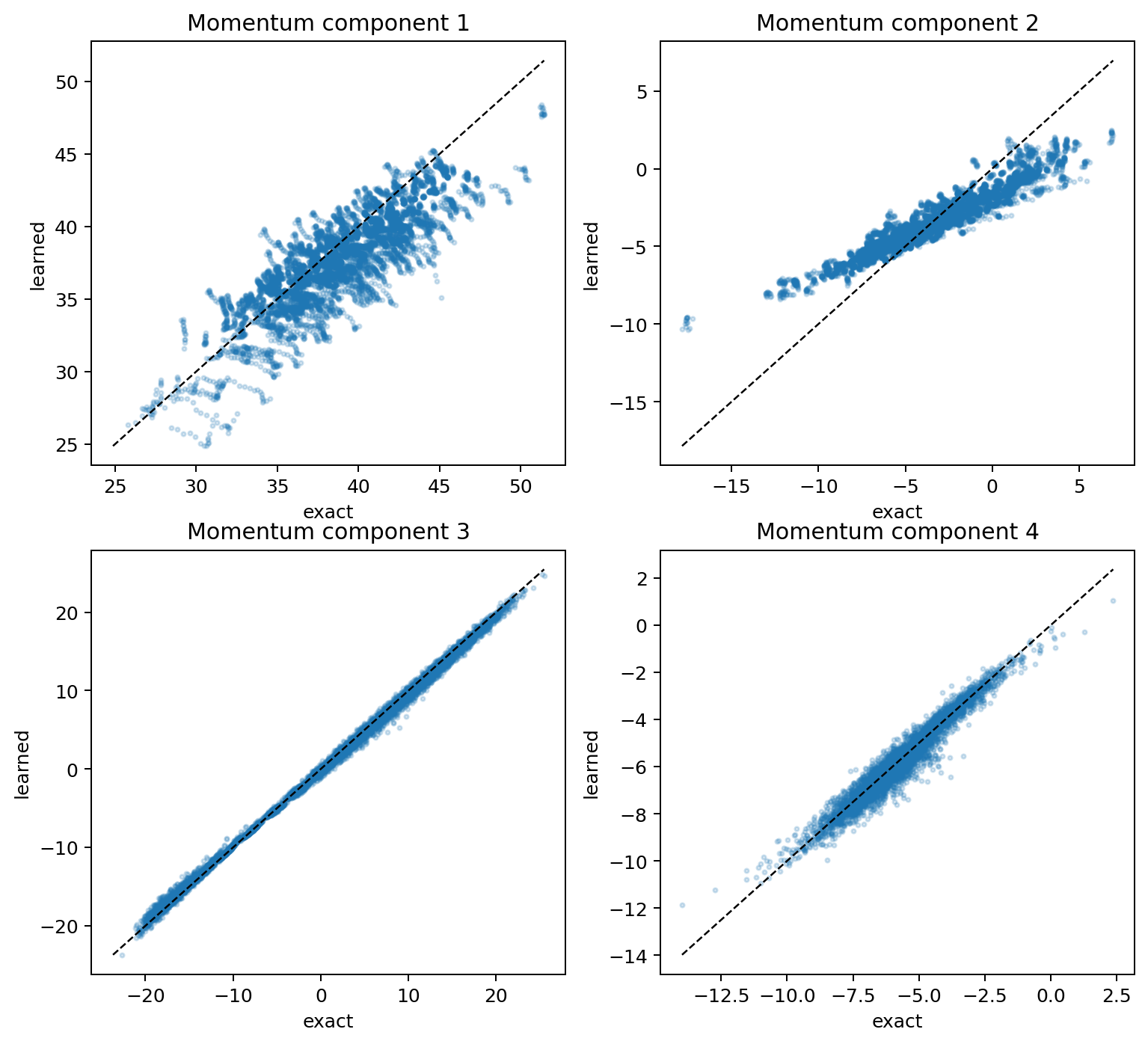}}
    \caption{Analytic-reference diagnostics for the linear double integrator. NMS is compared against the closed-form Gaussian transport solution.}
    \label{fig:double_integrator_exact_diagnostics}
\end{figure}

\section{Additional unicycle diagnostics}
\label{sec:appendix_unicycle_diagnostics}

The main text reports mode masses, per-mode terminal discrepancy, control energy, and interface consistency
for the two unicycle configurations. The plots below show the learned
intermediate marginals, terminal laws, and control distributions;
Section~\ref{sec:appendix_unicycle_pdhg} describes the grid-based PDHG reference.

\begin{figure}[pos=t]
    \centering
    \subfloat[Common-heading marginals]{\includegraphics[width=0.48\linewidth]{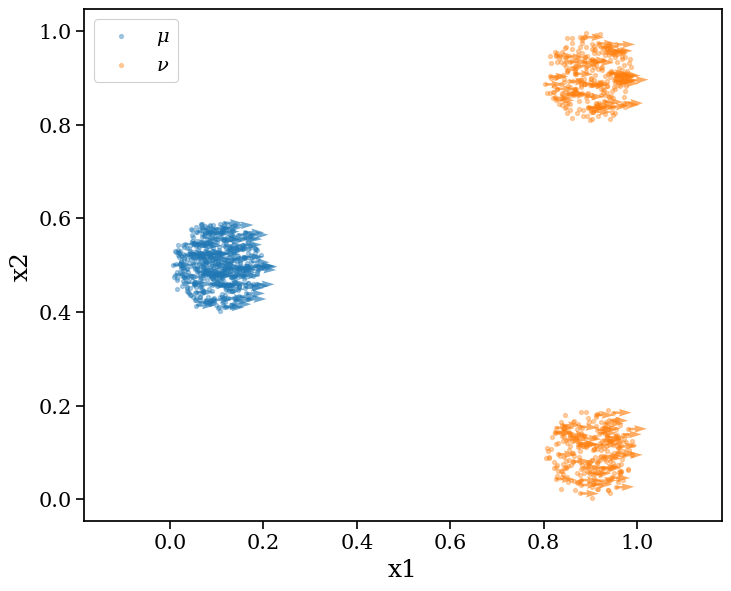}}
    \hfill
    \subfloat[Distinct-heading marginals]{\includegraphics[width=0.48\linewidth]{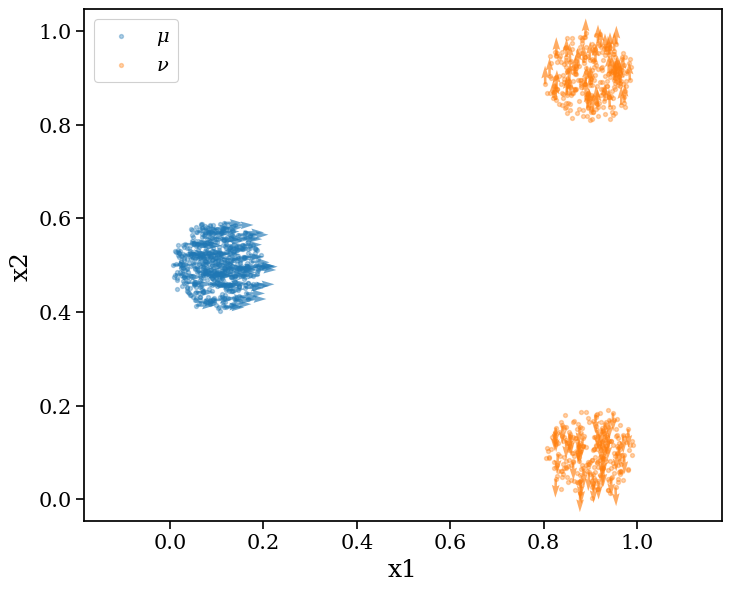}}

    \subfloat[Common-heading terminal law]{\includegraphics[width=0.48\linewidth]{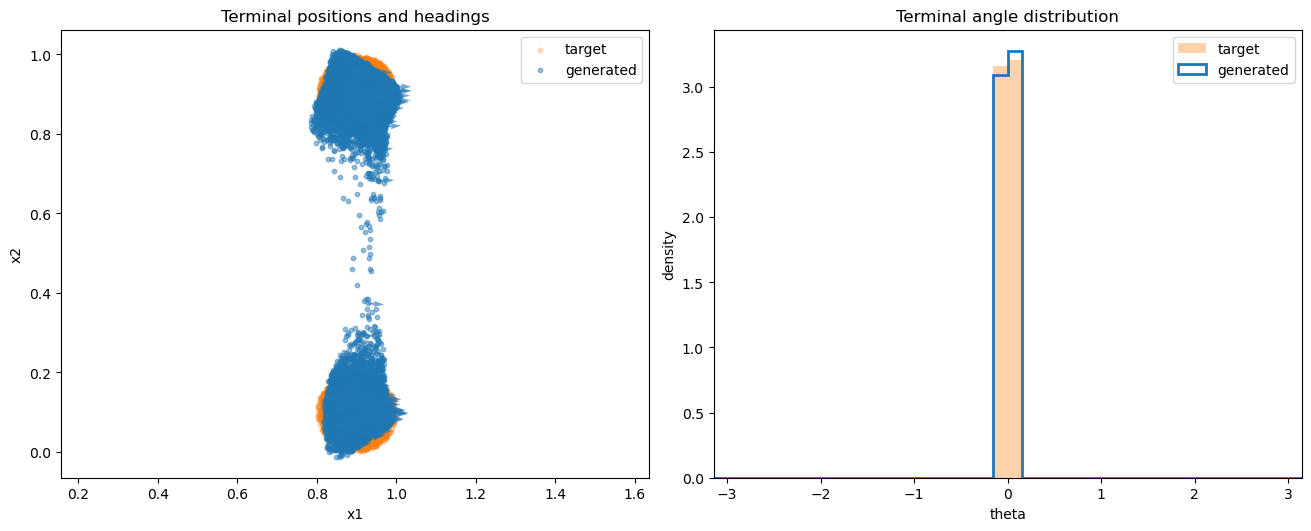}}
    \hfill
    \subfloat[Distinct-heading terminal law]{\includegraphics[width=0.48\linewidth]{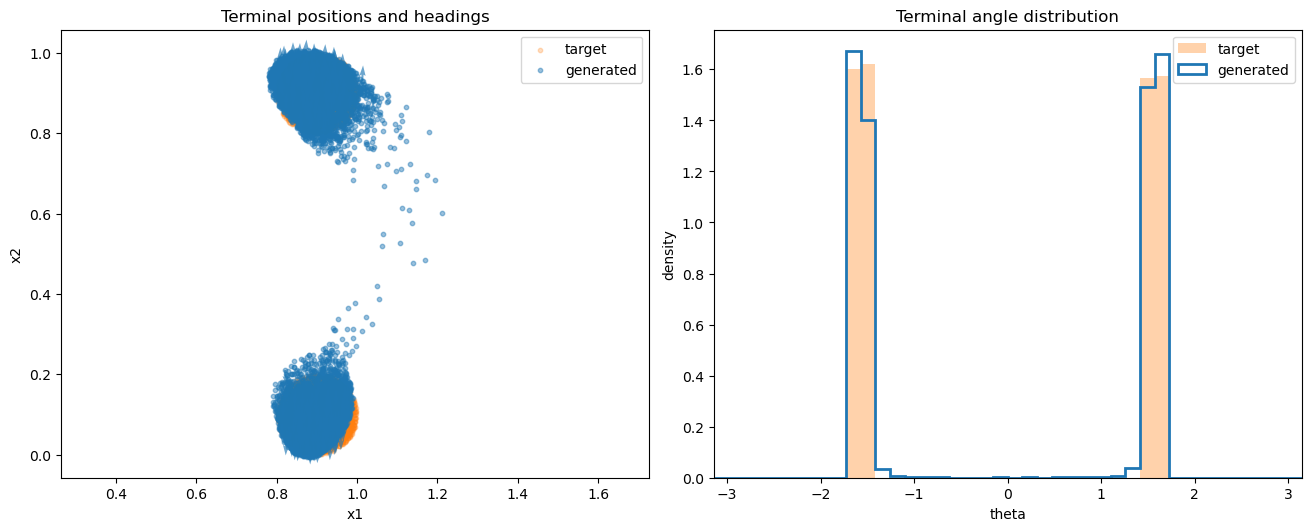}}
    \caption{Additional unicycle marginal and terminal-law diagnostics for both heading configurations.}
    \label{fig:unicycle_distribution_diagnostics}
\end{figure}

\begin{figure}[pos=t]
    \centering
    \subfloat[Common terminal heading]{\includegraphics[width=0.48\linewidth]{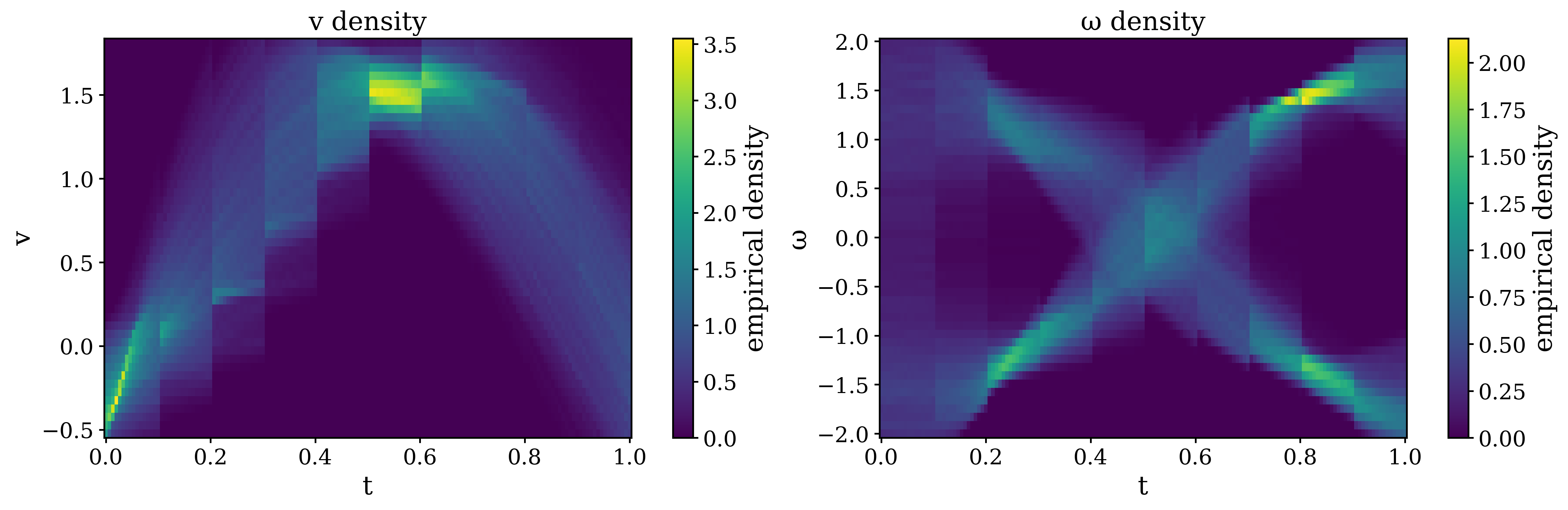}}
    \hfill
    \subfloat[Distinct terminal headings]{\includegraphics[width=0.48\linewidth]{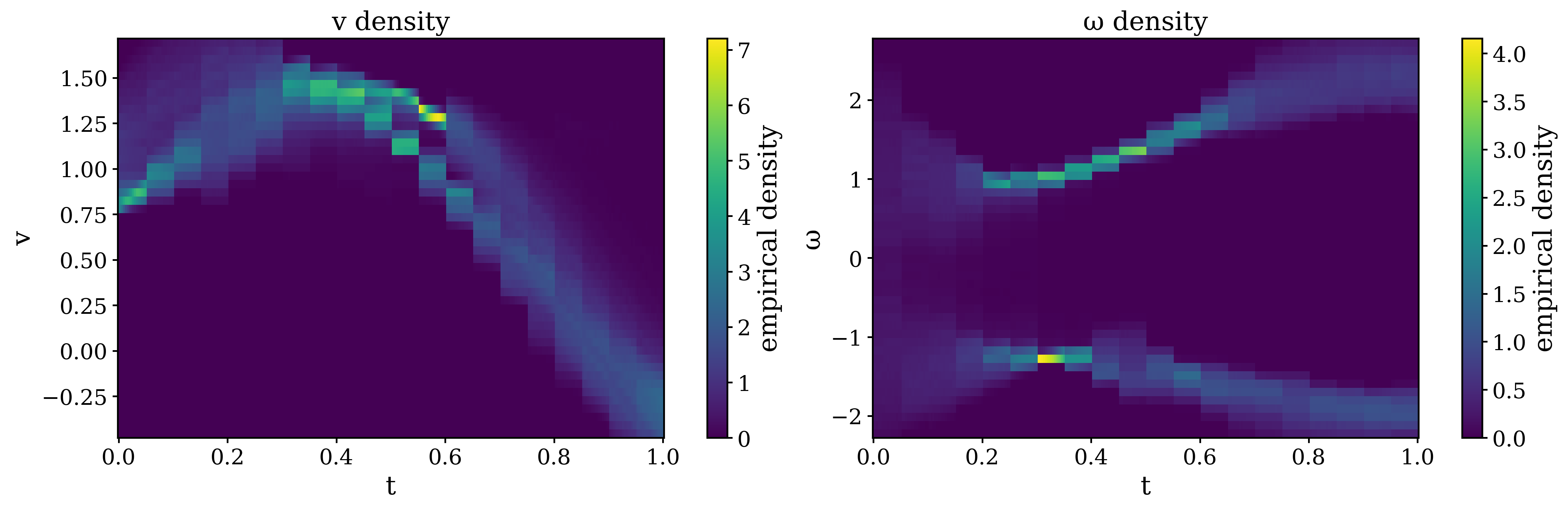}}
    \caption{Empirical distributions of the linear and angular controls for the two unicycle transport configurations.}
    \label{fig:unicycle_control_diagnostics}
\end{figure}

\subsection{Grid-based PDHG reference}
\label{sec:appendix_unicycle_pdhg}

We reimplemented the PDHG method of \citet{elamvazhuthi_dynamical_2023} for
the Benamou--Brenier formulation of the unicycle transport. The state space
\(S^1\times[0,1]^2\) is divided into \(n^3\) cells, periodic in \(\theta\)
and with no-flux walls in \(q\), and the horizon \(T=1\) into \(n\) time
steps. Densities live at cell centers and the control fluxes
\(m=\rho u\) at staggered cell faces, so that the discrete continuity
equation is the staggered signed-flux operator of
\citet{elamvazhuthi_dynamical_2023}; the face density is the arithmetic
mean of the two adjacent cells. The discrete cost is
\(\Delta t\,\Delta V\sum_{\ell}\sum_{\text{cells}}\lVert m_\ell\rVert^2/(2\rho_\ell)\),
which approximates \eqref{eq:experiment_control_energy}. The endpoint laws are
rasterized from the same uniform-ball mixtures used by NMS and mixed with a
uniform background of mass \(0.02\), which removes vacuum cells where the
cost is undefined. We use their step sizes \(\tau=\sigma=0.99\), tolerance
\(10^{-3}\) on the continuity (\(R_{\mathrm{FP}}\)) and Hamilton--Jacobi
(\(R_{\mathrm{HJB}}\)) residuals, and cap of \(10^4\) iterations.

\begin{figure}[pos=t]
    \centering
    \subfloat[Common terminal heading]{\includegraphics[width=\linewidth]{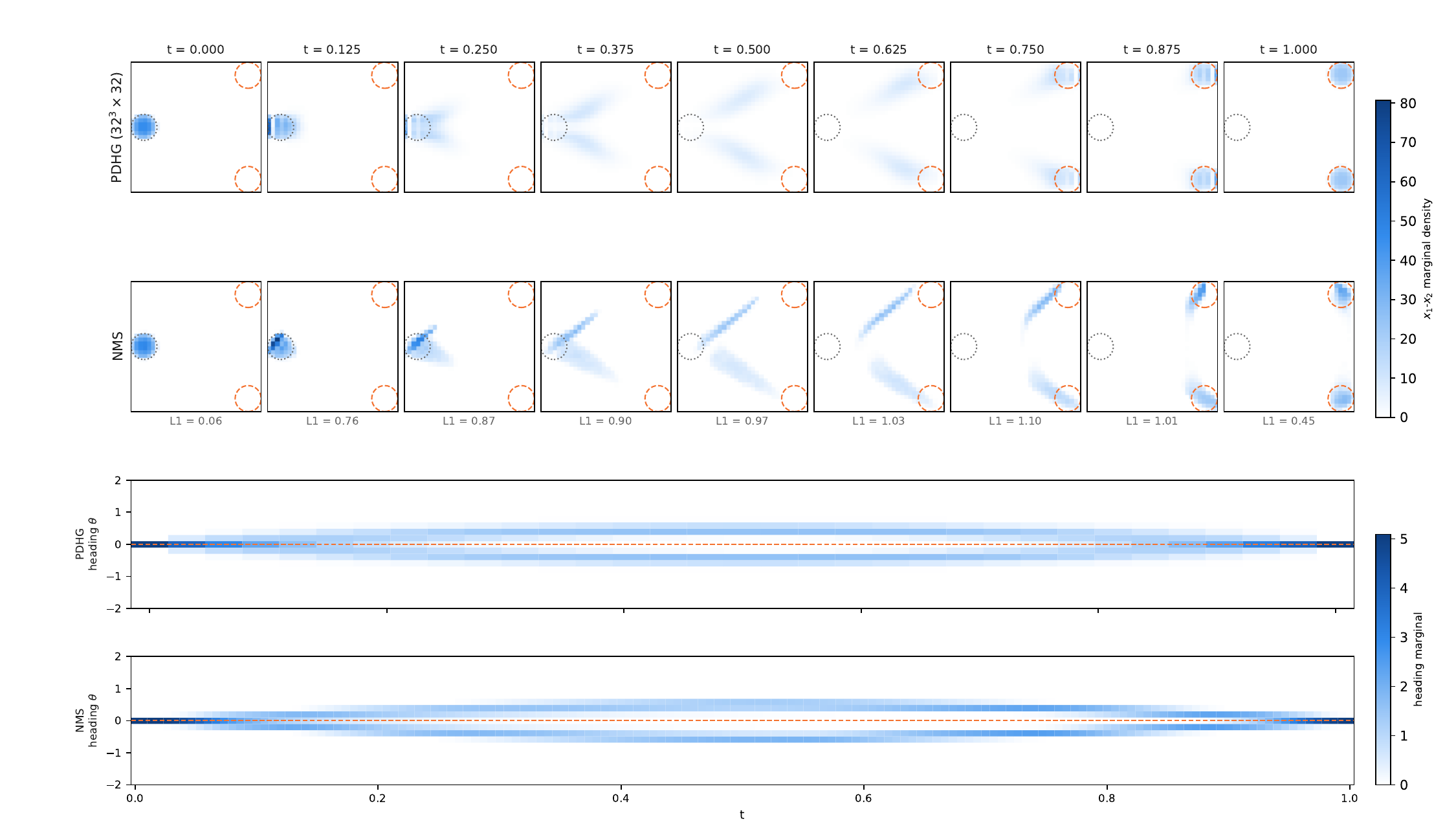}\label{fig:unicycle_pdhg_vs_nms_common}}

    \subfloat[Distinct terminal headings]{\includegraphics[width=\linewidth]{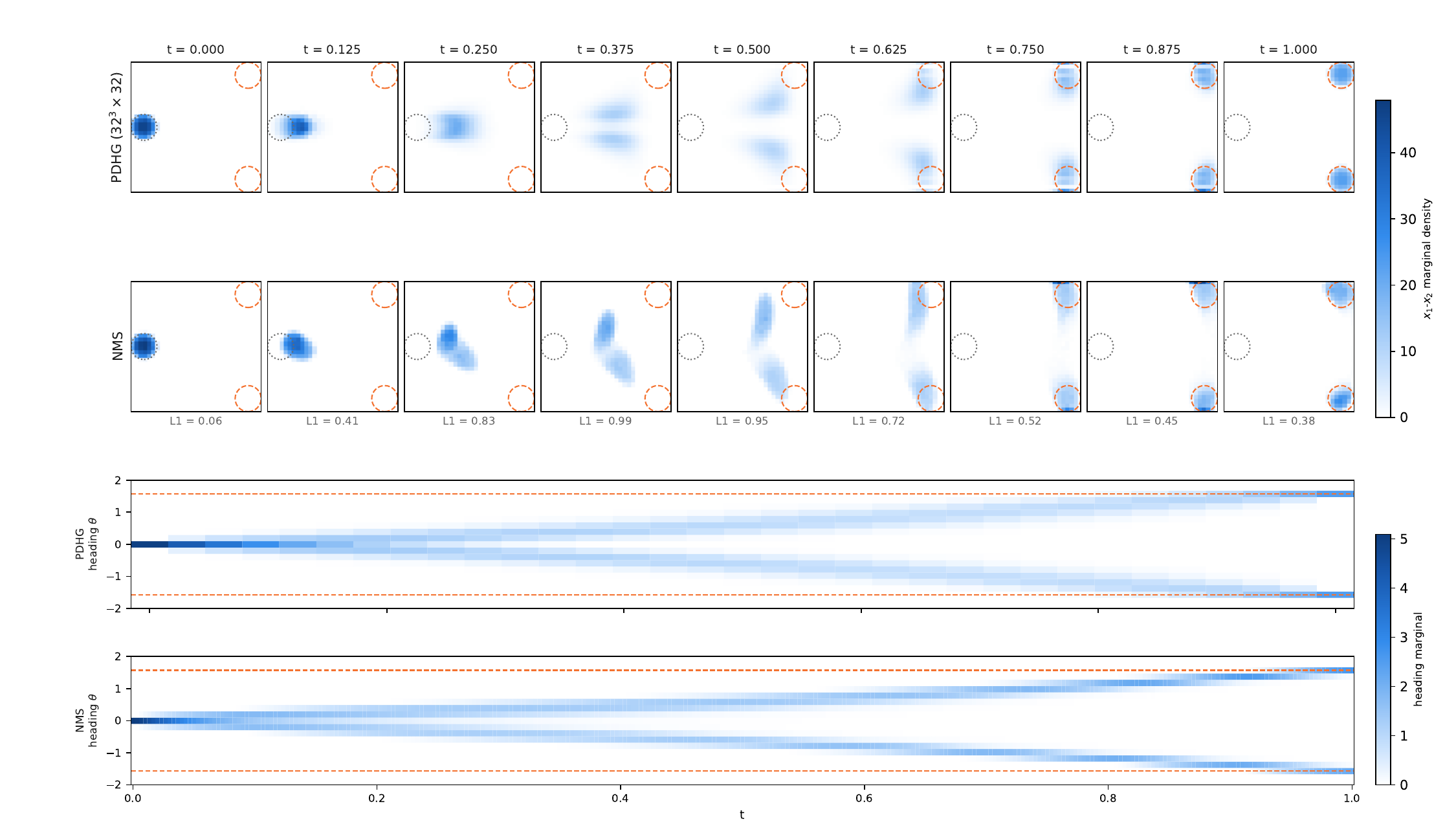}\label{fig:unicycle_pdhg_vs_nms_distinct}}
    \caption{PDHG grid densities (\(n=32\)) against \(2\times10^4\) NMS
    particles (seed 0, final checkpoint) binned on the same grid. Top rows:
    \((q_1,q_2)\) marginals at nine times with a shared color scale; dotted
    circle: source, dashed circles: target modes. L1 is the distance
    between the two marginals after normalizing the PDHG density, which
    includes the \(2\%\) background. Bottom rows: heading marginals over
    time; dashed lines mark the target headings.}
    \label{fig:unicycle_pdhg_vs_nms}
\end{figure}

Table~\ref{tab:unicycle_pdhg} lists the results. Neither configuration
reaches \(R_{\mathrm{FP}}<10^{-3}\) within the cap, but the cost has
stalled: over the last \(2.5\times10^3\) iterations it changes by
\(1.5\times10^{-5}\) (common) and \(7\times10^{-5}\) (distinct) in relative
terms. The cost decreases by \(16\)--\(19\%\) from \(n=16\) to \(n=32\),
so grid resolution, not the iteration count, dominates the error of the
grid value. The arithmetic face density admits an odd--even checkerboard
mode, visible as stripes along \(q_1\) near the source and the targets.
Figure~\ref{fig:unicycle_pdhg_vs_nms} compares the PDHG densities with
NMS particles binned on the same grid.

\begin{table}[t]
    \centering
    \small
    \caption{Grid-based PDHG reference for the unicycle. Wall times are
    single CPU runs. NMS control energies (mean over three seeds) are
    repeated from Table~\ref{tab:unicycle_results}.}
    \label{tab:unicycle_pdhg}
    \begin{tabular}{lccccccc}
        \toprule
        Target headings & Cost \(n=16\) & Cost \(n=32\) & \(R_{\mathrm{FP}}\) & \(R_{\mathrm{HJB}}\) & Iterations & Wall time & NMS energy \\
        \midrule
        Common & \(1.672\) & \(1.406\) & \(1.9\times10^{-3}\) & \(3.4\times10^{-5}\) & \(10^4\) & \(66\) min & \(1.243\) \\
        Distinct & \(2.709\) & \(2.185\) & \(3.2\times10^{-3}\) & \(5.0\times10^{-5}\) & \(10^4\) & \(63\) min & \(1.883\) \\
        \bottomrule
    \end{tabular}
\end{table}

\section{Control benchmark metrics and drag configuration}
\label{sec:appendix_control_metrics}

\paragraph{Cost estimate for the drag benchmark}
\label{sec:appendix_drag_estimate}
Although this problem has no closed-form solution, its cost can be
estimated by splitting the control energy into a part that moves the mean
and a part that shapes the covariance,
\(\mathbb E\|u_t\|^2=\|\mathbb E u_t\|^2+\operatorname{tr}\operatorname{Cov}(u_t)\).
Without drag (\(c_d=0\)) this split is exact. Moving the mean from
\(m_0=(1,8,2,0)^\top\) to \(m_T=(1,2,-1,0)^\top\) costs
\(\tfrac12(m_T-\mathsf E_Tm_0)^\top W_T^{-1}(m_T-\mathsf E_Tm_0)=2.928\), with
the transition matrix \(\mathsf E_T\) and controllability Gramian \(W_T\) of
\eqref{eq:double_integrator_gramian} in
Section~\ref{sec:appendix_control_benchmarks}. Changing the covariance from
\(0.01I_4\) to \(0.1I_4\) costs a further \(0.063\), the Gaussian optimal
transport cost between the centered endpoint laws under the quadratic cost
induced by \(W_T^{-1}\) \citep{chen_optimal_2017}. To quantify the effect
of the drag, we solve the deterministic minimum-energy problem for a single
particle moving from \(m_0\) to \(m_T\) under
\eqref{eq:experiment_double_integrator_drag_dynamics}, by shooting on its
Pontryagin system. It costs \(2.918\), within \(0.4\%\) of the linear
value, so the drag barely changes the mean transport at these velocities.
Using the cost decomposition, and extrapolating the unaffected cost by drag, the
deterministic optimum is estimated to be \(2.918+0.063\approx2.98\).

Table~\ref{tab:control_benchmarks_detailed} reports the analytic-reference
runs as mean \(\pm\) standard deviation over three training seeds; the
diagnostic figures show seed \(0\). The terminal mean and
standard-deviation errors for \(\operatorname{arsinh}\) are absolute
discrepancies; for the double integrator, \(e_{\mathrm{mean}}^{\max}\) and
\(e_{\mathrm{cov}}^{\max}\) are the largest absolute entrywise errors of the
terminal mean vector and covariance matrix. Endpoint-map and
shooting-momentum RMSE compare the learned particles with their reference
trajectories. These errors are distinct from interface continuity.

\begin{table}[t]
    \centering
    \caption{
        Quantitative evaluation of the analytical control benchmarks, mean
        \(\pm\) standard deviation over three training seeds. Evaluation
        uses \(10^4\) (\(\operatorname{arsinh}\)) and \(4096\) (double
        integrator) particles.
    }
    \label{tab:control_benchmarks_detailed}
    \resizebox{\textwidth}{!}{
    \begin{tabular}{lccccccc}
        \toprule
        Problem
        & Terminal \(W_2\)
        & Terminal moment error
        & Endpoint-map RMSE
        & Learned control energy
        & Rel.\ error (\%)
        & Rel.\ interface defect
        & Shooting-momentum RMSE
        \\
        \midrule
        Nonlinear \(\operatorname{arsinh}\)
        & \((1.60\pm0.08)\times10^{-2}\)
        & \(\begin{array}{c}
              e_{\mathrm{mean}}=(4.5\pm2.8)\times10^{-3}\\
              e_{\mathrm{std}}=(8.1\pm3.7)\times10^{-3}
           \end{array}\)
        & \((1.40\pm0.16)\times10^{-2}\)
        & \(1.852\pm0.001\)
        & \(1.25\pm0.06\)
        & \((3.41\pm0.28)\times10^{-2}\)
        & \(\begin{array}{c}
              (2.56\pm0.39)\times10^{-2}\ \text{(mean)}\\
              (3.50\pm0.49)\times10^{-2}\ \text{(max)}
           \end{array}\)
        \\
        \addlinespace
        Linear double integrator
        & \((1.886\pm0.025)\times10^{-1}\)
        & \(\begin{array}{c}
              e_{\mathrm{mean}}^{\max}=(5.2\pm0.5)\times10^{-2}\\
              e_{\mathrm{cov}}^{\max}=(1.44\pm0.19)\times10^{-2}
           \end{array}\)
        & \((9.1\pm0.7)\times10^{-2}\)
        & \(78.69\pm0.37\)
        & \(3.16\pm0.46\)
        & \((4.55\pm0.24)\times10^{-3}\)
        & \(\begin{array}{c}
              1.443\pm0.039\ \text{(mean)}\\
              1.642\pm0.045\ \text{(max)}
           \end{array}\)
        \\
        \bottomrule
    \end{tabular}
    }
\end{table}

For the double integrator, the unactuated momentum components \(P_q\)
account for \(96\)--\(97\%\) of the squared shooting-momentum error in every
seed. Their ensemble means are close to the exact ones, but their variation
across particles is smaller and only partly correlated with the exact
variation.

For smoothed quadratic drag, the dynamics are
\[
\dot q=v,\qquad
\dot v=u-c_d\sqrt{\|v\|^2+\delta^2}\,v,
\qquad T=5,\quad c_d=0.005,\quad\delta=10^{-4}.
\]
The Gaussian run uses
\[
\mu=\mathcal N((1,8,2,0)^\top,0.01I_4),\qquad
\nu=\mathcal N((1,2,-1,0)^\top,0.1I_4).
\]
The mixture run keeps \(\nu\) and replaces \(\mu\) by the equal-weight
mixture of \(\mathcal N((-0.5,8,2,0)^\top,0.01I_4)\) and
\(\mathcal N((2,8,2,0)^\top,0.01I_4)\).
The Gaussian run uses a single network with three hidden layers of width
32, so an interface diagnostic is not applicable. Over three seeds, the
mixture-source run (\(K=2\)) has relative interface defect
\(0.40\pm0.05\). The largest relative
change of the ensemble-mean Hamiltonian from its value at \(t=0\), over the
whole rollout, is \(0.039\pm0.015\). Because this averages over particles, it
does not establish momentum continuity across interfaces or accuracy
against an unknown exact solution. Despite the large defect, the
interface is essential: replaying the model of Table~\ref{tab:replay}
without the reset at \(t_1\) raises its terminal discrepancy from
\(0.144\) to \(1.04\).